\documentclass[11pt,reqno,oneside]{amsart}
\usepackage[T1]{fontenc}
\usepackage{lmodern}
\usepackage{amsmath,amssymb,amsthm}
\usepackage{dsfont}
\usepackage[letterpaper,hmargin=1.05in,top=0.925in,bottom=0.925in]{geometry}
\usepackage{microtype}
\usepackage[numbers,sort]{natbib}
\usepackage[colorlinks=true,allcolors=blue]{hyperref}

\newtheorem{theorem}{Theorem}[section]
\newtheorem{proposition}[theorem]{Proposition}
\newtheorem{lemma}[theorem]{Lemma}
\newtheorem{corollary}[theorem]{Corollary}
\newtheorem{introtheorem}{Theorem}

\newcommand{\E}{\mathds{E}}
\renewcommand{\P}{\mathds{P}}
\newcommand{\R}{\mathds{R}}
\newcommand{\W}{\mathrm{W}}
\newcommand{\barPhi}{\overline\Phi}
\newcommand{\ind}{\mathds{1}}
\DeclareMathOperator{\Var}{Var}
\DeclareMathOperator{\Cov}{Cov}
\DeclareMathOperator{\cum}{cum}
\DeclareMathOperator{\clip}{clip}
\DeclareMathOperator{\sgn}{sgn}
\numberwithin{equation}{section}
\allowdisplaybreaks[2]
\hypersetup{pdftitle={Optimal self-normalized Cram\'{e}r-type moderate deviation principles,
improved optimal transport and weak dependence},
  pdfsubject={Gaussian approximation of a studentized mean under weak dependence}}
\title[Self-normalized moderate deviations and optimal transport]
  {Optimal self-normalized Cram\'{e}r-type\\
moderate deviation principles,\\
improved optimal transport and weak dependence}
\DeclareRobustCommand{\authormail}{\textnormal{\small\href{mailto:moritz.jirak@univie.ac.at}{\texttt{moritz.jirak@univie.ac.at}}}}
\author[Moritz Jirak]{Moritz Jirak\quad\authormail}
\date{}

\begin{document}
\begin{abstract}
We prove a self-normalized Cram\'er-type moderate deviation estimate
for sums of weakly dependent observations with the optimal rate
\(n^{-1/2}\). Under a finite moment of order \(p>3\) and (stretched)
exponential or faster decay of dependence, the relative error has the
same order
as in the classical theorem for independent observations, throughout
a range growing as a power of the sample size. Under geometric decay
this is the classical range \(0\le x\le c\,n^{1/6}\). A key feature of
our results is a novel, debiased estimator of the long-run variance.
As an application, assuming only polynomial decay of dependence and
\(p\ge4\) moments, we obtain the optimal rate of convergence in the
central limit theorem with respect to the Wasserstein distance
\(\W_p\). This is in stark contrast to the classical result without
self-normalization, where the optimal rate in \(\W_q\) requires
\(q\le p-2\). A concrete example shows that, in general, one cannot
go beyond \(q\le p\). For centered i.i.d.\ sequences we show that
\(p\ge3\) moments suffice to control \(\W_q\) for every finite \(q\),
in particular for \(q>p\), and this result extends to \(m\)-dependent
approximations of weakly dependent sequences with \(m\to\infty\) if
\(p\ge4\).
\end{abstract}
\maketitle

\section{Introduction}\label{sec:introduction}

For observations \(X_1,\ldots,X_n\), write
\begin{align*}
 S_n=\sum_{k=1}^n X_k,\qquad Q_n=\sum_{k=1}^n X_k^2 .
\end{align*}
Consider the classical self-normalized sum \(S_n/\sqrt{Q_n}\), with
value zero when \(Q_n=0\).
If we replace \(X_1\) by \(t\) and hold the other observations fixed,
then
\begin{align*}
 \frac{t+\sum_{k=2}^n X_k}{\bigl(t^2+\sum_{k=2}^n X_k^2\bigr)^{1/2}}
 &\longrightarrow 1,\qquad t\to+\infty .
\end{align*}
A single observation can make \(S_n\) arbitrarily large, yet its
contribution to \(Q_n\) keeps the ratio close to one. This is the
property of self-normalization we want to preserve under dependence.

For dependent observations there is a second requirement. The
denominator must estimate a variance that includes covariances between
different observations. Squaring sums over consecutive blocks accounts
for pairs in the same block, but pairs on opposite sides of a block
boundary are missing. We shall estimate their contribution while
retaining the effect of a large observation on its own block square.

Throughout, \(\Phi\) denotes the standard normal distribution function
and \(\barPhi=1-\Phi\) its upper tail.

For independent centered observations with a common nondegenerate law,
Gin\'e, G\"otze, and Mason \cite{GineGotzeMason} proved that Student's
statistic converges to the standard normal law precisely when the
common law belongs to the domain of attraction of the normal distribution.
Under this condition Shao \cite{ShaoLarge} proved that, whenever
\(x_n\to\infty\) and \(x_n=o(\sqrt n)\),
\begin{align*}
 \log\P\{S_n>x_n\sqrt{Q_n}\}&\sim -x_n^2/2 .
\end{align*}
This logarithmic equivalence is insensitive to constant factors. It
would hold just as well if the tail were twice the normal tail, in
which case a one-sided confidence bound would miss the mean twice as
often as its nominal level suggests. For such a bound we need the
ratio of the tail probabilities themselves.

With a finite third absolute moment, Shao \cite{ShaoStudent} proved
that the upper tail of Student's statistic is asymptotic to the
\(t_{n-1}\) tail for \(x=o(n^{1/6})\).
Jing, Shao, and Wang \cite{JingShaoWang} obtained a quantitative
normal approximation for independent observations of possibly different
laws under a \(2+\delta\) moment assumption, \(0<\delta\le1\).
For a common law of positive variance and \(\delta=1\), their estimate
reads
\begin{align}
 \frac{\P\{S_n/\sqrt{Q_n}\ge x\}}{\barPhi(x)}
 &=1+O\!\biggl(\frac{1+x^3}{\sqrt n}\biggr),
 \qquad 0\le x\le c n^{1/6}.
 \label{eq:independent}
\end{align}
Here \(c>0\) and the implicit constant may depend on the law.
In particular, the relative error tends to zero uniformly in \(x\) up
to any level of order \(o(n^{1/6})\).
For an account of these results and their proofs, see the book of
de la Pe\~na, Lai, and Shao \cite{deLaPenaLaiShao} and the survey of
Shao and Wang \cite[\S4, eq.~(4.11)]{ShaoWangSurvey}.

In 2017, after the first results for dependent block sums had appeared,
Shao and Zhou \cite[Theorem~4.1 and \S7.2, p.~265]{ShaoZhouSurvey}
identified the extension of the independent theorem to dependent
observations as an open problem. We address the following part of
that question: can a studentization of the full sum give the relative
error in \eqref{eq:independent} on a range growing as a power of \(n\)?

For square-integrable martingale differences, orthogonality still gives
\(\E Q_n=\Var S_n\). Fan, Grama, Liu, and Shao \cite{FanGramaLiuShaoMart}
proved relative tail estimates for \(S_n/\sqrt{Q_n}\) under conditions
on the conditional moments and the sum of the conditional variances.
They also obtained estimates based on consecutive block sums
\cite{FanGramaLiuShao}.
For a centered stationary sequence with autocovariances
\(\gamma_X(h)=\E[X_0X_h]\), the cross-products in \(S_n^2\) give
\begin{align*}
 \frac{\Var S_n}{n}-\frac{\E Q_n}{n}
 &=2\sum_{h=1}^{n-1}\biggl(1-\frac hn\biggr)\gamma_X(h).
\end{align*}
If the autocovariances are absolutely summable, the discrepancy
can persist as the sample size grows. Indeed,
\begin{align*}
 \lim_{n\to\infty}\frac{\Var S_n}{n}
 &=\sigma^2=\gamma_X(0)+2\sum_{h\ge1}\gamma_X(h),\qquad
 \frac{\E Q_n}{n}=\gamma_X(0).
\end{align*}

We use the two-sided form of Wu's physical dependence measure
\cite{Wu} described in Section~\ref{sec:setup}. Replace the
innovations at distance \(j\) from time \(k\) by independent copies.
If \(X_k^{(j,')}\) denotes the resulting observation, the coefficient is
\begin{align*}
 \theta_{j,p}&=\sup_{k\in\mathds{Z}}\|X_k-X_k^{(j,')}\|_p .
\end{align*}
In a causal representation only the innovation at \(k-j\) matters.
Replacing the entire past from \(k-j\) backwards then costs at most
\(\sum_{\ell\ge j}\theta_{\ell,p}\) in \(L^p\), by replacing
one innovation at a time. Thus geometric decay of these coefficients
gives the geometric moment contraction used in the block results below.

Chen, Shao, Wu, and Xu \cite{ChenShaoWuXu} studied consecutive blocks
and blocks separated by gaps, and used their tail bounds to construct
simultaneous confidence intervals for time series means. Write \(B_j\)
for the sum in block \(j\) of length \(m\). Their interlaced
statistic uses the first block in each complete pair. In their
stationary causal model, assume a finite third moment,
\(\inf_{j\ge1}\Var(S_j)/j>0\), and \(\theta_{j,3}\le Ce^{-cj}\).
For \(m=\lfloor n^{1/4}\rfloor\) and \(k=\lfloor n/(2m)\rfloor\),
their Theorem~4.3 gives
\begin{align*}
 \frac{1}{\barPhi(x)}
 \P\biggl\{\frac{\sum_{j=1}^k B_{2j-1}}
                {\bigl(\sum_{j=1}^k B_{2j-1}^2\bigr)^{1/2}}\ge x\biggr\}
 &=1+O\bigl((1+x^3)n^{-3/8}\bigr),
 \qquad 0\le x\le c n^{1/8}.
\end{align*}
The factor \(n^{-3/8}\) is the inverse square root of the number of
retained blocks, up to a constant.

Gao, Shao, and Shi \cite[Theorem~3.3]{GaoShaoShi} keep all
\(k=\lfloor n/m\rfloor\) complete blocks. Take \(m=\lfloor n^b\rfloor\)
with \(0<b<1\). Under the same lower variance bound, with a finite
fourth moment and \(\theta_{j,4}\le Ce^{-cj}\), they bound the relative
error in the upper tail of \(S_{km}/\bigl(\sum_{j=1}^k B_j^2\bigr)^{1/2}\) by
\begin{align*}
 C(1+x^2)\bigl(m^{-1}+k^{-1/4}\bigr),
 \qquad 0\le x\le c\min\{\sqrt m,k^{1/8}\}.
\end{align*}
To see where \(1/m\) comes from, count the pairs of adjacent
observations. Of the \(km-1\) such pairs, \(k-1\) cross a block
boundary and are absent from
every \(B_j^2\). For the Gaussian moving average in
Section~\ref{sec:estimator}, these pairs account for all covariance
between distinct blocks.
Gao, Shao, and Shi include neighboring-block covariance in their
one-dependent normal approximation \cite[Theorem~3.1]{GaoShaoShi}.
Their Remark~3.1 identifies the boundary term missing from the
consecutive-block estimate of \cite[Theorem~4.2]{ChenShaoWuXu} under
geometric \(\beta\)-mixing.
Longer blocks reduce the bias but leave fewer block sums. Balancing
the two terms gives \(m\asymp n^{1/5}\), a bound of order \(n^{-1/5}\)
at fixed \(x\), and a range extending to \(c n^{1/10}\).

We obtain the relative error in \eqref{eq:independent} for the full
sum under weak dependence, answering the question of Shao and Zhou
in this setting. In Theorems~\ref{thm:A} and~\ref{thm:B} below,
\(X\) is centered and strictly stationary as in \eqref{eq:two-sided},
with positive long-run variance.

\begin{introtheorem}[Moderate deviations under geometric decay, informal]\label{thm:A}
If \(\E|X_0|^p<\infty\) and \(\theta_{j,p}\le Ce^{-cj}\) for some
\(p>3\), there is a studentization
\(T_n\) of the full sum, computed from the observations, such that
for either sign \(\eta=\pm1\) and some \(c_\star>0\),
\begin{align*}
 \frac{\P\{\eta T_n\ge x\}}{\barPhi(x)}
 =1+O\!\biggl(\frac{1+x^3}{\sqrt n}\biggr),
 \qquad 0\le x\le c_\star n^{1/6}.
\end{align*}
\end{introtheorem}

Both the error and the range are those of the independent estimate
\eqref{eq:independent}, which requires a third moment. For comparison,
the consecutive blocks of
Gao, Shao, and Shi give a bound of order \(n^{-1/5}\) at fixed \(x\)
and reach order \(n^{1/10}\). The interlaced blocks of Chen, Shao, Wu,
and Xu give \(n^{-3/8}\) and reach order \(n^{1/8}\). More generally,
under decay of order \(e^{-cj^\alpha}\) with \(0<\alpha\le1\),
Theorem~\ref{thm:main} gives the same relative error up to
\(c_\star n^{\alpha/(4+2\alpha)}\).

The second result concerns the Wasserstein distance \(\W_q\) of
order \(q\). For the ordinary sum \(S_n/(\sigma\sqrt n)\) with a
finite \(p\)th moment, \(p\ge3\), the range \(1\le q\le p-2\) of
orders admitting the \(n^{-1/2}\) rate is sharp even for i.i.d.\
observations
\cite[Theorem~2.14 and Proposition~2.19]{thm:cramer:m:dep:truncated}.
Under polynomial decay of dependence there is a further difficulty.
Chen, Shao, Wu, and Xu \cite[Theorem~3.1 and (3.8)]{ChenShaoWuXu}
give a linear process for which, with the quadratic variance estimates
they consider, the upper tail divided by the normal tail tends to
infinity at a constant multiple of \(\sqrt{\log n}\). Can
studentization still give the \(n^{-1/2}\) rate in \(\W_p\)?

\begin{introtheorem}[Wasserstein distance, informal]\label{thm:B}
For i.i.d.\ observations with a finite fourth moment there is a
studentization \(T_{n,h}\) of
the full sum such that, for every fixed \(1\le q<\infty\) and all
sufficiently large \(n\),
\begin{align*}
 \W_q\bigl(\mathcal L(T_{n,h}),N(0,1)\bigr)\le C_q n^{-1/2}.
\end{align*}
For weakly dependent observations the same bound holds for
\(1\le q\le p\) if \(X_0\in L^p\), \(p\ge4\), and
\(\theta_{j,p}=O(j^{-3})\).
\end{introtheorem}

Both results depend on a new estimator of the long-run variance.
A full block of length \(m\) contains \(m-h\) pairs at lag
\(1\le h\le m\). Thus \(\E B_j^2/m\) counts \(\gamma_X(h)\) with
weight \(2(1-h/m)\), and the long-run variance counts it with
weight \(2\). We can restore the missing weight by adding the sample
autocovariance at that lag with weight \(2h/m\). We do this for the
lags \(1\le h\le w\), where the lag window \(w\le m\) is a second
parameter. The empirical
correction can be arbitrarily negative even when every block sum
stays fixed (Section~\ref{sec:correction}). We therefore truncate
only the correction. A large block still contributes its entire
centered square to the denominator. This is what allows us to use
self-normalization.

Divide the sample into \(L=\lfloor n/m\rfloor\) consecutive blocks,
adding the remainder to the last. Write \(B_\ell\) for the sum in
block \(\ell\), \(d_\ell\) for its length, and \(\bar X_n=S_n/n\).
The centered block variance is
\begin{align*}
 D_n^2=\frac1n\sum_{\ell=1}^L(B_\ell-d_\ell\bar X_n)^2.
\end{align*}
Let \(\widehat\gamma_X(h)\) be the sample autocovariance with divisor
\(n\), and let \(\clip_t\) denote truncation to \([-t,t]\). We use
the variance estimate and studentized sum
\begin{align*}
 \widehat v_n&=D_n^2+\clip_{A_n/m}\!\biggl(
                   \frac2m\sum_{h=1}^{w} h\,\widehat\gamma_X(h)\biggr),
 \qquad A_n=\log\log(n+3)\,D_n^2,\\
 T_n&=\frac{S_n}{\sqrt{n\widehat v_n}}
       \qquad(\widehat v_n>0).
\end{align*}
Set \(T_n=0\) when \(\widehat v_n\le0\). A nearly constant sample
can make every centered block sum small. For the Wasserstein bound
we therefore put a lower bound on the estimated variance and take
\begin{align*}
 T_{n,h}=\frac{S_n}{\sqrt{n\max\{\widehat v_n,h_n\}}},
 \qquad h_n=\frac1{\log(n+1)} .
\end{align*}

The same truncation rule works for both theorems, with different
block lengths and lag windows. In Theorem~\ref{thm:A} we take
\(m\asymp n^{1/3}\), the case \(\alpha=1\) of the general choice
\(m\asymp n^{1/(2+\alpha)}\), and a short window, for instance
\(w\asymp(\log n)^2\). The window must be short because each lag adds
noise to the correction. Under geometric decay the lags beyond \(w\)
contribute a negligible bias. In Theorem~\ref{thm:B} the decay is
polynomial and all lags up to the block length matter. There we take
\(w=m\asymp n^{1/4}\) under the stated \(O(j^{-3})\) assumption.
The block length matters as well, because no lag beyond \(m\) is
corrected. Under \(\theta_{j,p}=O(j^{-1-a})\), the covariances beyond
\(m\) sum in absolute value to \(O(m^{-a})\). Taking
\(m\asymp n^{1/(2a)}\) makes this of order \(n^{-1/2}\).
Theorem~\ref{thm:lower} computes their exact contribution to the
leading term of \(\W_q\) for a Gaussian moving average.

Correcting the bias leaves a random denominator. Even for independent
Gaussian observations the corrected quadratic form, before centering
by the sample mean and before truncation, has standard deviation of
order \(\sqrt{m/n}\), whereas at \(x=1\) our bound allows a change of
only \(O(n^{-1/2})\) in the threshold.
The linearization of \cite[\S4]{JirakJEMS} uses the identity
\begin{align}
 \sqrt v-s=\frac{v-s^2}{2s}-\frac{(\sqrt v-s)^2}{2s},
 \qquad v\ge0,\quad s>0.
 \label{eq:sqrt}
\end{align}
In the event \(S_n/\sqrt n\ge x\sqrt v\) we absorb the centered
part of the linear term into the sum on the left. The fluctuation
that remains on the right is squared. With four moments it is
uniformly small on typical samples. With fewer, a few large blocks
can dominate it, and we then bound it by a sum of block terms, which
we absorb as well. The new numerator is a sum of local terms. To estimate its tail we use the conjugate method in
the form of \cite[Theorem~5.10]{thm:cramer:m:dep:truncated}. Our
truncation level is much larger than the standard deviation of a
block, so that the bound on the moment-generating function requires
cumulants of higher order (Appendix~\ref{sec:cramer}).
This gives the tail on the event that no block is exceptional. On
the complement we delete the exceptional blocks. The tail bound this
requires for the remaining blocks follows from the estimate on the
good event itself, by an induction over the deleted blocks
(Lemma~\ref{lem:reduced}).

The multiplier in the truncation level can be increased, but only up
to a point. Under geometric decay one may replace \(\log\log(n+3)\)
by \(\log(n+1)\) throughout the range of Theorem~\ref{thm:A}.
Proposition~\ref{prop:multsharp} shows why there is a limit. Two
large observations of opposite signs can cancel in the same block
sum and still contribute a large negative product
to the correction. Even for a one-dependent process, a multiplier
growing faster than \(\log n\) can then destroy the relative tail
estimate. An alternative is to estimate the size of the correction
by comparing the block variances at lengths \(m\) and \(2m\).
Joining two neighboring blocks brings their cross-product into the
square. The median rule in \eqref{eq:median-rule} uses these
differences on disjoint parts of the sample.

To see why a relative tail estimate may fail while the Wasserstein
bound holds, recall that for laws \(\mu,\nu\) on the real line,
\begin{align*}
 \W_q(\mu,\nu)=\inf\bigl\{(\E|U-V|^q)^{1/q}:
                  \mathcal L(U)=\mu,\ \mathcal L(V)=\nu\bigr\}.
\end{align*}
Here \(\mathcal L(U)\) denotes the law of \(U\), and the infimum is
over all couplings. A rare event can have probability much larger
than the normal tail and still contribute little to the expectation
in this formula.

To our knowledge, this Wasserstein bound for the block-studentized
mean is new even for i.i.d.\ observations. It applies, for instance,
to the i.i.d.\ laws with a fourth moment for which the ordinary sum
fails to attain this rate in \(\W_4\). For the classical ratio
\(S_n/\sqrt{Q_n}\), a third absolute moment already suffices for
every fixed \(\W_q\) (Corollary~\ref{cor:classical-iid}).
Jing, Shao, and Wang's estimate \eqref{eq:independent} controls its
central quantiles, and \(|S_n|\le\sqrt{nQ_n}\) controls the rest.

At order one, the \(n^{-1/2}\) rate for ordinary sums is classical.
For i.i.d.\ observations with a finite third absolute moment, Esseen
\cite{Esseen} determined the limit of \(\sqrt n\,\W_1\) from the
third moment and, in the lattice case, the span. Rio
\cite{RioBounds,RioConstants} gave bounds for independent sums and
the exact asymptotic constants in \(\W_q\) for \(1<q\le2\) under
a finite \((q+2)\)th moment. The i.i.d.\ asymptotic constants for
all \(1\le q\le p-2\), \(p\ge3\), are given in
\cite[Theorem~2.18]{thm:cramer:m:dep:truncated}.
The bound for dependent sums in
\cite[Theorem~2.14]{thm:cramer:m:dep:truncated} allows a logarithmic
factor in the transport cost under a weaker dependence condition
than ours.
Dedecker and Rio \cite[Theorem~3.1]{DedeckerRio} obtained the \(\W_1\)
rate for weakly dependent stationary sequences.
For self-normalized sums, H\"ormann and Swan
\cite[Corollary~2.1]{HormannSwan} gave a \(\W_1\) bound for
\(S_n/\sqrt{Q_n}\) under sign symmetry. The \(n^{-1/2}\) rate in
\(\W_1\) for a studentized sum is established in
\cite[Theorem~2.6]{JirakJEMS} under the moment and dependence
assumptions made there, provided the variance estimate is bounded
below and
\(\bigl|\sigma^2-\sum_{|h|\le b}\gamma_X(h)\bigr|=O(n^{-1/2})\)
at the chosen bandwidth \(b\). Corollary~2.7 of that paper concerns
the \(L^q\) distance between distribution functions.

The restriction \(q\le p\) in Theorem~\ref{thm:transport} cannot be
removed in general. An innovation that adds the same amount to every
observation enters the sample mean and cancels from every centered
block sum.
Proposition~\ref{prop:sharp} uses this fact to give a process with
geometric decay for which the block-studentized mean has infinite
\(q\)th moment for every \(q>p\) at every sample size. For this
process, every choice of location estimate and positive scale gives
an unbounded \(\W_q\) distance as the mean varies over \(\R\).

For the classical ratio \(S_n/\sqrt{Q_n}\), Cauchy--Schwarz gives
all moments at each \(n\). Yet for any prescribed \(q>p-2\) this
ratio can miss the \(n^{-1/2}\) rate even after adjusting the
Gaussian variance for serial correlation
(Proposition~\ref{prop:classical-dependent}).

For sufficiently fast polynomial decay of the \(\psi\)-mixing
coefficients, Fan \cite[Theorem~2.1 and Corollary~2.2]{FanPsi}
obtained a relative normal approximation
on a range growing as a power of \(n\) for interlaced blocks under
bounds on block moments and variances. Those coefficients control
relative changes in conditional probabilities, even for rare events.
Our coefficients measure the \(L^p\) effect of replacing innovations.
For each \(p\ge4\), Section~\ref{sec:polytails} gives a bounded process
satisfying our assumption and a constant \(K>0\) for which, at
\(x_n=K\sqrt{\log n}\),
\begin{align*}
 \W_p\bigl(\mathcal L(T_{n,h}),N(0,1)\bigr)\le C_p n^{-1/2},
 \qquad \frac{\P\{T_{n,h}\ge x_n\}}{\barPhi(x_n)}\longrightarrow\infty .
\end{align*}
One innovation can determine the entire sample. This event has
probability large compared with \(\barPhi(x_n)\), yet contributes
only \(o(n^{-p/2})\) to the \(p\)th moment of the statistic.

In the proof we replace each observation by its conditional mean
given a finite window of innovations. The relative tails of the
window statistic control its central quantiles. For the extreme
quantiles we use another consequence of the approximation. If
the sample mean is large and the centered block variance is small,
then the sums over two separated parts of the sample must both
be large. For the window observations these two sums are independent.

Section~\ref{sec:results} defines the variance estimator and states
the results. The proofs are given in Section~\ref{sec:proofs}, which
ends with examples on the sharpness of the rates and the role of the
assumptions. Appendix~\ref{sec:moments} contains the Cram\'er-type
estimate for the linearized sum.

\section{Main results}\label{sec:results}

\subsection{The observations and the variance estimator}\label{sec:setup}

Let \((\varepsilon_k)_{k\in\mathds{Z}}\) be independent, identically
distributed innovations. We assume that the observations are centered, strictly
stationary and have the two-sided representation
\begin{align}
 X_k&=g_k\bigl(\ldots,\varepsilon_{k+1},\varepsilon_k,
                       \varepsilon_{k-1},\ldots\bigr),\qquad k\in\mathds{Z} ,
 \label{eq:two-sided}
\end{align}
with measurable functions \(g_k\) that may vary with \(k\).
For the two-sided dependence coefficients we use the definition and
notation of \cite[(2.3)--(2.4)]{thm:cramer:m:dep:truncated}.
Take an independent copy \((\varepsilon'_i)\). For \(j\ge1\) replace the
innovations at \(k-j\) and \(k+j\), keeping all other coordinates fixed.
With \(\|U\|_p=(\E|U|^p)^{1/p}\), the coupled observation and its
dependence coefficient are
\begin{align}
 X_k^{(j,')}&=g_k\bigl(\ldots,\varepsilon_{k+j+1},\varepsilon'_{k+j},
        \ldots,\varepsilon_k,\ldots,\varepsilon'_{k-j},
        \varepsilon_{k-j-1},\ldots\bigr),\notag\\
 \theta_{j,p}&=\sup_{k\in\mathds{Z}}\|X_k-X_k^{(j,')}\|_p .
 \label{eq:physical-dependence}
\end{align}
The supremum makes the bound uniform in time. For another sequence \(V\)
built from the innovations, \(V_k^{(j,')}\) and the dependence
coefficients of \(V\) refer to the same replacement. In a causal
representation
only the replacement at \(k-j\) can affect \(X_k\). This recovers Wu's
physical dependence measure \cite[Definition~1]{Wu} in the form
used in \cite[\S2, (2.1)--(2.4)]{JirakJEMS}.

We write \(\gamma_X\) for the autocovariance function and \(\sigma^2\)
for the long-run variance,
\begin{align*}
 \gamma_X(h)=\E[X_0X_h],\qquad \sigma^2=\sum_{h\in\mathds{Z}}\gamma_X(h).
\end{align*}
The dependence assumptions below imply absolute convergence.

To find the bias of the estimate \(S_m^2/m\) from a single block,
count the pairs at lag \(h\).
For \(1\le h<m\), exactly \(m-h\) pairs fit inside the block. Thus
\begin{align}
 \frac{\E S_m^2}{m}
 &=\gamma_X(0)+2\sum_{h=1}^{m-1}\biggl(1-\frac hm\biggr)\gamma_X(h),\notag\\
 \sigma^2-\frac{\E S_m^2}{m}
 &=\frac2m\sum_{h=1}^m h\gamma_X(h)+2\sum_{h>m}\gamma_X(h).
 \label{eq:block-weight}
\end{align}
The first term in the bias suggests adding the empirical
autocovariance at lag \(h\) with weight \(2h/m\). The second is the
contribution of lags beyond the block length.

For a sample of size \(n\) and an integer block length \(1\le m\le n\),
write \(n=Lm+r\) with \(0\le r<m\).
Take \(L\) consecutive blocks \(I_1,\ldots,I_L\). Their lengths
\(d_\ell=|I_\ell|\) are \(m\), except for the last, whose length is
\(m+r\). We shall evaluate the same statistic on several samples.
For a sample \(V=(V_1,\ldots,V_n)\) its block sums, full sum, and
mean are
\begin{align*}
 B_\ell(V)=\sum_{k\in I_\ell}V_k,\qquad
 S_n(V)=\sum_{k=1}^n V_k,\qquad \bar V_n=S_n(V)/n .
\end{align*}
When the sample argument is omitted, the statistic is evaluated on
the observations \(X\).
The sample autocovariance uses all available pairs at lag \(h\),
\begin{align*}
 \widehat\gamma_V(h)&=\frac1n\sum_{k=h+1}^n
           (V_k-\bar V_n)(V_{k-h}-\bar V_n).
\end{align*}

Let the lag window \(w\) be an integer with \(1\le w\le m\).
Define the nonnegative block standard deviation \(D_n(V)\) and the
correction \(R_n(V)\) by
\begin{align*}
 D_n(V)^2&=\frac1n\sum_{\ell=1}^L
                  \bigl(B_\ell(V)-d_\ell\bar V_n\bigr)^2,\\
 R_n(V)&=\frac2m\sum_{h=1}^{w} h\,\widehat\gamma_V(h).
\end{align*}
The full window \(w=m\) accounts for the entire first term in
\eqref{eq:block-weight}. A shorter window leaves the lags
\(w<h\le m\) uncorrected, but each lag also adds noise. Indeed, for
independent centered observations with variance \(\sigma^2\) the lag
products \(X_kX_{k-h}\) are pairwise uncorrelated, so that before
centering by the sample mean
\begin{align}
 \Var\bigl(mR_n(X)\bigr)
 =\frac{4\sigma^4}{n^2}\sum_{h=1}^{w}h^2(n-h)\asymp\frac{w^3}{n}.
 \label{eq:lag-noise}
\end{align}
We shall take \(w=m\) under polynomial decay of dependence, where
\(m^3=o(n)\), and a much shorter window under exponential decay,
where the blocks are longer.
For \(t\ge0\), let \(\clip_t(u)=\max\{-t,\min\{t,u\}\}\).
Given a nonnegative level \(A_n(V)\), the truncated correction and
the variance estimate are
\begin{align}
 C_n(V)=\clip_{A_n(V)/m}\bigl(R_n(V)\bigr),\qquad
 \widehat v_n(V)=D_n(V)^2+C_n(V).
 \label{eq:estimator}
\end{align}
The distinction between the two terms is essential. The correction
can be arbitrarily negative with every block sum fixed
(Section~\ref{sec:correction}). The block squares, on the other hand,
are precisely what we need on a sample containing a large observation.
Whenever \(A_n(V)\le A+\kappa_n D_n(V)^2\) for deterministic
\(A,\kappa_n\ge0\), we have on every sample
\begin{align}
 \widehat v_n(V)\ge (1-\kappa_n/m)D_n(V)^2-A/m .
 \label{eq:floor}
\end{align}
The block squares enter through the following elementary fact. If the
sum of the blocks exceeds \(x\) times the square root of their sum of
squares, then deleting a single block leaves the same inequality at
level \(\sqrt{x^2-1}\), provided \(x>1\).
The bound \eqref{eq:floor} allows us to pass to this inequality even
though our denominator also contains the correction and uses the
sample mean.

Both main theorems use the choice
\begin{align}
 A_n(V)=\log\log(n+3)\,D_n(V)^2 .
 \label{eq:default}
\end{align}
To see why a slowly growing multiplier is convenient, recall
\eqref{eq:block-weight}. A fixed level \(A_n(V)=A\) works if
\begin{align}
 A>|H_X|,\qquad H_X=2\sum_{h\ge1}h\gamma_X(h).
 \label{eq:threshold}
\end{align}
In that case the population correction eventually lies strictly
inside the interval of truncation. The choice \eqref{eq:default}
requires no information about \(H_X\) or \(\sigma^2\).

The studentized sum is
\begin{align}
 T_n(V)=
 \begin{cases}
 S_n(V)/\sqrt{n\widehat v_n(V)},&\widehat v_n(V)>0,\\
 0,&\widehat v_n(V)\le0 .
 \end{cases}
 \label{eq:statistic}
\end{align}
For a tail estimate it suffices to show that a very small variance
estimate is unlikely. For a moment estimate we also have to control
the size of the ratio on such samples. Even with bounded independent
observations one can have \(\E|T_n|=\infty\)
(Section~\ref{sec:small-estimate}). We therefore put
\begin{align}
 \widehat s_n(V)^2=\max\{h_n,\widehat v_n(V)\},\qquad
 T_{n,h}(V)=\frac{S_n(V)}{\sqrt n\,\widehat s_n(V)} .
 \label{eq:regularized}
\end{align}
Here \(\widehat s_n(V)>0\). We refer to \(h_n\) as the variance floor
and take \(h_n=1/\log(n+1)\) unless specified otherwise.

Throughout, \(c,C\) denote positive constants that may change from
line to line. They may depend on the law of the process, the moment
and dependence bounds, the constants in the choice of block length
and the truncation rule. The tail estimates are uniform in \(x\)
over the indicated ranges.

\subsection{Self-normalized moderate deviations}\label{sec:md}

\begin{theorem}[Self-normalized Cram\'er moderate deviations]\label{thm:main}
Let \(X\) be centered and strictly stationary as in \eqref{eq:two-sided},
with \(\sigma^2>0\). Suppose that for some \(3<p\le4\) and
\(0<\alpha\le1\),
\begin{align}
 \E|X_0|^p<\infty,\qquad
 \theta_{j,p}\le C_0\exp(-c_0j^\alpha),\qquad j\ge1 .
 \label{eq:model}
\end{align}
Let \(T_n\) be the studentized sum \eqref{eq:statistic} with the level
\eqref{eq:default}, block length \(m\asymp n^{1/(2+\alpha)}\) and a
lag window \((\log n)^{2/\alpha}\le w\le m^{\omega}\) for some fixed
\(0<\omega<2(p-3)/p\).
Then there are \(C,c_\star>0\) such that, for either sign \(\eta=\pm1\),
\begin{align}
 \biggl|\frac{\P\{\eta T_n\ge x\}}{\barPhi(x)}-1\biggr|
 \le C\frac{1+x^3}{\sqrt n},\qquad
 0\le x\le c_\star n^{\alpha/(4+2\alpha)} .
 \label{eq:main}
\end{align}
For any block length \(n^{\gamma}\le m\le n^{1/2-\gamma}\),
\(\gamma>0\), the range is
\(0\le x\le c_\star\min\{m^{\alpha/2},\sqrt n/m\}\).
All assertions remain valid for strict tails and for \(T_{n,h}\).
\end{theorem}

For geometric decay, \(\alpha=1\), the theorem gives \(m\asymp n^{1/3}\)
and the range \(0\le x\le c_\star n^{1/6}\) of the independent estimate
\eqref{eq:independent}. The two restrictions on \(x\) arise as follows.
Restricting the observations to innovations at distance at most
\(\lfloor m/2\rfloor\) leaves an exceptional probability of order at
most \(\exp(-c m^\alpha)\). To compare it with \(\barPhi(x)/\sqrt n\)
we require \(x^2\le c m^\alpha\). The restriction \(x\le c\sqrt n/m\)
is present already for independent standard normal observations.
Let \(n=Lm\). Then \(S_n/(\sqrt n\,D_n)\) is \(\sqrt{L/(L-1)}\) times a
Student variable with \(L-1\) degrees of freedom, and expanding its
density gives
\begin{align}
 \log\frac{\P\{S_n\ge x\sqrt n\,D_n\}}{\barPhi(x)}
 =\frac{x^4m}{4n}+O\!\biggl(\frac{(1+x^2)m}{n}+\frac{x^6m^2}{n^2}\biggr),
 \qquad 0\le x\le\tfrac12\sqrt{n/m} .
 \label{eq:student}
\end{align}
The leading term is \(O(x^3/\sqrt n)\) only if \(x=O(\sqrt n/m)\).
Equating the two bounds on \(x\) gives \(m^{2+\alpha}\asymp n\).

For independent observations a third moment suffices in
\eqref{eq:independent}. Our proof needs slightly more. The summands
of the linearized sum are truncated at a level \(b\) with
\(nb^{-p}\asymp(1+x)^3/\sqrt n\), and both the variance estimate and
the conjugate method require that \(b(1+x)/\sqrt n\) tend to zero as
a power of \(n\). At \(p=4\) the condition on the lag window is
\(\omega<1/2\). For smaller \(p\) our bound for a single lag sum is
weaker, and the window must be shorter. A window of order
\((\log n)^{2/\alpha}\) is always admitted.

\subsection{The choice of truncation level}\label{sec:levels}

The multiplier in \eqref{eq:default} can grow arbitrarily slowly.
We now determine how quickly it may grow. To cover fixed and
sample-size-dependent choices in a single statement, we consider
levels of the form
\begin{align}
 A_n(V)&=\max\{A,\kappa_n D_n(V)^2\},\qquad \kappa_n\ge0,\quad\kappa_n=o(m),\notag\\
 &\liminf_{n\to\infty}\max\{A,\kappa_n\sigma^2\}>|H_X|.
 \label{eq:levels}
\end{align}
Here \(A\) is either a nonnegative constant or \(\log(n+1)\), and
\(\kappa_n\) is deterministic.

\begin{corollary}[Other truncation levels]\label{cor:log}
Under the assumptions on \(X\), \(m\) and \(w\) in
Theorem~\ref{thm:main}, each of its conclusions holds on the full
stated range for every level of the form \eqref{eq:levels} with
\begin{align}
 \kappa_n=O(m^{1-\alpha}\log n).
 \label{eq:limit}
\end{align}
The constant \(c_\star\) may depend on the implied constant in
\eqref{eq:limit}. For a general level of the form \eqref{eq:levels}
the estimate holds for
\begin{align*}
 0\le x\le c_\star\min\biggl\{m^{\alpha/2},\frac{\sqrt n}{m},
                     \sqrt{\frac{m\log n}{1+\kappa_n}}\biggr\}.
\end{align*}
For the median rule \eqref{eq:median-rule} and \(p>10/3\) it holds
for \(n^{\gamma}\le m\le n^{2/7-\gamma}\) and
\(0\le x\le c_\star\min\{m^{\alpha/2},\sqrt n/m^{7/4}\}\).
\end{corollary}

For example, \(A_n=\log(n+1)\) works throughout the range.
A fixed multiplier works if \(\kappa\sigma^2>|H_X|\).
No universal constant can ensure this inequality, even for a
Gaussian moving average of order one (Section~\ref{sec:correction}).
Decay faster than exponential is covered by taking \(\alpha=1\).

\begin{proposition}[Sharpness of the multiplier bound]\label{prop:multsharp}
There is a centered stationary one-dependent process satisfying
\eqref{eq:model} for all \(3<p\le4\) and \(0<\alpha\le1\), with
\(\sigma^2=1\), for which the following holds. Let \(0<\alpha\le1\), let
\(m\asymp n^{1/(2+\alpha)}\) and \(w\) be as in Theorem~\ref{thm:main},
and let \(A_n=\kappa_n D_n^2\), where
\(\kappa_n\to\infty\) and \(\kappa_n=o(m)\). If
\begin{align*}
 \limsup_{n\to\infty}\frac{\kappa_n}{m^{1-\alpha}\log n}=\infty,
\end{align*}
then for each \(c_0>0\), at \(x=c_0 m^{\alpha/2}\),
\begin{align*}
 \limsup_{n\to\infty}\frac{\P\{T_n\ge x\}}{\barPhi(x)}=\infty .
\end{align*}
\end{proposition}

\subsubsection{Choosing the level by comparing two block lengths}
The constant \(H_X\) can also be estimated directly. By stationarity
and \eqref{eq:block-weight},
\begin{align}
 2m\biggl(\frac{\Var S_{2m}}{2m}-\frac{\Var S_m}m\biggr)
 =2\Cov(S_m,S_{2m}-S_m)\longrightarrow H_X .
 \label{eq:join}
\end{align}
Indeed, joining two adjacent blocks adds the products of observations
on opposite sides of the boundary. Exactly \(h\) such pairs have
lag \(h\le m\). The remaining pairs have total absolute covariance
bounded by \(\sum_{h>m}h|\gamma_X(h)|\).
Politis and White \cite[\S3.2]{PolitisWhite} estimate the same weighted
covariance sum in selecting a block length for the bootstrap.

Take disjoint consecutive batches \(I\) of length
\(B=2m\lfloor m^{5/2}\rfloor\). For \(j=m,2m\) divide each batch
into consecutive blocks \(J\) of length \(j\). With
\(\bar V_I=|I|^{-1}\sum_{k\in I}V_k\), put
\begin{align*}
 D_{I,j}(V)^2&=\frac1B\sum_J\biggl(\sum_{k\in J}(V_k-\bar V_I)\biggr)^2,\\
 M_I(V)&=D_{I,m}(V)^2+2m\bigl|D_{I,2m}(V)^2-D_{I,m}(V)^2\bigr|.
\end{align*}
The second term estimates \(|H_X|\), and the first supplies a margin
of \(\sigma^2\). The level is then defined by
\begin{align}
 \widetilde A_n(V)=\operatorname*{median}_{I} M_I(V),\qquad
 A_n(V)=\min\{\widetilde A_n(V),\sqrt m\,D_n(V)^2\}.
 \label{eq:median-rule}
\end{align}
The median is taken over the complete batches only. For an even
number of batches we average the two central values, and if no batch
is complete we take \(A_n=D_n^2\). The cap ensures
\(\widehat v_n\ge(1-m^{-1/2})D_n^2\).
This batch length permits \(m\asymp n^{1/4}\) in the next theorem
while still leaving a growing number of batches. The blocks of
Theorem~\ref{thm:main} are too long for the median rule.
Corollary~\ref{cor:log} gives its range for shorter blocks.

\subsection{Wasserstein distance}\label{sec:wasserstein}

For a relative tail estimate the error of approximation must be
small compared with the tail itself. A bound on the \(p\)th moment
of that error can be enough for \(\W_p\), even when it gives little
information about relative probabilities.

\begin{theorem}[Wasserstein distance under polynomial decay]\label{thm:transport}
Let \(X\) be centered and strictly stationary as in \eqref{eq:two-sided},
with \(\sigma^2>0\). Let \(4\le p<\infty\), \(X_0\in L^p\), and suppose
that for some \(2\le a\le3\),
\begin{align}
 \theta_{j,p}\le C(1+j)^{-1-a},\qquad
 m\asymp n^{1/(2a)},\qquad w=m .
 \label{eq:power}
\end{align}
Let \(T_{n,h}\) be defined by \eqref{eq:regularized} with
\(h_n=1/\log(n+1)\) and the level \eqref{eq:default}. Then, for all
sufficiently large \(n\),
\begin{align}
 \W_q\bigl(\mathcal L(T_{n,h}),N(0,1)\bigr)
 \le C_p n^{-1/2},\qquad 1\le q\le p .
 \label{eq:rate}
\end{align}
The conclusion also holds for levels of the form \eqref{eq:levels}
with \(\kappa_n=O(m/\log(n+1))\), and for the median rule
\eqref{eq:median-rule}. If \(a>2\), the median rule may also be used
with batches of length \(B=2m^4\).
\end{theorem}

The interval of exponents in \eqref{eq:power} describes a choice of
block length. In particular,
\begin{align*}
 m\asymp n^{1/6}&\quad\text{allows}\quad \theta_{j,p}=O(j^{-4}),\\
 m\asymp n^{1/5}&\quad\text{allows}\quad \theta_{j,p}=O(j^{-7/2}),\\
 m\asymp n^{1/4}&\quad\text{allows}\quad \theta_{j,p}=O(j^{-3}).
\end{align*}
In each case the lag window is the block length, and the proof
requires a tail estimate for the window observations only up to a
constant multiple of \(\sqrt{\log n}\).

As in \cite[(2.6)]{thm:cramer:m:dep:truncated}, write
\begin{align}
 \Theta_{a,p}=\|X_0\|_p+
     \sum_{j\ge1}j^a\sup_{\ell\ge j}\theta_{\ell,p}.
 \label{eq:weighted}
\end{align}
Finiteness of \(\Theta_{a,p}\) implies the power bound in
\eqref{eq:power}, by summing from \(\lceil j/2\rceil\) to \(j\). The
converse can fail, for instance when
\(\theta_{j,p}\asymp j^{-1-a}\).
In particular, at \(m\asymp n^{1/6}\) the endpoint
\(\Theta_{3,p}<\infty\) suffices.
For a given block length in \eqref{eq:power}, even a logarithmic
increase in the dependence coefficients can change the rate.
Theorem~\ref{thm:lower} computes the leading term for a Gaussian
moving average. Proposition~\ref{prop:sharp} explains the different
restriction \(q\le p\), which can persist under geometric decay.

For the classical i.i.d.\ sum the denominator is the square root of
the sum of squares. In this case the following bound is a consequence
of the moderate deviation theorem of Jing, Shao, and Wang \cite{JingShaoWang}.

\begin{corollary}[The classical i.i.d.\ self-normalized sum]\label{cor:classical-iid}
Let \(X_1,X_2,\ldots\) be i.i.d.\ with \(\E X_1=0\),
\(\E X_1^2>0\), and \(\E|X_1|^3<\infty\). Write
\(S_n=\sum_{k=1}^n X_k\) and \(Q_n=\sum_{k=1}^n X_k^2\), and take
\(S_n/\sqrt{Q_n}=0\) when \(Q_n=0\). For each fixed \(1\le q<\infty\),
\begin{align*}
 \W_q\bigl(\mathcal L(S_n/\sqrt{Q_n}),N(0,1)\bigr)
 &\le \frac{C_q}{\sqrt n},\qquad n\ge1 ,
\end{align*}
where \(C_q\) may depend on the law of \(X_1\).
\end{corollary}

For one-dependent observations the covariance at lag one enters the
Gaussian variance, since \(Q_n/n\) estimates \(\gamma_X(0)\).
Here one-dependence means that the observations up to time \(k\) are
independent of those from time \(k+2\) onwards, for every \(k\).
Theorem~3.1 of Gao, Shao, and Shi \cite{GaoShaoShi} gives the
following consequence for the same denominator.

\begin{corollary}[The classical one-dependent sum]\label{cor:classical-one}
Let \(X\) be centered, strictly stationary and one-dependent, with
\(\E|X_0|^4<\infty\), \(\gamma_X(0)>0\), and
\(\gamma_X(0)+2\gamma_X(1)>0\). Define \(a_n>0\) by
\begin{align*}
 a_n^2&=\frac{\Var S_n}{\E Q_n}
 =1+2(1-1/n)\frac{\gamma_X(1)}{\gamma_X(0)} .
\end{align*}
With the same convention when \(Q_n=0\), for each fixed \(1\le q<\infty\),
\begin{align*}
 \W_q\bigl(\mathcal L(S_n/\sqrt{Q_n}),N(0,a_n^2)\bigr)
 &\le C_q n^{-1/4}.
\end{align*}
The conclusion also holds with the limiting variance
\(1+2\gamma_X(1)/\gamma_X(0)\).
\end{corollary}

The factor \(n^{-1/4}\) comes from the relative tail estimate in
\cite[Theorem~3.1]{GaoShaoShi}. The passage to \(\W_q\) keeps that rate
at every fixed order.

\subsection{Finite windows and logarithmic tail levels}\label{sec:endpoint}

We first prove the same tail estimate for both theorems. To do so,
we replace each observation by its conditional mean given the nearby
innovations. The two proofs differ in how accurately we must
approximate the original statistic. Put
\begin{align}
 \mathcal F_i^j=\sigma(\varepsilon_k:i\le k\le j),\qquad
 d=\lfloor m/2\rfloor,\qquad
 X_{k,d}=\E(X_k\mid\mathcal F_{k-d}^{k+d}) .
 \label{eq:preliminary}
\end{align}
Thus \(X_{k,d}\) is the approximation of \(X_k\) by finite memory in
\cite[(5.3)]{thm:cramer:m:dep:truncated}, with the radius \(d\)
determined by the block length \(m\).
Write \(X_{\cdot,d}=(X_{k,d})_{k\in\mathds Z}\).
Each \(X_{k,d}\) depends on a window of innovations. Two such windows
are disjoint if their centers are more than \(2d\) sites apart.
In particular, block sums separated by a full block are independent.
The conditional means need not be stationary, since the functions
\(g_k\) may vary with \(k\).

\begin{proposition}[The finite-window estimate]\label{prop:window}
Let \(X\) be centered and strictly stationary as in \eqref{eq:two-sided},
with \(\sigma^2>0\), and let \(\eta=\pm1\).
\begin{enumerate}
\item[\textup{(i)}] Suppose \(X_0\in L^4\) and
\begin{align}
 \theta_{j,4}\le C(1+j)^{-1-a},\qquad
 m\asymp n^{1/(2a)},\qquad w=m,\qquad 2\le a\le3.
 \label{eq:window-assumptions}
\end{align}
Let the level be \eqref{eq:default} or the median rule as in
Theorem~\ref{thm:transport}. Then, for every fixed \(D>0\),
\begin{align}
 \frac{\P\{\eta T_n(X_{\cdot,d})\ge x\}}{\barPhi(x)}
 =1+O_D\!\biggl(\frac{1+x^3}{\sqrt n}\biggr),
 \qquad 0\le x\le D\sqrt{\log(n+1)}+1 .
 \label{eq:md}
\end{align}
\item[\textup{(ii)}] Suppose \eqref{eq:model},
\(n^{\gamma}\le m\le n^{1/2-\gamma}\) for some \(\gamma>0\), and
\((\log n)^{2/\alpha}\le w\le m^{\omega}\) for some
\(0<\omega<2(p-3)/p\).
Let the level be
\eqref{eq:default}. Then there is \(c_\star>0\) such that the
estimate in \eqref{eq:md} holds for
\begin{align}
 0\le x\le c_\star\min\bigl\{\sqrt m,\,\sqrt n/m\bigr\}.
 \label{eq:window-range}
\end{align}
For the median rule \eqref{eq:median-rule}, \(p>10/3\) and
\(m\le n^{2/7-\gamma}\), it holds for
\(0\le x\le c_\star\min\{\sqrt m,\sqrt n/m^{7/4}\}\).
\end{enumerate}
For levels of the form \eqref{eq:levels} these estimates hold on the
same ranges, subject to
\begin{align*}
 (A+\kappa_n)x^2/m\le
 \begin{cases}
 D'&\text{in \textup{(i)}},\\
 c'\log n&\text{in \textup{(ii)}},
 \end{cases}
\end{align*}
where \(D'>0\) is arbitrary and fixed, and \(c'>0\) is sufficiently
small. In \textup{(i)} the implicit constant may also depend on \(D'\).
All assertions hold also for strict tails and for \(T_{n,h}\).
\end{proposition}

Part~(i) admits every level in Theorem~\ref{thm:transport}, and its
logarithmic range suffices for the quantile argument. In part~(ii)
we have \(x^3\le c_\star^3\sqrt n\) throughout
\eqref{eq:window-range}, so that the relative error is bounded. The
two terms of the minimum are of the same order at
\(m\asymp n^{1/3}\).

\begin{corollary}[All fixed Wasserstein orders]\label{cor:finite}
Suppose that the assumptions of Proposition~\ref{prop:window}(i) hold,
and let the level be any of those in Theorem~\ref{thm:transport}.
Then, for every fixed \(1\le q<\infty\) and all sufficiently large
\(n\),
\begin{align*}
 \W_q\bigl(\mathcal L(T_{n,h}(X_{\cdot,d})),N(0,1)\bigr)
 \le C_q n^{-1/2}.
\end{align*}
The same bound holds for \(T_{n,h}(X)\) if each observation depends only
on the innovations within a fixed distance of its index, or if \(X\)
is one-dependent and satisfies \eqref{eq:model} with \(p=4\).
\end{corollary}

For i.i.d.\ observations take \(\varepsilon_k=X_k\). Then \(X_{k,d}=X_k\)
for every \(d\ge0\). Likewise the window contains both innovations of
\(X_k=g(\varepsilon_{k-1},\varepsilon_k)\) as soon as \(d\ge1\).
One-dependence is more general than a stationary block-factor
representation, as the example of Holroyd and Liggett
\cite{HolroydLiggett} shows. For one-dependent observations the
independence of sums over separated intervals gives the required
moments. For the rate we also need the relative tail estimate at
logarithmic levels.

For the original observations under polynomial decay, such a tail
estimate requires more care. Put
\begin{align*}
 \tau_p(d)=\sum_{j>d}\theta_{j,p}.
\end{align*}
The two additional assumptions below control, respectively, sums of
approximation errors and errors in the individual lag products.

\begin{proposition}[Logarithmic levels for the original observations]\label{prop:logrange}
Suppose that the assumptions of Proposition~\ref{prop:window}(i) hold,
and let the level be any of those in Theorem~\ref{thm:transport}.
Suppose further that, for some \(p>2\), \(X_0\in L^p\) and
\begin{align}
 \tau_p(d)=O(n^{-3/4}),\qquad
 m\sup_k\|X_k-X_{k,d}\|_p=O(n^{-1}) .
 \label{eq:logconditions}
\end{align}
Then for either sign \(\eta=\pm1\),
\begin{align*}
 \frac{\P\{\eta T_{n,h}(X)\ge x\}}{\barPhi(x)}
 =1+O\!\biggl(\frac{1+x^3}{\sqrt n}\biggr),
 \qquad 0\le x\le\sqrt{(p/2-1)\log n}.
\end{align*}
The same conclusion holds for strict tails.
\end{proposition}

For instance, at \(m\asymp n^{1/6}\) the assumptions
\eqref{eq:logconditions} follow from \(\Theta_{13/2,p}<\infty\)
by \eqref{eq:win} below. Section~\ref{sec:polytails} shows that the
constant in front of \(\sqrt{\log n}\) matters. The Wasserstein rate
may hold even when the ratio of the two tail probabilities diverges
at a larger multiple of \(\sqrt{\log n}\).

\subsection{Why the moment restriction persists under dependence}\label{sec:obstruction}

Why does the range of orders in Theorem~\ref{thm:transport} stop
at \(p\)? Even under geometric decay, a single random shift can
persist throughout the sample. Write \(V+c=(V_1+c,\ldots,V_n+c)\).
Subtracting the sample mean cancels \(c\) in the centered block
sums and in the autocovariances. Each batch uses its own sample
mean, so all our choices of \(A_n\) are translation invariant.
Consequently
\begin{align}
 \widehat v_n(V+c)=\widehat v_n(V),\qquad
 T_{n,h}(V+c)=T_{n,h}(V)+\frac{\sqrt n\,c}{\widehat s_n(V)} .
 \label{eq:common-shift}
\end{align}

When the mean is unknown, the observations alone cannot distinguish
a common shift from a change of mean. Let \(Y_i=\mu+X_i\) and write
\(\mathcal L_\mu\) and \(\E_\mu\) for the corresponding law and
expectation. For Borel measurable estimates of location
\(\widehat\mu_n:\R^n\to\R\) and scale
\(\widehat\sigma_n:\R^n\to(0,\infty)\), put
\begin{align*}
 U_n(\mu)=\frac{\sqrt n\,\bigl(\widehat\mu_n(Y)-\mu\bigr)}
                  {\widehat\sigma_n(Y)},\qquad Y=(Y_1,\ldots,Y_n).
\end{align*}
The usual translation requirements are
\begin{align*}
 \widehat\mu_n(y+c)=\widehat\mu_n(y)+c,\qquad
 \widehat\sigma_n(y+c)=\widehat\sigma_n(y)
 \qquad(y\in\R^n,\ c\in\R).
\end{align*}

\begin{proposition}[Studentization at an unknown mean]\label{prop:sharp}
Fix \(2\le p<\infty\) and \(0<\rho<1\). There is a centered, strictly
stationary causal process \(X\) with \(\|X_0\|_p<\infty\), \(\sigma^2>0\)
and \(\theta_{j,p}\le C_p\rho^{j/p}\) for \(j\ge1\).
For this process, every \(n\ge1\) and every \(p<q<\infty\), any
translation-equivariant location estimate and translation-invariant
scale satisfy
\begin{align*}
 \E_\mu|U_n(\mu)|^q=\infty,\qquad \mu\in\R .
\end{align*}
For arbitrary location and scale estimates as above,
\begin{align*}
 \sup_{\mu\in\R}\W_q\bigl(\mathcal L_\mu(U_n(\mu)),N(0,1)\bigr)=\infty .
\end{align*}
\end{proposition}

\noindent\emph{Remark.}
For the sample mean and the block scale \(\widehat s_n\),
\eqref{eq:common-shift} gives \(U_n(\mu)=T_{n,h}(X)\).
The first assertion applies for every deterministic \(h_n>0\)
and every one of our truncation rules. For \(h_n=1/\log(n+1)\)
and \(p\ge4\),
Theorem~\ref{thm:transport} gives the \(n^{-1/2}\) rate at \(q=p\)
for this same process.

For arbitrary estimators the range of the supremum matters. Under
the assumptions on \(X\) in Theorem~\ref{thm:main}, a scale that also
uses \(|\bar Y_n|\) gives the \(n^{-1/2}\) rate in every fixed
\(\W_q\) on each bounded interval of means
(Section~\ref{sec:bounded-means}).

At known mean zero we could leave the block sums uncentered. A common
shift would then enter the denominator. Indeed, for a fixed level
\(A\), Cauchy--Schwarz gives \(S_n^2\le L\sum_\ell B_\ell^2\), whence
\begin{align*}
 \frac{S_n^2}{n\max\{h_n,\,n^{-1}\sum_{\ell=1}^L B_\ell^2+
                          \clip_{A/m}(R_n)\}}
 \le L\biggl(1+\frac{A}{m h_n}\biggr).
\end{align*}
This gives all moments at each fixed \(n\). The rate \(n^{-1/2}\)
in \(\W_q\) for \(q>p\) would require a further argument.

For the classical ratio the deterministic bound is
\(|S_n|/\sqrt{Q_n}\le\sqrt n\). A long stretch of large observations
can still slow convergence.

\begin{proposition}[The classical denominator under weak dependence]\label{prop:classical-dependent}
Let \(2\le p<\infty\) and \(1\le q<\infty\) with \(q>p-2\). There is
a centered stationary causal process with \(\|X_0\|_p<\infty\),
\(\theta_{j,p}\le Ce^{-cj}\) and \(\sigma^2>0\), such that
\begin{align*}
 \sqrt n\,\W_q\bigl(\mathcal L(S_n/\sqrt{Q_n}),
                     N(0,\sigma^2/\gamma_X(0))\bigr)\longrightarrow\infty .
\end{align*}
\end{proposition}

When \(p\ge4\) and \(p-2<q\le p\), Theorem~\ref{thm:transport} gives
the \(n^{-1/2}\) rate for the block-studentized sum of these very
observations. For \(q>p\), the construction can also give an infinite
\(q\)th moment for the block-studentized sum, by \eqref{eq:common-shift}.

\subsection{Confidence intervals}\label{sec:inference}

Let \(V_k=\mu+X_k\). By \eqref{eq:common-shift} the unknown mean
cancels from the estimated variance. When this estimate is positive
put
\begin{align*}
 \mathcal C_n(x)
 =\bigl[\bar V_n-x\sqrt{\widehat v_n(V)/n},\,
         \bar V_n+x\sqrt{\widehat v_n(V)/n}\bigr],
 \qquad x>0 ,
\end{align*}
and put \(\mathcal C_n(x)=\R\) otherwise, in accordance with
\eqref{eq:statistic}.

\begin{corollary}[Berry--Esseen bound and coverage probabilities]\label{cor:inference}
Under the assumptions of Theorem~\ref{thm:main},
\begin{align*}
 \sup_{t\in\R}\bigl|\P\{T_n(X)\le t\}-\Phi(t)\bigr|&\le Cn^{-1/2},\\
 \P\{\mu\notin\mathcal C_n(x)\}
 &=2\barPhi(x)\biggl\{1+O\!\biggl(\frac{1+x^3}{\sqrt n}\biggr)\biggr\}.
\end{align*}
The second estimate holds for positive \(x\) throughout the range of
the corresponding tail bound. Both estimates hold for the levels in
Corollary~\ref{cor:log}.
\end{corollary}

For a nominal error probability \(n^{-b}\) with \(b>0\) fixed, the
quantile is \(x=\Phi^{-1}(1-n^{-b}/2)=O(\sqrt{\log n})\).
The relative error is \(O((\log n)^{3/2}/\sqrt n)\).
For \(m\asymp n^{1/(2+\alpha)}\) and \eqref{eq:default}, take instead
\(x=n^\delta\) with \(0<\delta<\alpha/(4+2\alpha)\). Mills' ratio gives
\begin{align*}
 2\barPhi(n^\delta)\sim\sqrt{\frac2\pi}\,n^{-\delta}
                       \exp(-n^{2\delta}/2).
\end{align*}
Here an absolute error of order \(n^{-1/2}\) would exceed the nominal
probability of missing the mean. Corollary~\ref{cor:inference} gives
\begin{align*}
 \frac{\P\{\mu\notin\mathcal C_n(n^\delta)\}}{2\barPhi(n^\delta)}
 =1+O(n^{3\delta-1/2}).
\end{align*}

\section{Proofs}\label{sec:proofs}

We first prove Proposition~\ref{prop:window}. Its use in the two main
theorems is quite different. For Theorem~\ref{thm:main} the probability
of an error in replacing \(X_k\) by \(X_{k,d}\) must be small compared
with the normal tail at the level in question.
For Theorem~\ref{thm:transport} we couple the window statistic to a
normal variable first. We can then estimate the effect of restoring
the omitted innovations in \(L^p\).

Sections~\ref{sec:estimator} and~\ref{sec:approximation} contain
preliminaries.
Sections~\ref{sec:reduction}--\ref{sec:multiplier} prove
Proposition~\ref{prop:window}: first on the event that no block is
exceptional, then on its complement, and finally for growing
truncation levels. Section~\ref{sec:transfer} treats the median rule
and returns to the original observations, which proves
Theorem~\ref{thm:main}. The Wasserstein bounds are proved in
Section~\ref{sec:transport}, the results on the moment restriction
in Section~\ref{sec:unknown-mean}, and Section~\ref{sec:examples}
contains the examples.

\subsection{The bias of the block variance estimate}\label{sec:estimator}

The bias in \eqref{eq:block-weight} matters even for Gaussian variables.
Take \(X_k=\varepsilon_k+\vartheta\varepsilon_{k-1}\), with \(\vartheta>0\)
and independent standard normal innovations. Only lag one contributes
to the bias. Thus \(\E S_j^2/j=\sigma^2-2\vartheta/j\), where
\(\sigma^2=(1+\vartheta)^2\). If we used the exact mean block variance
in the denominator, we would get
\begin{align*}
 \P\biggl\{\frac{S_n}{\sqrt{n\,\E S_m^2/m}}\ge x\biggr\}
 =\barPhi\biggl(x\sqrt{\frac{\sigma^2-2\vartheta/m}{\sigma^2-2\vartheta/n}}\biggr).
\end{align*}
At a fixed \(x>0\) the displacement has order \(1/m\), and so does
the error in the probability. At \(x=t\sqrt m\) the same displacement
changes the exponent in the normal density by order one. Indeed,
\begin{align*}
 x^2-x^2\frac{\sigma^2-2\vartheta/m}{\sigma^2-2\vartheta/n}
 =\frac{2\vartheta t^2(1-m/n)}{\sigma^2-2\vartheta/n}
 \longrightarrow \frac{2\vartheta t^2}{\sigma^2}.
\end{align*}
By Mills' ratio, the actual tail divided by \(\barPhi(t\sqrt m)\)
tends to \(\exp(\vartheta t^2/\sigma^2)\).
For \(t=\sigma\sqrt{(\log 2)/\vartheta}\) the actual tail is
asymptotically twice the nominal one.

\subsubsection{Why the correction must be truncated}\label{sec:correction}
Fix a sample \(V\). Add \(u\) to \(V_j\) and subtract \(u\) from
\(V_{j+h}\), where both sites lie in the same full block and
\(1\le h\le\min\{w,m-1\}\). Denote the resulting sample by \(V(u)\). The mean
and all block sums stay fixed, including those used for the median.
Exactly one lag product contains both changed entries. Hence
\begin{align*}
 R_n(V(u))-R_n(V)=-\frac{2h}{mn}u^2+O(|u|),
       \qquad |u|\longrightarrow\infty .
\end{align*}
For large \(|u|\) the untruncated variance estimate is negative.
Every level we consider stays fixed under this perturbation.
Truncation stops the decrease at \(-A_n(V)/m\) in the correction
and leaves the block squares available in \eqref{eq:floor}.

A level that is too small can itself introduce bias.
Take \(X_k=\varepsilon_k-\vartheta\varepsilon_{k-1}\) with
\(0<\vartheta<1\), again with independent standard normal innovations.
Then
\begin{align*}
 \sigma^2=(1-\vartheta)^2,\qquad
 H_X=-2\vartheta,\qquad
 \frac{|H_X|}{\sigma^2}=\frac{2\vartheta}{(1-\vartheta)^2}.
\end{align*}
This last ratio equals four at \(\vartheta=1/2\) and is unbounded
as \(\vartheta\uparrow1\). Suppose \(A_n=\kappa D_n^2\) with
\(2\vartheta>\kappa\sigma^2\). Take \(n=m^5\).
The Gaussian block sums are one-dependent, and centering subtracts
\(m\bar X_n^2\) from the uncentered block variance. Thus
\(\E D_n^2=\sigma^2+2\vartheta/m+O(m/n)\) and
\(\Var(D_n^2)=O(m/n)\). By \eqref{eq:floor},
\(\widehat v_n\ge(1-\kappa/m)D_n^2\), and the expectation of the
right-hand side is \(\sigma^2+(2\vartheta-\kappa\sigma^2)/m+O(m^{-2})\).
For \(0<c<2\vartheta-\kappa\sigma^2\), Chebyshev's inequality
therefore gives \(\P\{\widehat v_n<\sigma^2+c/m\}=O(m^3/n)=o(1/m)\).
The numerator \(S_n/\sqrt n\) is exactly Gaussian with variance
\(\sigma^2+2\vartheta/n\). Comparing its tail at \(x\sqrt{\sigma^2+c/m}\)
with \(\barPhi(x)\) gives
\(\barPhi(x)-\P\{T_n\ge x\}\ge c'/m\) uniformly on \(1\le x\le2\),
also with the variance floor \(h_n\). Since \(\W_1\) is the \(L^1\)
distance between the distribution functions, integrating over this
interval gives a lower bound of the same order in \(\W_1\).

\subsubsection{The size of the random error}\label{sec:variance-floor}
For \(x\ge0\), Mills' inequalities give
\begin{align}
 \frac{\barPhi(x+t)}{\barPhi(x)}
 =1+O\bigl((1+x)|t|\bigr),\qquad |t|\le(1+x)^{-1}.
 \label{eq:tail-shift}
\end{align}
Thus the relative error in \eqref{eq:main} allows a displacement
of order \((1+x)^2/\sqrt n\) in the threshold.
At \(x=1\) this is much smaller than the typical fluctuation of
the estimated variance. Indeed, for independent \(N(0,\sigma^2)\)
observations and \(n=Lm\), the variance of \(n^{-1}\sum_\ell B_\ell^2\)
is \(2\sigma^4m/n\).
Before centering and truncation the correction adds nonnegative
coefficients to the products \(X_iX_j\), \(i<j\).
These products are pairwise uncorrelated and orthogonal to the
squares. The sum of the squared coefficients in the correction
is \(O(m/n)\). The variance of the full quadratic form is therefore
still of order \(m/n\). We shall retain its linear contribution in
the numerator by using \eqref{eq:sqrt}.

\subsection{Approximating the observations}\label{sec:approximation}

For any interval \(I\) let \(S_I(V)=\sum_{k\in I}V_k\).
We need both the approximation at a single site and the error in an
interval sum. For an integer \(r\ge0\), set
\begin{align*}
 X_{k,r}=\E(X_k\mid\mathcal F_{k-r}^{k+r}),\qquad
 X_{\cdot,r}=(X_{k,r})_{k\in\mathds Z}.
\end{align*}
As in \eqref{eq:preliminary}, the second index is the radius of the
window.
For \(p\ge2\), \(X_0\in L^p\) and \(\tau_p(0)<\infty\),
the window bounds of
\cite[Lemma~5.1]{thm:cramer:m:dep:truncated} give
\begin{align}
 \sup_k\|X_k-X_{k,r}\|_p
 &\le C_p\biggl(\sum_{j>r}\theta_{j,p}^2\biggr)^{1/2},\notag\\
 \|S_I(X)-S_I(X_{\cdot,r})\|_p
 &\le C_p\sqrt{|I|}\,\tau_p(r).
 \label{eq:win}
\end{align}
The distinction between the two bounds will be useful. Under the power
assumption in \eqref{eq:power}, the first right-hand side is
\(O(r^{-a-1/2})\)
and the second is \(O(\sqrt{|I|}\,r^{-a})\). Under \eqref{eq:model}
one may replace the powers of \(r\) by \(Ce^{-c r^\alpha}\), for the
exponent \(p\) given there.

To see where these bounds come from, note that increasing the radius
from \(j-1\) to \(j\) adds the martingale difference
\begin{align*}
 X_{k,j}-X_{k,j-1}
 =\E(X_k-X_k^{(j,')}\mid\mathcal F_{k-j}^{k+j}).
\end{align*}
Squaring the norms of these differences and summing gives the
first bound by the martingale moment inequality. For an interval
sum at a fixed \(j\), reveal first the left endpoint of each
window and then the right endpoint, with the interior already known.
The first differences, summed over \(k\), are reverse martingale
differences with respect to the left endpoints. The second are
martingale differences with respect to the right endpoints.
Each difference has \(L^p\) norm at most
\(2\theta_{j,p}\) by conditioning. Applying the moment
inequality to the two sums and adding over \(j>r\) gives the second
bound in \eqref{eq:win}.

Window conditioning cannot increase the coupled differences.
For a retained pair of innovations, integrate out the same omitted
innovations before and after the replacement and use Jensen's
inequality. For an omitted pair the difference is zero.
Clipping at a fixed level also contracts differences, and subtracting
the expectation preserves them. Thus \eqref{eq:win} applies with
the same bounds to these transformed variables.

For any centered sequence \(V\) obtained in this way, as well as for
\(X\) itself, the power assumption gives
\begin{align}
 \biggl\|\sum_i w_iV_i\biggr\|_p
 \le C_p\biggl(\sum_i w_i^2\biggr)^{1/2},\qquad
 |\Cov(V_i,V_{i+h})|\le C(1+|h|)^{-1-a}
 \label{eq:proj}
\end{align}
for deterministic weights of finite support. To see this, project
onto successive innovations using
\begin{align*}
 P_jV_i=\E(V_i\mid\mathcal F_{-\infty}^j)
          -\E(V_i\mid\mathcal F_{-\infty}^{j-1}).
\end{align*}
Replacing the pair at distance \(|j-i|>0\) removes the dependence
on \(\varepsilon_j\), so
\(\|P_jV_i\|_p\le 2\theta_{|j-i|,p}\).
At \(j=i\) use \(2\|V_i\|_p\). For a fixed difference \(j-i\)
the projections form a martingale difference sequence as \(i\)
varies. The moment inequality followed by summation over differences
gives the first bound, which only needs \(\tau_p(0)<\infty\).
By orthogonality the covariance is bounded by the convolution of
two copies of \((1+|j|)^{-1-a}\). Splitting the sum according to
which distance is at least \(|h|/2\) gives the second bound.

In particular the variance per site of an interval sum of the window
observations tends to \(\sigma^2\) uniformly in the position of the
interval as its length and \(m\) tend to infinity. The same holds
if we clip the observations at a level tending to infinity and
center them. At each fixed lag the covariance tends uniformly to
\(\gamma_X(h)\) by \(L^2\) convergence. The summable bound in
\eqref{eq:proj} controls the remaining lags.

\subsection{The finite-window estimate}\label{sec:reduction}

We first treat the levels in \eqref{eq:levels}, including
\eqref{eq:default}. For the median we shall also need the same
estimate when \(R_n\) is projected onto a fixed interval
\([-A_1/m,A_2/m]\), with \(\min(A_1,A_2)>|H_X|\).
We begin the proof of Proposition~\ref{prop:window} on the event
that no single block makes an unusually large contribution.
On this event the variance estimate can be linearized. For the other
samples we shall use the fact that a large block contributes its
entire centered square to the denominator.

Throughout Sections~\ref{sec:reduction}--\ref{sec:multiplier} we are
in one of the two cases of Proposition~\ref{prop:window}, and \(x_n\)
denotes the endpoint of the range in question.
\begin{itemize}
\item[\textup{(P)}] \emph{Polynomial decay.} Here \(X_0\in L^4\),
\eqref{eq:window-assumptions} holds, and
\(x_n=D(1+\sqrt{\log(n+1)})\) with a fixed \(D\ge1\). We put \(p=4\).
\item[\textup{(E)}] \emph{Exponential decay.} Here \eqref{eq:model}
holds with some \(3<p\le4\), \(n^{\gamma}\le m\le n^{1/2-\gamma}\),
\((\log n)^{2/\alpha}\le w\le m^\omega\) with \(0<\omega<2(p-3)/p\),
and \(x_n=c_\star\min\{\sqrt m,\sqrt n/m\}\).
\end{itemize}
Thus \(p\) is the order of the moment assumption in either case.
In case (E) the bounds of Section~\ref{sec:approximation} hold in
\(L^p\) with every exponent \(a\), and we fix \(a\) so large that
\(m^{-a}\le C/n\). By the same proof, the covariances in
\eqref{eq:proj} are then at most \(C\exp(-c|h|^\alpha)\). The constant \(0<c_\star\le1\) will be
chosen small in the course of the proof. The constants \(c,C\) below
do not depend on it, but how large \(n\) must be may. In both cases,
for all large \(n\),
\begin{align}
 m(1+x)\le2c_\star\sqrt n,\qquad 0\le x\le x_n ,
 \label{eq:barrier}
\end{align}
where in case (P) every fixed \(c_\star>0\) is admitted. Moreover
\(x_n\le n^{1/6}\).

\subsubsection{Truncation and linearization}
We work at a given level \(x\). By Mills' inequalities a displacement
of order \((1+x)^2/\sqrt n\) in the normal argument costs a relative
error of order \((1+x^3)/\sqrt n\). This tells us how accurately we
must approximate the threshold in the studentized event.

Throughout the proof we use two cutoffs and an accuracy,
\begin{align}
 b_0&=c_b\biggl(\frac{\sqrt n}{1+x}\biggr)^{3/4},\qquad
 b=c_b\biggl(\frac{\sqrt n}{1+x}\biggr)^{3/p},\qquad
 \delta_x=n^{-1/4}\sqrt{1+x},\notag\\
 Z_i&=\clip_b(X_{i,d})-\E\clip_b(X_{i,d}).
 \label{eq:scales}
\end{align}
The \(p\)th moment gives \(\sum_{i=1}^n\P\{|X_{i,d}|>b\}\le Cnb^{-p}\).
Our choice makes \(nb^{-p}=c_b^{-p}(1+x)^3/\sqrt n\) of the order
of the desired relative error. Bennett's inequality, on the other
hand, will give the accuracy \(\delta_x\) in the variance estimate
only for summands bounded by a multiple of \(b_0^2\). For \(p=4\) the
two cutoffs coincide. For \(p<4\) we have \(b_0<b\), and the blocks
in between require a separate argument. We shall choose \(c_b\le1/3\)
small and then \(c_\star\le c_b^2\). By \eqref{eq:barrier},
\begin{align}
 m^3\le8c_\star^3c_b^{-4}\,b_0^4\le b_0^4,\qquad\text{and hence}\qquad
 m\le b_0^2\le b^2 .
 \label{eq:b-large}
\end{align}
Thus \(b_0\) is large compared with the standard deviation of a block
sum, which is of order \(\sqrt m\). The accuracy \(\delta_x\) will
suffice because the quadratic remainder in the threshold is then of
order \(x\delta_x^2\). By the definition of \(b\) and
\(x_n\le n^{1/6}\) we also have
\begin{align}
 \frac{(1+x)\,b}{\sqrt n}\le b^{-(p-3)/3},\qquad
 \frac{(1+x)\,b^{4-p}}{\sqrt n}\le b^{-4(p-3)/3},\qquad
 b\ge b_0\ge c\,n^{1/4}.
 \label{eq:tilt-cut}
\end{align}
Both ratios thus tend to zero as a power of \(n\). This is where we
need \(p>3\).

Let \(s^2=n^{-1}\Var S_n(Z)\). For a centered sequence \(V\), the
estimate with known mean zero and the untruncated correction is
\begin{align}
 v_n^\circ(V)=\frac1n\sum_{\ell=1}^L B_\ell(V)^2+R_n^\circ(V),
 \qquad
 R_n^\circ(V)=\frac2{mn}\sum_{h=1}^{w} h\sum_{i=h+1}^n V_i V_{i-h}.
 \label{eq:aux}
\end{align}
Assign each lag product to the block of its later observation. Write
\begin{align}
 \Gamma_\ell(V)&=\sum_{i\in I_\ell}\sum_{h=1}^{\min\{w,i-1\}}
 \frac hm\bigl(V_i V_{i-h}-\E V_iV_{i-h}\bigr),\notag\\
 W_\ell&=B_\ell(Z)^2-\E B_\ell(Z)^2+2\Gamma_\ell(Z).
 \label{eq:blocks}
\end{align}
We write \(\Gamma_\ell=\Gamma_\ell(Z)\) in this proof.
Then \(\sum_\ell W_\ell=n(v_n^\circ(Z)-\E v_n^\circ(Z))\).
Each \(W_\ell\) uses only innovations with indices between
\(\min I_\ell-w-d\) and \(\max I_\ell+d\). Since \(w\le m\) and
\(2d\le m\), the \(W_\ell\) are independent in each residue class
modulo three.

In the identity \eqref{eq:sqrt}, move the centered part of the
linear term to the numerator as in \cite[\S4]{JirakJEMS}.
The resulting sum is
\begin{align}
 F_x=S_n(Z)-\lambda_x\sum_\ell W_\ell,\qquad
 \lambda_x=\frac{x}{2s\sqrt n}.
 \label{eq:absorb}
\end{align}
Indeed, for \(s>0\) and any \(v\ge0\),
\begin{align}
 \frac{S_n(Z)}{\sqrt n}\ge x\sqrt v
 \quad\Longleftrightarrow\quad
 \frac{F_x}{s\sqrt n}
 &\ge x+\frac{x}{2s^2}
 \bigl\{\E v_n^\circ(Z)-s^2+v-v_n^\circ(Z)-(\sqrt v-s)^2\bigr\}.
 \label{eq:identity}
\end{align}
We shall use this with the variance computed from the window
observations. The three terms in braces account for bias, the use of
the actual variance estimate, and the quadratic remainder. We must
also account for the difference between the two numerators
\(S_n(X_{\cdot,d})\) and \(S_n(Z)\).

\subsubsection{Moments and tails of quadratic forms}
The block squares and the lag corrections are quadratic forms in the
clipped observations. We need a bound on their moments and, since the
observations may have fewer than four moments, on their tails. Both
are stated for an arbitrary cutoff.

\begin{lemma}[Quadratic forms]\label{lem:block-moments}
Let \(b\ge1\), and define \(Z_i\) as in \eqref{eq:scales}. Let
\(Q(Z)=\sum_{i,j}c_{ij} Z_i Z_j\) be a quadratic form on an interval
of length at most \(C_0m\), with \(|c_{ij}|\le1\). Then
\begin{align}
 \|Q(Z)\|_k\le C\bigl(m+m^{1/k}b^{2-p/k}\bigr),\qquad k=2,4 .
 \label{eq:quadratic}
\end{align}
Moreover, there is \(c>0\) such that, for every \(t\ge1\) with
\(\sum_{i,j}|c_{ij}|\le c\,t^{p/2}\),
\begin{align}
 \P\bigl\{|Q(Z)-\E Q(Z)|>t\bigr\}
 \le C\bigl(mt^{-p/2}+m^4t^{-4}\bigr).
 \label{eq:quadratic-tail}
\end{align}
The bound \eqref{eq:quadratic-tail} holds also with the window
observations \(X_{\cdot,d}\) in place of \(Z\). The constants may
depend on \(C_0\), but not on \(b\).
\end{lemma}

\begin{proof}
Write \(Z_{i,u}=\E(Z_i\mid\mathcal F_{i-u}^{i+u})\) and
\(Z_{\cdot,u}=(Z_{i,u})_i\).
Telescope \(Q(Z)\) over the radii \(u=1,2,4,\ldots\), stopping as
soon as \(u\ge d\). We may assume that the matrix of coefficients
is symmetric. Each increment \(Q(Z_{\cdot,u})-Q(Z_{\cdot,u/2})\) is then
the sum over \(i,j\) of
\begin{align*}
 c_{ij}\bigl(Z_{i,u}-Z_{i,u/2}\bigr)
       \bigl(Z_{j,u}+Z_{j,u/2}\bigr).
\end{align*}
For the initial term \(Q(Z_{\cdot,1})\) replace the smaller conditional
mean by zero. Both factors are centered and bounded by \(Cb\).
By \eqref{eq:win} their \(L^p\) norms are bounded by
\(Cu^{-a-1/2}\) and \(C\), respectively. Here we use that conditioning
on a window and clipping preserve the dependence bounds.

In the \(k\)th power, order the \(2k\) sites, allowing repetitions,
and separate them into groups wherever a gap exceeds \(2u\). Distinct
groups are independent, and a singleton gives zero. With \(g\) groups
there are \(O(m^g u^{2k-g})\) choices of sites. Indeed each group
has one freely chosen initial site, and successive gaps in the
group are at most \(2u\).

Consider a group of \(l\) factors \(Y_1,\ldots,Y_l\), each bounded by
\(Cb\). For weights \(0\le\alpha_i\le1\) with
\(\sum_i\alpha_i=\min\{l,p\}\), H\"older's inequality gives
\begin{align*}
 \E|Y_1\cdots Y_l|\le(Cb)^{(l-p)_+}\prod_{i=1}^l\|Y_i\|_p^{\alpha_i}.
\end{align*}
A group of size \(l\) thus costs at most \((l-p)_+\) powers of \(b\).
Since each group has at least two sites, the total power of \(b\) is
at most \((2k-2g+2-p)_+\), and
\(m^gb^{(2k-2g+2-p)_+}\le m^k+mb^{2k-p}\) for \(1\le g\le k\).
Put the weight one on the difference factors first. In case (P),
where \(p=4\ge k\), every difference factor receives it, and we gain
\(u^{-k(a+1/2)}\). In case (E) at least one of them does, and we gain
\(u^{-a-1/2}\) with \(a\) as large as we wish. The \(k\)th moment of
the increment is therefore at most
\begin{align*}
 Cu^{2k-\kappa}\bigl(m^k+mb^{2k-p}\bigr),\qquad
 \kappa=
 \begin{cases}
 k(a+1/2)&\text{in case (P)},\\
 a+1/2&\text{in case (E)}.
 \end{cases}
\end{align*}
Take \(k\)th roots and sum over the dyadic radii. The exponent of
\(u\) is \(2-\kappa/k<0\), since \(a\ge2\) in case (P) and \(a\) is
large in case (E). This proves \eqref{eq:quadratic}.

For \eqref{eq:quadratic-tail} put \(\tau=\sqrt t\). If \(b\le\tau\),
the bound follows from \eqref{eq:quadratic} with \(k=4\) and Markov's
inequality. Let \(b>\tau\), and define \(V_i\) as \(Z_i\) with the
cutoff \(\tau\) in place of \(b\). Outside an event of probability
\(Cm\tau^{-p}=Cmt^{-p/2}\), none of the \(X_{i,d}\) in the interval
exceeds \(\tau\) in absolute value. On the remaining event
\(Z_i=V_i+e_i\) with constants \(|e_i|\le C\tau^{1-p}\), and
\(|V_i|\le2\tau\), so that each product \(Z_iZ_j\) differs from
\(V_iV_j\) by at most \(C\tau^{2-p}\). By H\"older's inequality the
same is true of the expected products, since a product has a bounded
moment of order \(p/2\) and either factor is clipped with probability
\(O(\tau^{-p})\). Consequently \(Q(Z)-\E Q(Z)\) and \(Q(V)-\E Q(V)\)
differ by at most \(C\tau^{2-p}\sum_{i,j}|c_{ij}|\le t/2\) if \(c\) is
small. Now apply \eqref{eq:quadratic} to \(V\) and Markov's inequality
at the level \(t/2\). For the window observations the argument is the
same, with \(e_i=\E\clip_\tau(X_{i,d})\).
\end{proof}

We shall also need a bound on third moments. Fix one site and let
\(g\) be the larger gap among three ordered sites. For \(g\ge3\),
replacing the variables by their conditional means at radius
\(\lfloor(g-1)/2\rfloor\) leaves a centered factor independent of
the other two. Thus the product of the three conditional means
has expectation zero. The error is \(O(g^{-a-1/2})\) by
\eqref{eq:win} and H\"older's inequality. There are \(O(1+g)\)
choices at gap \(g\), so
\begin{align}
 \sup_i\sum_{j,k\in\mathds Z}|\E Z_iZ_jZ_k|\le C .
 \label{eq:anchored}
\end{align}

\subsubsection{Bias and variance}
Although \(X\) is stationary, the conditional means \(X_{i,d}\)
need not have the same law when \(g_i\) varies with \(i\).
For a count of the pairs crossing a block boundary we compare
\(Z_i\) with the stationary sequence
\(\clip_b(X_i)-\E\clip_b(X_i)\), whose covariance at lag \(h\)
we denote by \(\gamma_b(h)\).

In \(\E v_n^\circ(Z)-s^2\) discard the terms at lags larger than
\(m\), which vanish by independence. Before division by \(n\),
the remaining symmetric matrix has bounded entries and at most
\(2m+1\) nonzero entries per row. Factor the difference of the
quadratic forms as in the proof of Lemma~\ref{lem:block-moments}.
On replacing \(Z\) by the stationary sequence, the change in
expectation is an average of expectations of a single-site
difference times a weighted sum. The two \(L^2\) norms are at most
\(Cm^{-a-1/2}\) and \(C\sqrt m\) by \eqref{eq:win} and
\eqref{eq:proj}. Estimating the row sum before taking absolute values
thus saves a factor \(\sqrt m\).

At lag \(h\le m\), exactly \(h\) pairs cross each of the \(L-1\)
boundaries, and for \(h\le w\) the correction contains \(n-h\) pairs.
Using \(n=Lm+r\) we obtain
\begin{align}
 \E v_n^\circ(Z)-s^2
 &=\frac2{mn}\sum_{h=1}^{w} h(m+r-h)\gamma_b(h)
   -\frac{2(L-1)}{n}\sum_{h=w+1}^{m}h\gamma_b(h)+O(m^{-a})\notag\\
 &=O(n^{-1/2}).
 \label{eq:bias}
\end{align}
Indeed the first sum including its prefactor is \(O(n^{-1})\)
by \eqref{eq:proj}. The second sum is the bias left by the lag
window. It is empty in case (P), where \(m^{-a}\asymp n^{-1/2}\).
In case (E) it is at most
\(Cm^{-1}\sum_{h>w}h\,e^{-ch^\alpha}=O(n^{-1})\), since
\(w\ge(\log n)^{2/\alpha}\).
For each fixed lag \(\E Z_iZ_{i+h}\to\gamma_X(h)\) uniformly in
\(i,x\), since \(b,d\to\infty\). Since also \(w\to\infty\), the
summable covariance bound in \eqref{eq:proj} gives
\begin{align*}
 m\E R_n^\circ(Z)\to H_X,\qquad
 |I|^{-1}\Var S_I(Z)\to\sigma^2
\end{align*}
uniformly as \(n,|I|\to\infty\) over all intervals \(I\) and
levels under consideration. In particular \(s^2\to\sigma^2>0\).

We must also check that the change of numerator in \eqref{eq:absorb}
preserves the variance to the required accuracy. Two-dependence
and \eqref{eq:quadratic} give
\(\Var(\sum_\ell W_\ell)\le5\sum_\ell\E W_\ell^2\le Cn(m+b^{4-p})\).
Cauchy--Schwarz alone would give a bound of order \(n\sqrt m\)
on the covariance with \(S_n(Z)\). That would cost us a factor
\(\sqrt m\) in the error. Instead, since the coefficients of
the products \(Z_j Z_k\) in the sum of the \(W_\ell\) are bounded,
\eqref{eq:anchored} gives
\begin{align*}
 \biggl|\Cov\biggl(S_n(Z),\sum_\ell W_\ell\biggr)\biggr|
 \le C\sum_{i=1}^n\sum_{j,k}|\E Z_iZ_jZ_k|\le Cn .
\end{align*}
Since \(x^2b^{4-p}/n\le x/\sqrt n\) by \eqref{eq:tilt-cut}, expanding
the variance now yields
\begin{align}
 \frac{\Var F_x}{ns^2}
 =1+O\!\biggl(\frac{x}{\sqrt n}+\frac{x^2m}{n}\biggr).
 \label{eq:linear-var}
\end{align}

\subsubsection{Exceptional blocks and large blocks}
We need two things from a typical sample. The lag correction must be
within \(\epsilon/m\) of its mean, for a sufficiently small fixed
\(\epsilon>0\), to keep it inside the prescribed interval. For the
quadratic term in \eqref{eq:identity} the block terms must be within
\(O(\delta_x)\) of their mean. Neither requirement implies the other,
since \(m\delta_x\) need not tend to zero. For \(p<4\) the second one
can be met only after a small number of blocks have been set aside.
We first define these blocks and count them.

With \(b\) as in \eqref{eq:scales}, put
\begin{align*}
 \mathcal E_\ell
 =\bigl\{\max_{i\in I_\ell}|X_{i,d}|\le b,\quad
          |B_\ell(Z)|\le b,\quad |\Gamma_\ell|\le (w/m)\,b^2\bigr\},
 \qquad \mathcal E=\bigcap_{\ell=1}^L\mathcal E_\ell .
\end{align*}
The coefficients of the lag products in \(\Gamma_\ell\) are at most
\(w/m\), and \(m^3\le b^4\le b^{8-p}\) by \eqref{eq:b-large}.
Taking the quadratic form in \eqref{eq:quadratic}
to be a block square or a sum of lag products therefore gives
\begin{align}
 \E B_\ell(Z)^4+\E W_\ell^2&\le C(m^2+mb^{4-p}),&
 \E\Gamma_\ell^2&\le C(w/m)^2(m^2+mb^{4-p}),\notag\\
 \E B_\ell(Z)^8+\E W_\ell^4&\le C m b^{8-p},&
 \E\Gamma_\ell^4&\le C(w/m)^4 m b^{8-p}.
 \label{eq:block-moments}
\end{align}
Together with the \(p\)th moment of the observations this gives
\begin{align}
 \sum_{\ell=1}^L\P(\mathcal E_\ell^c)
 \le Cnb^{-p}\le C'\frac{(1+x)^3}{\sqrt n}.
 \label{eq:exception}
\end{align}
This is an absolute probability. To bound the probability of the
tail on \(\mathcal E^c\) we still need the factor \(\barPhi(x)\).

Call block \(\ell\) \emph{large} if \(|W_\ell|>4b_0^2\), and let
\(\mathcal N\) be the random set of large blocks. On \(\mathcal E\)
we have \(|W_\ell|\le4b^2\), so for \(p=4\) no block is large there.
Now \(W_\ell/3\) is a centered quadratic form as in
Lemma~\ref{lem:block-moments}. Its coefficients sum to at most
\(m^2\le b_0^{8/3}\), and \(m^3\le b_0^4\), by \eqref{eq:b-large}.
Hence \eqref{eq:quadratic-tail} gives, for large \(n\),
\begin{align}
 \P\{|W_\ell|>u\}\le Cmu^{-p/2},\qquad u\ge4b_0^2 .
 \label{eq:w-tail}
\end{align}
Integrating this bound up to \(4b^2\), we obtain
\begin{align}
 \P\{\ell\in\mathcal N\}\le Cmb_0^{-p},\qquad
 \E\bigl[\min\{W_\ell^2,16b^4\};\,\ell\in\mathcal N\bigr]
 \le Cmb^{4-p}.
 \label{eq:large}
\end{align}
The events \(\{\ell\in\mathcal N\}\) are independent in each residue
class modulo three. By \eqref{eq:large} and \(p\ge3\),
\begin{align*}
 \E|\mathcal N|\le Cnb_0^{-p}
 \le C(1+x)^2\biggl(\frac{1+x}{\sqrt n}\biggr)^{1/4}
 \le C'(1+x)^2n^{-1/12}.
\end{align*}
The Chernoff bound for sums of independent indicators therefore
gives a constant \(K\) such that, for large \(n\),
\begin{align}
 \P\bigl\{|\mathcal N|>K(1+x)^2\bigr\}
 \le3\exp\bigl\{-\tfrac13K(1+x)^2\log\bigl(cKn^{1/12}\bigr)\bigr\}
 \le n^{-2}e^{-x^2}.
 \label{eq:count}
\end{align}

\subsubsection{The variance estimate on typical samples}
On \(\mathcal E\) we have \(|\Gamma_\ell|\le(w/m)b^2\), so we may clip
\(\Gamma_\ell\) at this level. For the block terms we consider
\(W_\ell\ind\{\ell\notin\mathcal N\}\), which is bounded by
\(4b_0^2\). By \eqref{eq:block-moments} the sums of the variances are
\(O(n(m+b^{4-p}))\) and \(O(nw^2(m+b^{4-p})/m^2)\). Since
\(\E W_\ell=0=\E\Gamma_\ell\), the second moments also bound the sums
of the removed means, divided by \(n\), by
\(C(m+b^{4-p})/b_0^2=O(\delta_x)\) and
\(Cw(m+b^{4-p})/(mb^2)=o(1/m)\), respectively. The first relation
follows from \eqref{eq:barrier} and \eqref{eq:tilt-cut}. For the
second, \(b\ge n^{1/3}\) and \(w=m=O(n^{1/4})\) in case (P), and
\(b^2\ge m^{3/2}\) by \eqref{eq:b-large} in case (E).
Bennett's inequality \cite{Bennett} on the three residue classes
of the block index gives, for a suitable constant \(C_1\),
\begin{align}
 \P\biggl\{\biggl|\sum_{\ell\notin\mathcal N} W_\ell\biggr|
     >C_1n\delta_x\biggr\}
 &\le C\exp\!\biggl\{-\frac{c\,(1+x)^2}{c_b^{2}}
   \log\!\biggl(1+\frac{c\,c_b^2\sqrt n}{(1+x)(m+b^{4-p})}\biggr)
   \biggr\},\notag\\
 \P\biggl\{\mathcal E,\ \biggl|\sum_\ell\Gamma_\ell\biggr|
     >\frac{\epsilon n}{m}\biggr\}
 &\le C\exp\!\biggl\{-\frac{c\,\epsilon n}{wb^2}
   \log\!\biggl(1+\frac{c\,\epsilon b^2}{w(m+b^{4-p})}\biggr)\biggr\}.
 \label{eq:bennett}
\end{align}
Both bounds are at most \(Cn^{-2}e^{-x^2}\) for \(0\le x\le x_n\) if
\(c_b\) and then \(c_\star\) are small enough.

\smallskip\noindent\emph{The block terms.}
In the first bound
\(\sqrt n/((1+x)b^{4-p})\) grows as a power of \(n\) by
\eqref{eq:tilt-cut}. So does \(\sqrt n/((1+x)m)\) in case (P), and
in case (E) for \(1+x\le n^{\gamma/2}\). In case (E) for larger \(x\)
we have \((1+x)^2\ge2\log n\), and the logarithm is at least
\(\log(1+c\,c_b^2/(4c_\star))\) by \eqref{eq:barrier}.

\smallskip\noindent\emph{The lag sums.}
In the second bound in case (P),
\(n/(mb^2)\ge c\,c_b^{-2}(1+x)^{3/2}\) and \(b^2/m^2\) grows as a
power of \(n\). The exponent is therefore at least
\(c\,\epsilon c_b^{-2}(1+x)^{3/2}\log n\), which suffices for
\(x=O(\sqrt{\log n})\). In case (E), \eqref{eq:barrier} and
\eqref{eq:b-large} give
\begin{align*}
 \frac{n}{wb^2}\ge c\,(1+x)^2\,\frac{m^{2(p-3)/p}}{w},\qquad
 \frac{b^2}{w(m+b^{4-p})}\ge\frac{\sqrt m}{2w},
\end{align*}
and \(m^{2(p-3)/p}/w\ge m^{2(p-3)/p-\omega}\) grows as a power of
\(n\). This is the main place where the lag window must be short.
For \(p=4\) and \(w=m\) the same computation would restrict \(x\) to
\(O(\sqrt n/m^2)\).

\smallskip\noindent\emph{The sample mean.}
Apply Bernstein's inequality to
\(\clip_b(B_\ell(Z))\) on the odd and even blocks separately.
By \eqref{eq:block-moments} and Markov's inequality the removed mean
per observation is \(O(b^{1-p})\), which is \(o((1+x)/\sqrt n)\).
The sum of the variances is \(O(n)\), and
\(b(x+\sqrt{\log n})=o(\sqrt n)\) by \eqref{eq:tilt-cut}.
Thus \(\sqrt n|\bar Z_n|\le C(x+\sqrt{\log n})\) on \(\mathcal E\),
outside a set of probability \(Cn^{-2}e^{-x^2}\).
To see the effect of centering the block squares, use
\(\sum_\ell d_\ell B_\ell(Z)=mS_n(Z)+rB_L(Z)\) and
\(\sum_\ell d_\ell^2=mn+r(m+r)\). For the lag products only the
ends of the sample need separate treatment. At lag \(h\) the change
in their sum is
\begin{align*}
 \bar Z_n\sum_{j=1}^h(Z_j+Z_{n-j+1})-(n+h)\bar Z_n^2 .
\end{align*}
Since \(|Z_i|\le2b\) and \(|B_L(Z)|\le b\) on \(\mathcal E\), each
change in the two parts of the estimate is at most
\begin{align}
 Cm\bar Z_n^2+C\,\frac{(m+w^3/m)\,b}{n}\,|\bar Z_n|
 \le C\,\frac{m(x^2+\log n)}{n}+o(n^{-1/2}).
 \label{eq:centering}
\end{align}
In case (P) the right-hand side is \(o(n^{-1/2})\). In case (E) it
need not be, since the blocks are long. By \eqref{eq:barrier},
however,
\begin{align}
 x\,\frac{m(x^2+\log n)}{n}
 \le\bigl(2c_\star+o(1)\bigr)\frac{(1+x)^2}{\sqrt n},
 \label{eq:centering-threshold}
\end{align}
and this is the accuracy we need in the threshold. In both cases
the change in \(mR_n\) is \(o(1)\).

\subsubsection{Returning to the window observations}
On \(\mathcal E\), each \(X_{i,d}\) differs from \(Z_i\) only by
the mean \(\E\clip_b(X_{i,d})\), of absolute value \(O(b^{1-p})\).
For the denominator we can do better because the constant
\(\E\clip_b(X_0)\) cancels from every centered product.
In fact
\begin{align*}
 \sup_i\bigl|\E\clip_b(X_{i,d})-\E\clip_b(X_0)\bigr|
 \le C b^{1-p}m^{-a-1/2}.
\end{align*}
To prove this, use stationarity and centering and compare the
remainders \(u-\clip_b(u)\) at \(X_{i,d}\) and \(X_i\).
Their difference is bounded by \(|X_{i,d}-X_i|\) and vanishes
outside a set of probability \(O(b^{-p})\).
Apply H\"older's inequality and \eqref{eq:win}.
Factoring the centered block squares and lag products therefore
bounds the change in each part of the estimate by
\(Cmb^{2-p}m^{-a-1/2}=o(n^{-1/2})\).

We can now apply \eqref{eq:bennett} and \eqref{eq:count}. Since
\(|W_\ell|\le4b^2\) on \(\mathcal E\), the large blocks change
\(v_n^\circ(Z)\) by at most \(4b^2|\mathcal N|/n\), and
\(K(1+x)^2b^2/n\to0\) by \eqref{eq:tilt-cut}. On \(\mathcal E\),
outside a set of probability \(Cn^{-2}e^{-x^2}\), the preceding
bounds and \eqref{eq:bias} therefore give
\begin{align}
 \biggl|v_n^\circ(Z)-s^2-\frac1n\sum_{\ell\in\mathcal N}W_\ell\biggr|
 &\le C\delta_x,&
 |\mathcal N|&\le K(1+x)^2,\notag\\
 |mR_n(X_{\cdot,d})-H_X|&\le3\epsilon,&
 D_n(X_{\cdot,d})^2&=\sigma^2+o(1).
 \label{eq:typical}
\end{align}
For the fixed interval \([-A_1/m,A_2/m]\), take
\(3\epsilon<\min(A_1,A_2)-|H_X|\).
For the level \(\max\{A,\kappa_nD_n^2\}\) use the strict margin
in \eqref{eq:levels}. Indeed, for any
fixed \(0<\rho<1\), eventually \(D_n^2\ge(1-\rho)\sigma^2\)
on this set. First choose \(\rho\) small and then \(\epsilon\)
small. Thus the lag correction is used in full, the variance floor
\(h_n\) is inactive and
\begin{align}
 \widehat v_n(X_{\cdot,d})=v_n^\circ(Z)
   +O\!\biggl(\frac{m(x^2+\log n)}{n}\biggr)+o(n^{-1/2}).
 \label{eq:estimate-compare}
\end{align}
The change in the normalized numerator is at most
\(C\sqrt n\,b^{1-p}=O((1+x)^2/\sqrt n)\). By
\eqref{eq:centering-threshold} the two error terms in
\eqref{eq:estimate-compare} contribute \(O((1+x)^2/\sqrt n)\) to the
threshold in \eqref{eq:identity}.

\subsubsection{The quadratic remainder}
It remains to control the term \((\sqrt v-s)^2\) in
\eqref{eq:identity}, with \(v=\widehat v_n(X_{\cdot,d})\). It enters
with a negative sign. Dropping it shows that, on the set just
described,
\begin{align}
 \frac{F_x}{s\sqrt n}\ge x+C\frac{(1+x)^2}{\sqrt n}
 \quad\Longrightarrow\quad T_n(X_{\cdot,d})\ge x .
 \label{eq:lower-inclusion}
\end{align}
For the converse we use \((\sqrt v-s)^2\le(v-s^2)^2/s^2\). By
\eqref{eq:typical} and \eqref{eq:estimate-compare}, \(v-s^2\) differs
from \(n^{-1}\sum_{\ell\in\mathcal N}W_\ell\) by \(O(\delta_x)\). The
Cauchy--Schwarz inequality over the large blocks then gives
\begin{align*}
 (v-s^2)^2\le C\delta_x^2
   +\frac{2|\mathcal N|}{n^2}\sum_{\ell\in\mathcal N}W_\ell^2
 \le C\delta_x^2+\frac{2K(1+x)^2}{n^2}
   \sum_{\ell\in\mathcal N}\min\{W_\ell^2,16b^4\}.
\end{align*}
The last sum consists of block terms, and we move it to the
numerator as well. Put
\begin{align}
 r_\ell=\beta_x\min\{W_\ell^2,16b^4\}\ind\{\ell\in\mathcal N\},\qquad
 \beta_x=\frac{Kx(1+x)^2}{s^3n^{3/2}},\qquad
 F_x^*=F_x+\sum_\ell r_\ell .
 \label{eq:second-sum}
\end{align}
Since \(x\delta_x^2\le(1+x)^2/\sqrt n\), we obtain on the same set
\begin{align}
 T_n(X_{\cdot,d})\ge x\quad\Longrightarrow\quad
 \frac{F_x^*}{s\sqrt n}\ge x-C\frac{(1+x)^2}{\sqrt n}.
 \label{eq:upper-inclusion}
\end{align}
Both implications hold for \(T_{n,h}\) as well. For \(p=4\) we have
\(F_x^*=F_x\) on \(\mathcal E\).

We record three properties of the added terms. Put
\(\varepsilon_n=8K(1+x)^2b^2/(s^2n)\), which tends to zero by
\eqref{eq:tilt-cut}. Since \(\min\{W_\ell^2,16b^4\}\le4b^2|W_\ell|\),
\begin{align}
 0\le r_\ell\le\varepsilon_n|\lambda_xW_\ell|,\qquad
 r_\ell\le16\beta_xb^4,\qquad
 \sum_\ell\E r_\ell\le C\beta_xnb^{4-p}\le C'(1+x)^2 ,
 \label{eq:added}
\end{align}
by \eqref{eq:large} and \eqref{eq:tilt-cut}. Moreover
\eqref{eq:linear-var} holds for \(F_x^*\) as well. To see this, let
\(|\ell'-\ell|\le2\). Split according to whether
\(|B_{\ell'}(Z)|\le b\) and \(|W_{\ell'}|\le4b^2\), and use the higher
moments in \eqref{eq:block-moments} on the complements. With the
second bound in \eqref{eq:added} this gives
\begin{align*}
 \E\bigl[\bigl(|B_{\ell'}(Z)|+|\lambda_xW_{\ell'}|+r_\ell\bigr)r_\ell\bigr]
 \le Cb\,\E r_\ell+C\beta_xmb^{5-p}\le C'\beta_xmb^{5-p}.
\end{align*}
The summands of \(F_x\) with \(|\ell'-\ell|\ge3\) are independent of
\(r_\ell\). Hence \(\Var F_x^*\) differs from \(\Var F_x\) by at most
\(Cn\beta_xb^{5-p}\le C'x\sqrt n\).

\subsubsection{The tails of the linearized sums}
The random threshold has been replaced by two deterministic ones.
At both we use the same \(Z_i\), \(F_x\), \(F_x^*\) and \(\mathcal E\)
constructed at \(x\).

\begin{proposition}[The tails of the linearized sums]\label{prop:cramer}
Under the assumptions of this subsection, and for sufficiently small
\(c_\star\) in case (E), for every fixed \(H>0\),
uniformly over \(0\le x\le x_n\) and
\(|u-x|\le H(1+x)^2/\sqrt n\),
\begin{align}
 \frac{\P\{F_x\ge u s\sqrt n,\,\mathcal E\}}{\barPhi(x)}
 =1+O\!\biggl(\frac{1+x^3}{\sqrt n}\biggr).
 \label{eq:cramer-relative}
\end{align}
The same estimate holds for \(F_x^*\), and in both cases also with a
strict inequality.
\end{proposition}

At bounded \(x\) a Berry--Esseen bound suffices. For stationary
partial sums such a bound is given in \cite{JirakBE}. Here the
coefficients vary within a block, and for growing \(x\) we need
relative accuracy. Appendix~\ref{sec:moments} treats both cases by
means of \cite[Theorem~5.10]{thm:cramer:m:dep:truncated}, after
grouping and truncating the summands.

Since \(n^{-2}e^{-x^2}=o(\barPhi(x)/\sqrt n)\), the implications
\eqref{eq:lower-inclusion} and \eqref{eq:upper-inclusion} yield
\begin{align}
 \P\{\eta T_n(X_{\cdot,d})\ge x,\,\mathcal E\}
 =\barPhi(x)\biggl\{1+O\!\biggl(\frac{1+x^3}{\sqrt n}\biggr)\biggr\}
 \label{eq:good-tail}
\end{align}
for \(\eta=\pm1\) and \(0\le x\le x_n\), with the same conclusion
for \(T_{n,h}\) and strict tails. For the lower tail apply the
argument to
\(-X\), which changes the sign of the numerator and leaves
the quadratic forms and \(\mathcal E\) invariant.
It remains to estimate the tail on \(\mathcal E^c\).

\subsection{Leaving out exceptional blocks}\label{sec:omit}

We now turn to the part of the tail missing from \eqref{eq:good-tail}.
The bound \eqref{eq:exception} on the probability of
\(\mathcal E^c\) lacks the factor \(\barPhi(x)\).
If an exceptional block contributes substantially to the numerator,
its square also contributes to the denominator. The remaining blocks
must therefore still produce a large self-normalized sum. To bound
the probability of this event we need the tail of such a sum up to
a constant factor. It will be supplied by \eqref{eq:good-tail} itself.

\subsubsection{A lower bound independent of the sample mean}
Throughout this subsection we write \(B_j=B_j(X_{\cdot,d})\) and
\(Q_B=\sum_j B_j^2\). We have
\begin{align}
 \E B_j^2\ge cm,\qquad
 \E|B_j|^p\le Cm^{p/2} .
 \label{eq:retained-moments}
\end{align}
Indeed, \(\Var S_k(X)/k\to\sigma^2>0\), so \eqref{eq:win}
gives the first bound, uniformly in the position of the block.
The \(p\)th moment follows from \eqref{eq:proj}.

Use alternate blocks of length \(m\), which are independent, and
pair them. Put
\begin{align*}
 \Delta_i=B_{4i+1}-B_{4i+3},
 \qquad i\ge0,\quad 4i+3<L.
\end{align*}
For every \(z\in\R\), the sum of the squares after subtracting
\(d_\ell z\) from block \(\ell\) is at least
\(\tfrac12\sum_i\Delta_i^2\). The independent differences have
second moments at least \(cm\) and \(p\)th moments at most
\(Cm^{p/2}\). Hence \(Y_i=\min\{\Delta_i^2,K_1m\}\) satisfies
\(\E Y_i\ge cm/2\) for a suitable constant \(K_1\). Apply the
exponential Markov inequality to the negative sum of the \(Y_i\),
using \(e^{-u}\le 1-u+u^2/2\) for \(u\ge0\) and
\(\E Y_i^2\le K_1m\,\E Y_i\). This gives
\begin{align*}
 \P\biggl\{\sum_i\Delta_i^2<\frac14\sum_i\E Y_i\biggr\}
 \le\exp\!\biggl(-\frac{1}{4K_1m}\sum_i\E Y_i\biggr)
 \le e^{-cL}.
\end{align*}
The same bound holds if we keep only the pairs that avoid a given
set \(\mathcal R\) of at most \(L/8\) block indices, since at least
\(L/16\) pairs remain. Thus, for some \(c_1>0\) and every such
\(\mathcal R\), including the empty set,
\begin{align}
 \P\biggl\{\inf_{z\in\R}\frac1n
       \sum_{\ell\notin\mathcal R}\bigl(B_\ell-d_\ell z\bigr)^2<c_1\biggr\}
 \le Ce^{-cL}.
 \label{eq:positive}
\end{align}
In particular the same exceptional set suffices for the centered
and uncentered block squares.

\subsubsection{Reduced sums}
For a set \(\mathcal R\subset\{1,\ldots,L\}\) of block indices put
\begin{align*}
 s_{\mathcal R}=\sum_{j\notin\mathcal R}B_j,\qquad
 v_{\mathcal R}^2=\sum_{j\notin\mathcal R}B_j^2,\qquad
 \mathcal S_{\mathcal R}(t)
 =\bigl\{v_{\mathcal R}>0,\ s_{\mathcal R}\ge t\,v_{\mathcal R}\bigr\}.
\end{align*}
Thus \(s_\varnothing=S_n(X_{\cdot,d})\) and \(v_\varnothing^2=Q_B\).
Call \(\mathcal R\) \emph{admissible} if it consists of at most two
runs of consecutive indices, each of length at least two.
Deleting blocks from a self-normalized sum lowers its level by a
controlled amount. Restoring them is less simple, since a deleted
block may be large. In that case we delete a neighboring block as
well, which makes the large block independent of all the blocks that
remain. The following lemma organizes this as an induction over the
number of deleted blocks.

\begin{lemma}[Reduced sums]\label{lem:reduced}
There are constants \(c,C>0\), depending only on the constants in
\eqref{eq:retained-moments} and \eqref{eq:positive}, with the
following property. Let \(M_0\ge1\) and
\(1\le t_\star\le c\sqrt{n/m}\), and suppose that
\begin{align*}
 \P\bigl(\mathcal S_\varnothing(u)\bigr)\le M_0\barPhi(u),
 \qquad 0\le u\le t_\star .
\end{align*}
Then, for every admissible \(\mathcal R\) with \(|\mathcal R|\le8\),
\begin{align}
 \P\bigl(\mathcal S_{\mathcal R}(t)\bigr)\le CM_0\barPhi(t),
 \qquad 0\le t\le t_\star .
 \label{eq:reduced}
\end{align}
\end{lemma}

\begin{proof}
The sum \(B_j\) depends only on the innovations with indices in
\([\min I_j-d,\max I_j+d]\). Since \(2d\le m\), two families of block
sums are independent whenever the indices in one differ by at least
two from those in the other.

\smallskip\noindent\emph{Deleting blocks.}
Let \(\mathcal R\subset\mathcal R'\),
\(k=|\mathcal R'\setminus\mathcal R|\) and \(t>\sqrt k\). The deleted
sum is at most \(\sqrt k\,(v_{\mathcal R}^2-v_{\mathcal R'}^2)^{1/2}\)
in absolute value. Consequently, on \(\mathcal S_{\mathcal R}(t)\) we
have \(v_{\mathcal R'}>0\) and \(s_{\mathcal R'}>0\), and
Cauchy--Schwarz gives
\begin{align}
 t\le \frac{s_{\mathcal R'}}{v_{\mathcal R'}}\,
        \frac{v_{\mathcal R'}}{v_{\mathcal R}}
        +\sqrt{k}\sqrt{1-v_{\mathcal R'}^2/v_{\mathcal R}^2}
 \le \sqrt{s_{\mathcal R'}^2/v_{\mathcal R'}^2+k}.
 \label{eq:omit-geometry}
\end{align}
Thus \(\mathcal S_{\mathcal R}(t)\subset
\mathcal S_{\mathcal R'}(\sqrt{t^2-k})\).

\smallskip\noindent\emph{Restoring blocks.}
By \eqref{eq:retained-moments} there is \(C_B\) such that
\(\E B_j^2\le C_Bm\) and \(\E|B_j|^p\le C_Bm^{p/2}\) for all \(j\). Fix
\(K_0\ge1\) with \(K_0^2\ge4C_B\) and \(K_0^p\ge2^{11}C_B\). For an
admissible \(\mathcal R\) with \(r=|\mathcal R|\le L/8\) let
\(G_{\mathcal R}\) be the event that
\(\sum_{j\in\mathcal R}B_j^2\le K_0^2rm\).
On \(G_{\mathcal R}\) the deleted sum is at most \(K_0r\sqrt m\) in
absolute value. If also \(\mathcal S_{\mathcal R}(t)\) occurs and
\(v_{\mathcal R}^2\ge c_1n\), then
\begin{align*}
 S_n(X_{\cdot,d})\ge t\,v_{\mathcal R}-K_0r\sqrt m,\qquad
 v_{\mathcal R}^2\le Q_B
 \le v_{\mathcal R}^2\Bigl(1+\frac{K_0^2rm}{c_1n}\Bigr),
\end{align*}
and therefore \(\mathcal S_\varnothing(t-\delta_r(t))\) occurs, where
\begin{align}
 \delta_r(t)=K_0r\sqrt{\frac{m}{c_1n}}+t\,\frac{K_0^2rm}{2c_1n}.
 \label{eq:restore}
\end{align}

\smallskip\noindent\emph{Large deleted blocks.}
Let \(\partial\mathcal R\) be the set of \(j\in\mathcal R\) with a
neighbor in \(\{1,\ldots,L\}\setminus\mathcal R\). Then
\(|\partial\mathcal R|\le4\), and the sums \(B_j\),
\(j\in\mathcal R\setminus\partial\mathcal R\), are independent of
\(\mathcal S_{\mathcal R}(t)\). For \(j\in\partial\mathcal R\) exactly
one neighbor \(j'\) of \(j\) lies outside \(\mathcal R\), since each
run has at least two indices. The set
\(\mathcal R_j=\mathcal R\cup\{j'\}\) is admissible, and \(B_j\) is
independent of the blocks outside \(\mathcal R_j\). On
\(G_{\mathcal R}^c\), either the sum of the \(B_j^2\) over
\(\mathcal R\setminus\partial\mathcal R\) exceeds \(K_0^2rm/2\), or
\(B_j^2>K_0^2rm/8\) for some \(j\in\partial\mathcal R\). By Markov's
inequality with second and \(p\)th moments, \(p\le4\), and by
\(\mathcal S_{\mathcal R}(t)\subset
\mathcal S_{\mathcal R_j}(\sqrt{t^2-1})\) for \(t>1\),
\begin{align*}
 \P\bigl(\mathcal S_{\mathcal R}(t)\cap G_{\mathcal R}^c\bigr)
 \le\frac12\,\P\bigl(\mathcal S_{\mathcal R}(t)\bigr)
  +\frac{64C_B}{K_0^pr^{3/2}}\sum_{j\in\partial\mathcal R}
    \P\bigl(\mathcal S_{\mathcal R_j}(\sqrt{t^2-1})\bigr).
\end{align*}

\smallskip\noindent\emph{The recursion.}
For \(r\ge2\) let \(\Pi_r(t)\) be the supremum of
\(\P(\mathcal S_{\mathcal R}(t))\) over the admissible \(\mathcal R\)
with \(|\mathcal R|=r\), and put
\(\Pi_0(t)=\P(\mathcal S_\varnothing(t))\). By the last two steps and
\eqref{eq:positive}, for \(t>1\) and \(2\le r\le L/8\),
\begin{align}
 \Pi_r(t)\le2\,\Pi_0\bigl(t-\delta_r(t)\bigr)+Ce^{-c'L}
   +\tfrac18\,\Pi_{r+1}\bigl(\sqrt{t^2-1}\bigr),
 \label{eq:recursion}
\end{align}
where \(c'\) is the constant in the exponent of \eqref{eq:positive}.

\smallskip\noindent\emph{Iteration.}
Let \(4\le t\le t_\star\), \(2\le r\le8\) and
\(J=\lfloor t^2/2\rfloor\), and put \(t_i=\sqrt{t^2-i}\). Since
\(J\le c^2n/m\), all the sets that occur below have at most \(L/8\)
indices if \(c\) is small. Apply \eqref{eq:recursion} successively
at \(t_0,\ldots,t_{J-1}\) and bound the last term by one. This gives
\begin{align*}
 \Pi_r(t)\le\sum_{i=0}^{J-1}8^{-i}
  \Bigl(2\,\Pi_0\bigl(t_i-\delta_{r+i}(t_i)\bigr)+Ce^{-c'L}\Bigr)
  +8^{-J}.
\end{align*}
Since \(t\le c\sqrt{n/m}\), we have \(t\,\delta_{r+i}(t_i)\le(r+i)/20\)
if \(c\) is small. Hence \(s_i=t_i-\delta_{r+i}(t_i)\) satisfies
\(t/2\le s_i\le t\) and
\(t^2-s_i^2\le i+2t\,\delta_{r+i}(t_i)\le i+(8+i)/10\).
By the hypothesis and Mills' inequalities,
\(\Pi_0(s_i)\le M_0\barPhi(s_i)\le CM_0\,e^{0.55\,i}\,\barPhi(t)\),
and the series \(\sum_i8^{-i}e^{0.55\,i}\) converges. Moreover
\(8^{-J}\le8e^{-t^2}\le C\barPhi(t)\), and \(e^{-c'L}\le C\barPhi(t)\)
if \(c\) is small, since \(t^2\le c^2n/m\le2c^2L\). This proves
\eqref{eq:reduced} for \(t\ge4\). For \(t<4\) it is trivial.
\end{proof}

\subsubsection{The cost of deleting blocks}
We shall need to delete blocks near one or two specified indices.
Call an event local to \(I_\ell\) if it is determined by the
innovations with indices in \([\min I_\ell-m-d,\,\max I_\ell+d]\).
This interval allows for both the lags in the correction and the
innovations in a window. In particular \(\mathcal E_\ell^c\) is
local to \(I_\ell\). Since \(2d\le m\), events local to two blocks
at least three indices apart are independent.

The hypothesis of Lemma~\ref{lem:reduced} concerns the plain
self-normalized sum of all the block sums. Put
\begin{align}
 M_n=\max\biggl\{1,\ \sup_{\eta=\pm1}\,\sup_{0\le u\le x_n}
   \frac{\P\{Q_B>0,\ \eta S_n(X_{\cdot,d})\ge u\sqrt{Q_B}\}}
        {\barPhi(u)}\biggr\},
 \label{eq:apriori}
\end{align}
which is finite for each \(n\). Let \(\mathcal A\)
be a local event or the intersection of two local events.
For either sign \(\eta\) and \(0\le x\le x_n\) we claim that
\begin{align}
 \P\{\eta T_n(X_{\cdot,d})\ge x,\ Q_B\ge c_1 n,\ \mathcal A\}
 \le CM_n\barPhi(x)\exp\!\biggl(C\frac{(A+\kappa_n)x^2}{m}\biggr)
       \P(\mathcal A) .
 \label{eq:delete}
\end{align}
The same bound holds for \(T_{n,h}\). Here we use only the lower
bound \eqref{eq:floor} with \(A+\kappa_n=o(m)\).
For a fixed interval \([-A_1/m,A_2/m]\) take \(A=\max(A_1,A_2)\)
and \(\kappa_n=0\). We shall then show that \(M_n\) is bounded.

It suffices to treat the upper tail at \(x>0\). Write
\(S=S_n(X_{\cdot,d})\) and suppose that \(T_n(X_{\cdot,d})\ge x\) and
\(Q_B\ge c_1n\). Then \(S>0\) and
\(S^2\ge x^2n\,\widehat v_n(X_{\cdot,d})\). Since
\(\sum_\ell d_\ell B_\ell=mS+rB_L\) and \(\sum_\ell d_\ell^2\ge mn\),
expanding the centered squares gives
\begin{align*}
 nD_n(X_{\cdot,d})^2\ge
 Q_B-\frac mn\,S^2-\frac{2m}{n}\,S\sqrt{Q_B} .
\end{align*}
On \(Q_B\ge c_1n\) we can replace \(nA/m\) by its upper bound
\(AQ_B/(c_1m)\) in the subtracted term of \eqref{eq:floor}.
Inserting \eqref{eq:floor} and the two preceding bounds, we obtain
for \(\rho=S/\sqrt{Q_B}\)
\begin{align*}
 \rho^2\ge x^2\biggl\{\Bigl(1-\frac{\kappa_n}m\Bigr)
   \Bigl(1-\frac mn(\rho^2+2\rho)\Bigr)-\frac{A}{c_1m}\biggr\}.
\end{align*}
Either \(\rho\ge x\), or the right-hand side is at least \(y^2\),
where \(y\ge0\) and
\begin{align*}
 y^2=x^2\biggl\{1-\frac{\kappa_n}m-\frac{A}{c_1m}
        -\frac mn(x^2+2x)\biggr\}_+ ,\qquad
 x^2-y^2\le C\biggl(1+\frac{(A+\kappa_n)x^2}{m}\biggr).
\end{align*}
In both cases \(\rho\ge y\). For the bound on \(x^2-y^2\) we used
that \((x^4+2x^3)m/n\le C\) by \eqref{eq:barrier} and \(x^2\le m\).

Now let \(\mathcal A\) be local to \(I_\ell\), and let \(\mathcal R\)
consist of the indices \(\ell-2,\ell-1,\ell,\ell+1\) that are present
in the sample. All innovations of the retained blocks lie outside the
defining interval of \(\mathcal A\). For the intersection of two local
events take the union of the two sets of indices. In either case
\(\mathcal R\) is admissible, \(k=|\mathcal R|\le8\), and
\(\mathcal S_{\mathcal R}(\cdot)\) is independent of \(\mathcal A\).
If \(y^2>k\), then \(\mathcal S_{\mathcal R}(\sqrt{y^2-k})\) occurs
by \eqref{eq:omit-geometry}. For large \(n\) we may apply
Lemma~\ref{lem:reduced} with \(t_\star=x_n\) and \(M_0=M_n\), if
\(c_\star\) is small in case (E). Hence
\begin{align*}
 \P\{T_n(X_{\cdot,d})\ge x,\ Q_B\ge c_1n,\ \mathcal A\}
 \le\P(\mathcal A)\,
    \P\bigl(\mathcal S_{\mathcal R}(\sqrt{y^2-k})\bigr)
 \le CM_n\,\P(\mathcal A)\,\barPhi\bigl(\sqrt{y^2-k}\bigr).
\end{align*}
By Mills' inequalities the last factor is at most
\(C\barPhi(x)\exp(C(x^2-y^2+k))\), which gives \eqref{eq:delete}.
If \(y^2\le k\), then \(x^2\le C(1+(A+\kappa_n)x^2/m)\), and the
trivial bound \(\P(\mathcal A)\) suffices. The argument for
\(T_{n,h}\) is the same, and reflection gives the lower tail.

\subsubsection{The a priori bound}
We now show that \(M_n\le C\). Fix \(A_0>|H_X|\), and let \(T_n'\) be
the window statistic whose correction is \(R_n(X_{\cdot,d})\)
projected onto \([-A_0/m,A_0/m]\). For this statistic the exponent in
\eqref{eq:delete} is bounded on \(0\le x\le x_n\). Apply
\eqref{eq:delete} to \(\mathcal E_\ell^c\) and sum over \(\ell\),
discarding \(Q_B<c_1n\) just once by \eqref{eq:positive}. Together
with \eqref{eq:good-tail} and \eqref{eq:exception} this gives, for
\(0\le x\le x_n\),
\begin{align}
 \P\{\eta T_n'\ge x\}
 &\le C\barPhi(x)+CM_n\barPhi(x)\sum_\ell\P(\mathcal E_\ell^c)
     +Ce^{-cL}\notag\\
 &\le \barPhi(x)\biggl\{C+CM_n\frac{(1+x_n)^3}{\sqrt n}\biggr\}.
 \label{eq:bootstrap}
\end{align}
Conversely, \(T_n'\) controls the plain self-normalized sum. By
\eqref{eq:positive}, \(D_n(X_{\cdot,d})^2\ge c_1\) outside a set of
probability \(Ce^{-cL}\). On this event the estimated variance of
\(T_n'\) is at most \(D_n(X_{\cdot,d})^2(1+A_0/(c_1m))\), and the
expansion used above gives, for \(\rho=S/\sqrt{Q_B}>0\),
\begin{align*}
 nD_n(X_{\cdot,d})^2\le
 Q_B\Bigl(1+\frac{2m}n\,\rho+\frac{2m^2}{n^2}\,\rho^2\Bigr).
\end{align*}
The resulting lower bound for \(T_n'\) is increasing in \(\rho\).
Hence \(\rho\ge u>0\) implies \(T_n'\ge u'\), where
\(0\le u^2-u'^2\le C(u^2/m+u^3m/n)\le C\) for \(u\le x_n\). By
\eqref{eq:bootstrap}, Mills' inequalities and reflection,
\begin{align*}
 M_n\le C+CM_n\frac{(1+x_n)^3}{\sqrt n}.
\end{align*}
In case (P) the last fraction tends to zero. In case (E) it is at
most \(4n^{-1/2}+4c_\star^3\). Choosing \(c_\star\) small, we obtain
\(M_n\le2C\) for all large \(n\). Thus \eqref{eq:delete} holds without
the factor \(M_n\).

If \((A+\kappa_n)x^2/m\) is bounded, apply \eqref{eq:delete}
to \(\mathcal E_\ell^c\) and sum over \(\ell\) as before. We obtain
\begin{align*}
 \P\{\eta T_n(X_{\cdot,d})\ge x,\ \mathcal E^c\}
 \le C\barPhi(x)\sum_\ell\P(\mathcal E_\ell^c)+Ce^{-cL}
 \le C'\barPhi(x)\frac{1+x^3}{\sqrt n}
\end{align*}
by \eqref{eq:exception}. Together with \eqref{eq:good-tail}
this proves the window estimate in this case, also with the
variance floor and for strict tails. In particular it proves
part~(i) of Proposition~\ref{prop:window} for the levels
\eqref{eq:levels}.

\subsection{Growing truncation levels}\label{sec:multiplier}

In case (E) we now allow
\begin{align}
 (A+\kappa_n)x^2/m\le c_2\log n
 \label{eq:deletion-loss}
\end{align}
with \(c_2>0\) sufficiently small. In \eqref{eq:delete} we replaced
the lag correction by its worst possible negative value on every
exceptional block. A large observation, however, need not produce a
large lag correction. We shall pay the exponential factor only on the
smaller event where the correction itself is large.

\subsubsection{A bound for a single lag sum}
Form the centered lag sums \(\Gamma_\ell(X_{\cdot,d})\) before
clipping the observations, so that
\begin{align*}
 R_n^\circ(X_{\cdot,d})-\E R_n^\circ(X_{\cdot,d})
 =\frac2n\sum_\ell\Gamma_\ell(X_{\cdot,d}).
\end{align*}
For \(p<4\) these sums need not be square integrable, and we work
with their tails. Now \((m/w)\Gamma_\ell(X_{\cdot,d})\) is a centered
quadratic form with coefficients \(h/w\le1\), whose sum is at most
\(mw\le m^{3/2}\). Hence \eqref{eq:quadratic-tail} at the level
\(tm/w\) gives, uniformly in \(\ell\),
\begin{align}
 \P\{|\Gamma_\ell(X_{\cdot,d})|>t\}
 \le C\biggl(m^{1-p/2}\Bigl(\frac wt\Bigr)^{p/2}+\frac{w^4}{t^4}\biggr),
 \qquad t\ge Cw .
 \label{eq:local-lag}
\end{align}
Integrating it
gives, for \(Cw\le u\le n\),
\begin{align}
 \E\min\{\Gamma_\ell(X_{\cdot,d})^2,u^2\}
 &\le C\bigl(w^2+m^{1-p/2}w^{p/2}u^{2-p/2}\log n\bigr),\notag\\
 \E\bigl[|\Gamma_\ell(X_{\cdot,d})|;\,|\Gamma_\ell(X_{\cdot,d})|>u\bigr]
 &\le C\bigl(m^{1-p/2}w^{p/2}u^{1-p/2}+w^4u^{-3}\bigr).
 \label{eq:lag-moments}
\end{align}

\subsubsection{One large contribution or two separated ones}
Write \(\Lambda_x=x^2+\log n\). We seek a bound of order \(n/m\) for
the sum of the lag sums and of order \(\sqrt{n\Lambda_x}\) for the
sum of the blocks. In Bernstein's inequality we need an exponent of
order \(\Lambda_x\). This suggests the cutoffs
\begin{align*}
 u=\frac{c_un}{m\Lambda_x},\qquad
 v=\sqrt{\frac{n}{\Lambda_x}},
\end{align*}
with a small constant \(c_u>0\). Since \(x\le x_n\), we have
\(\Lambda_x\le\min\{m,n/m^2\}+\log n\). In particular
\((w\Lambda_x/n)^{4-p/2}m^3\le C\), \(Cw\le u\le n\) and
\(v\ge c\,n^{1/3}\) for large \(n\).

Let \(\mathcal A\) be the event that at least one of the following
occurs for some block indices \(\ell,j\),
\begin{align*}
 &\max_{i\in I_\ell}|X_{i,d}|>v
       \quad\text{or}\quad |B_\ell(X_{\cdot,d})|>v,\\
 &|\Gamma_\ell(X_{\cdot,d})|>n/(9m),\\
 &|\Gamma_\ell(X_{\cdot,d})|>u\quad\text{and}\quad
       |\Gamma_j(X_{\cdot,d})|>u,\qquad |j-\ell|\ge3 .
\end{align*}
In the last line the two events are independent. By
\eqref{eq:quadratic-tail} for the block squares,
\(\P\{|B_\ell(X_{\cdot,d})|>v\}\le C(mv^{-p}+m^4v^{-8})\). Together
with \eqref{eq:local-lag} at \(n/(9m)\) and \(u\), and with
\((w\Lambda_x/n)^{4-p/2}m^3\le C\), this bounds the sum of the
probabilities in the union by
\begin{align}
 C\Bigl(n^{1-p/2}\Lambda_x^{p/2}+n^{1-p/2}w^{p/2}
        +n^{2-p}(w\Lambda_x)^p\Bigr)
 \le C' n^{-\delta}\,\frac{1+x^3}{\sqrt n}
 \label{eq:two-bad}
\end{align}
for some \(\delta>0\) depending only on \(\gamma\), \(\omega\) and
\(p\). For the first two terms on the left this follows from
\(x\le n^{1/6}\), \(w\le n^{\omega/2}\) and \(\omega<2(p-3)/p\). For
the last term let \(x^2\ge\log n\), the other case being simpler. Then
\(\Lambda_x\le2x^2\) and
\(x^{2p-3}=x^2\cdot x^{2p-5}\le m\,(\sqrt n/m)^{2p-5}\), so that
\begin{align*}
 n^{2-p}(wx^2)^p
 =\frac{w^px^{2p-3}}{n^{p-5/2}}\cdot\frac{x^3}{\sqrt n}
 \le w^pm^{6-2p}\cdot\frac{x^3}{\sqrt n}
 \le m^{\omega p-2(p-3)}\,\frac{x^3}{\sqrt n}.
\end{align*}
Here \(\omega<2(p-3)/p\) is used once more.

Apply Bernstein's inequality to the lag sums clipped at \(u\) and
the block sums clipped at \(v\), in the three residue classes of
the block index. By \eqref{eq:lag-moments} the sums of the variances
are \(O(nw^2/m)+o(n^2/(m^2\Lambda_x))\) and \(O(n)\). For the second
term note that \(w(w/(mu))^{p/2-1}\log n\to0\), since \(mu\ge cm^2\).
By \eqref{eq:lag-moments}
and the \(p\)th moments of the block sums, the sums of the removed
means are \(o(n/m)\) and \(O(nm^{p/2-1}v^{1-p})=o(\sqrt{n\Lambda_x})\),
respectively. Thus, outside a set of probability
\(Cn^{-2}e^{-x^2}\),
\begin{align*}
 \biggl|\sum_\ell\clip_u(\Gamma_\ell(X_{\cdot,d}))\biggr|
 \le\frac{n}{9m},\qquad
 \biggl|\sum_\ell\clip_v(B_\ell(X_{\cdot,d}))\biggr|
 \le C\sqrt{n\Lambda_x} .
\end{align*}
Indeed, at the levels \(n/(18m)\) and \(K\sqrt{n\Lambda_x}\) the
exponents are at least \(c\min\{n/(mw^2),\Lambda_x/c_u\}\) and
\(cK\Lambda_x\), respectively. Both exceed \(2\Lambda_x\) for large
\(n\) if \(c_u\) is small and \(K\) is large.

On \(\mathcal A^c\) any two lag sums exceeding \(u\) in absolute
value have block indices at distance at most two. Hence at most three
lag sums exceed \(u\), and each of them is bounded by \(n/(9m)\). The
block sums require no change. Since
\(m\E R_n^\circ(X_{\cdot,d})\to H_X\) by \eqref{eq:proj} and
convergence at each fixed lag, we obtain
\begin{align*}
 |m R_n^\circ(X_{\cdot,d})-H_X|\le\tfrac89+o(1),\qquad
 |S_n(X_{\cdot,d})|\le C\sqrt{n\Lambda_x} .
\end{align*}
The row sums of the lag matrix are constant except within \(w\)
sites of the ends. Expanding the centered products and using the
bound \(v\) at these sites shows that
\(|R_n(X_{\cdot,d})-R_n^\circ(X_{\cdot,d})|\le
C(w^2\Lambda_x+w^3)/(mn)=o(1/m)\).

\subsubsection{Comparison with a fixed level}
Put \(A_0=|H_X|+2\). By the last two bounds,
\(|mR_n(X_{\cdot,d})|\le|H_X|+1\) off \(\mathcal A\) and the
exceptional sets, for large \(n\). By \eqref{eq:positive},
outside a set of probability \(Ce^{-cL}\),
\begin{align*}
 \max\{A,\kappa_nD_n(X_{\cdot,d})^2\}
 \ge \tfrac12\min\{1,c_1\}(A+\kappa_n).
\end{align*}
If the right-hand side is below \(A_0\), then \((A+\kappa_n)x^2/m\)
is bounded because \(x^2\le m\), and the argument at the end of
Section~\ref{sec:omit} applies. Otherwise, off \(\mathcal A\)
and the exponentially small exceptions already estimated, both
the fixed level \(A_0\) and the given level retain the correction in
full. Thus the difference of the two tail probabilities is bounded
by the two tails on \(\mathcal A\) plus the probabilities of the
exceptions.

Apply \eqref{eq:delete} separately to the events in the union
defining \(\mathcal A\), discarding \(Q_B<c_1n\) just once.
We can take \(c_2\) in \eqref{eq:deletion-loss} so small that
\(\exp(C(A+\kappa_n)x^2/m)\le n^{\delta/2}\).
By \eqref{eq:two-bad} the contribution relative to \(\barPhi(x)\)
is then at most \(Cn^{-\delta/2}(1+x^3)/\sqrt n\).
Together with the estimate for the fixed level \(A_0\), this proves
part~(ii) of Proposition~\ref{prop:window} for the levels
\eqref{eq:levels}, with and without the variance floor and for both
strict and nonstrict tails.

\subsubsection{A one-dependent example}\label{sec:multsharp}
A single innovation can create opposite observations in the same
block. Their contributions to the block sum cancel, but their
product can force the lag correction down to its lower endpoint.
The resulting change of scale accounts for the exponential factor
in \eqref{eq:delete}.

\begin{proof}[Proof of Proposition~\ref{prop:multsharp}]
Let \(Z_i\) be independent standard normals and, independently,
let \(Y_i\) be independent symmetric variables with
\(\P\{|Y_i|>t\}=t^{-5}\) for \(t\ge1\). Put
\begin{align*}
 X_i=Z_i+Y_i-Y_{i-1},\qquad
 \frac{S_n(X)}{\sqrt n}=G+\frac{Y_n-Y_0}{\sqrt n},\qquad
 G=\frac1{\sqrt n}\sum_{i=1}^n Z_i .
\end{align*}
This process is one-dependent with a finite fourth moment, and
\(\sigma^2=1\) by telescoping. The normal variable \(G\) is
independent of the centered Gaussian sample and of all the \(Y_i\).

Let \(V\) be the sample with \(Y_1\) replaced by zero. Then
\(X-V=Y_1(e_1-e_2)\), where \(e_i\) is the \(i\)th coordinate vector.
Since the first two sites belong to one block, the numerator and
\(D_n^2\) are the same for both samples. With probability tending to
one, the following inequalities hold simultaneously,
\begin{align*}
 |Y_n-Y_0|\le m,\qquad
 \sum_{i=1}^n(V_i-\bar V_n)^2\le n^2,\qquad
 \frac12\le D_n(V)^2\le1+\frac{\kappa_n}{4m}.
\end{align*}
For the last assertion, each uncentered block sum is a Gaussian
sum plus the difference of two boundary variables. The expectation
of \(n^{-1}\sum_\ell B_\ell(V)^2\) is \(1+O(1/m)\), and its
standard deviation is \(O(\sqrt{m/n})\) by one-dependence.
Centering changes this quantity by \(O(m/n)\) in \(L^1\), as one
sees by expanding the squares and using
\(\sum_\ell d_\ell B_\ell(V)=m S_n(V)+r B_L(V)\).
These estimates suffice since \(\kappa_n\to\infty\) and
\(n\ge c m^3\). The event in the preceding inequalities is
independent of \((G,Y_1)\).

In \(mR_n\) the matrix before division by \(n\) has entries
\(|i-j|\ind_{\{|i-j|\le w\}}\), and its operator norm is
\(O(m^2)\). Expanding the quadratic form on this event gives
\begin{align*}
 mR_n(X)=-\frac{2Y_1^2}n+O\bigl(m^2(n+|Y_1|)\bigr).
\end{align*}
For \(|Y_1|>n^2\) the first term dominates. The correction equals
\(-\kappa_n D_n(X)^2/m\), so
\(0<\widehat v_n(X)\le1-3\kappa_n/(4m)\).
By independence,
\begin{align*}
 \P\{T_n(X)\ge x\}\ge
 (1-o(1))n^{-10}\,
 \barPhi\biggl(x\sqrt{1-\frac{3\kappa_n}{4m}}+\frac m{\sqrt n}\biggr).
\end{align*}
At \(x=c_0m^{\alpha/2}\) we have \(xm/\sqrt n=O(1)\). Mills'
inequalities therefore give the lower bound
\(c n^{-10}\exp(c' x^2\kappa_n/m)\) for the ratio to \(\barPhi(x)\).
Along a subsequence the exponent divided by \(\log n\) tends to
infinity, as claimed.
\end{proof}

\subsection{The median level and the return to the observations}\label{sec:transfer}

The median presents a small difficulty. An event defined by its
value can depend on all the blocks, so deleting a few of them does
not give the independence used in \eqref{eq:delete}. Instead we
bound the correction between two deterministic truncations. The
same comparison will serve in the Wasserstein proof.

Choose constants
\begin{align*}
 |H_X|<A_-<\sigma^2+|H_X|<A_+ .
\end{align*}
Whenever the level lies in \([A_-,A_+]\), the corresponding correction
lies between the projections of \(R_n\) onto
\begin{align}
 [-A_+/m,A_-/m]\qquad\text{and}\qquad[-A_-/m,A_+/m],
 \label{eq:two}
\end{align}
respectively. The asymmetric endpoints account for both signs of
\(R_n\). Both intervals retain the correction when
\(|mR_n|\le A_-\), both give the lower bound \(D_n^2-A_+/m\),
and projection onto either interval is \(1\)-Lipschitz. Thus
the proof in Sections~\ref{sec:reduction} and~\ref{sec:omit}
applies to each. With positive denominators the corresponding
tails bound the desired tail from the two sides.

\subsubsection{Locating the median}
Let \(K=\lfloor n/B\rfloor\) be the number of complete batches.
For \(j=m,2m\), on a batch \(I\) the nonadjacent \(j\)-blocks
of \(X_{\cdot,d}\) are independent. Exact divisibility gives
\begin{align*}
 D_{I,j}(X_{\cdot,d})^2=
 \frac1B\sum_{J\subset I} S_J(X_{\cdot,d})^2
       -j\biggl(\frac{S_I(X_{\cdot,d})}B\biggr)^2 ,
\end{align*}
where the sum is over the consecutive \(j\)-blocks in \(I\).
Use \eqref{eq:proj} for their \(p\)th moments and \eqref{eq:win}
to compare their second moments with \(\Var S_j\). The moment
inequality for sums of independent centered variables in \(L^{p/2}\),
applied to the squares of alternate blocks, gives
\begin{align*}
 \biggl\| D_{I,j}(X_{\cdot,d})^2-\frac{\Var S_j}j\biggr\|_{p/2}
 \le C\bigl((j/B)^{1-2/p}+j/B+\tau_p(d)\bigr).
\end{align*}
The terms on the right come from the variation of the block
squares, centering within the batch, and the window approximation.
Their sum is \(o(1/m)\), in part~(i) since \(p=4\) and
\(B/m^3\to\infty\), and in part~(ii) since \(p>10/3\). By
\eqref{eq:join},
\begin{align}
 \sup_I\|M_I(X_{\cdot,d})-(\sigma^2+|H_X|)\|_{p/2}\longrightarrow0 .
 \label{eq:batch}
\end{align}

Take a closed interval around \(\sigma^2+|H_X|\) strictly inside
\([A_-,A_+]\). Batches of the same parity use disjoint innovations.
By \eqref{eq:batch} and the binomial bound in each parity class,
the probability that a quarter or more of the batch values miss
this interval is at most \(Ce^{-cK}\). By \eqref{eq:positive} the
cap \(\sqrt m\,D_n^2\) exceeds \(A_+\) on the window sample except
with probability \(Ce^{-cL}\). In part~(i) the number \(K\) of
batches grows as a positive power of \(m\), and the additive error
\(C(e^{-cK}+e^{-cL})\) is \(o(\barPhi(x)/\sqrt n)\) throughout
\eqref{eq:md}. In part~(ii) with \(m\le n^{2/7-\gamma}\) we have
\(K\ge c\,n/m^{7/2}\), which grows as a power of \(n\), and the same
holds for \(0\le x\le c_\star\min\{\sqrt m,\sqrt n/m^{7/4}\}\). Hence
\eqref{eq:two} gives the median assertions of
Proposition~\ref{prop:window}.

For the original observations put
\(\mathcal B=\{\widetilde A_n(X)\notin[A_-,A_+]\}\).
We record the bound needed later. Under \eqref{eq:power} and
the moment assumption of Theorem~\ref{thm:transport},
\begin{align}
 \P(\mathcal B)\le Ce^{-cK}+C(mB^{-a})^{p/2}.
 \label{eq:median}
\end{align}
To see this, factor the differences of the block squares for any
radius \(s\). By \eqref{eq:win} and H\"older's inequality,
\begin{align}
 \sup_I\|M_I(X)-M_I(X_{\cdot,s})\|_{p/2}
 \le C_p m\,\tau_p(s).
 \label{eq:batch-change}
\end{align}
The estimate holds for \(p\ge2\) whenever \(X_0\in L^p\) and
\(\tau_p(0)<\infty\). In fact each sum of length \(j\), divided by
\(\sqrt j\), has bounded \(L^p\) norm and changes by \(O(\tau_p(s))\)
in that norm. The same applies after centering in the batch.
The factor \(m\) comes from \eqref{eq:join}.

By \eqref{eq:batch-change} with \(s=d\) and \(s=B/2\),
\eqref{eq:batch} holds also for \(X_{\cdot,B/2}\).
At this wider radius alternate batches are still independent.
Thus, outside an event of probability \(Ce^{-cK}\), fewer than a
quarter of the approximating batches miss the smaller interval.
On restoring the observations, Markov's inequality for the fraction
of batches that move by more than the distance to the endpoints
gives probability at most \(C(mB^{-a})^{p/2}\) that at least
a quarter move this far. Otherwise more than half of the original
batch values belong to \([A_-,A_+]\). This proves \eqref{eq:median}.

\subsubsection{The errors of approximation}
For \(p\ge2\), \(X_0\in L^p\) and \(\tau_p(0)<\infty\), we have
\begin{align}
 \frac1{\sqrt n}\|S_n(X)-S_n(X_{\cdot,d})\|_p+
 \|D_n(X)-D_n(X_{\cdot,d})\|_p
 &\le C_p\tau_p(d),\notag\\
 \|R_n(X)-R_n(X_{\cdot,d})\|_{p/2}
 &\le C_p m\sup_i\|X_i-X_{i,d}\|_p .
 \label{eq:parts}
\end{align}
The statistic \(D_n\) is a seminorm of the sample, which we call the
block norm. The first bound thus follows from the reverse triangle
inequality and \eqref{eq:win}, applied to each block and to the whole
sample.
For the lag sum factor the differences of centered products.
There are at most \(nm\) products, each with weight at most \(2/n\).

Suppose the two block norms are bounded below by the same positive
constant. If each of the three quantities inside the norms in
\eqref{eq:parts} has absolute value at most \(\epsilon\), where the
sum is divided by \(\sqrt n\), then the two tail thresholds differ by at
most \(C(1+x)\epsilon\) for the levels \eqref{eq:levels} and for
the fixed intervals \eqref{eq:two}. In fact varying the block norm
\(t\) alone changes the squared denominator at rate at most
\(2t(1+\kappa_n/m)\) wherever the derivative exists, and the
denominator is bounded below by \(t/2\) for large \(n\).
For a fixed \(t\), projection is \(1\)-Lipschitz in the lag sum.
These facts apply also with the floor.

\begin{proof}[Proof of Theorem~\ref{thm:main} and Corollary~\ref{cor:log}]
Apply part~(ii) of Proposition~\ref{prop:window}. Its range
\eqref{eq:window-range} contains
\(0\le x\le c_\star\min\{m^{\alpha/2},\sqrt n/m\}\), and for
\(m\asymp n^{1/(2+\alpha)}\) both terms of this minimum are of order
\(n^{\alpha/(4+2\alpha)}\).
For \eqref{eq:levels} we must also ensure
\((A+\kappa_n)x^2/m\le c'\log n\). Since \(A=O(\log n)\)
and \(\alpha\le1\), this holds on the range of Corollary~\ref{cor:log}
after decreasing \(c_\star\). Under \eqref{eq:limit} it holds
throughout \(0\le x\le c_\star m^{\alpha/2}\).

By \eqref{eq:parts} and Markov's inequality all three errors are
bounded by \(Ce^{-c m^\alpha}\) except on a set of probability
\(Ce^{-c m^\alpha}\), with possibly different constants. For the
median, repeat the proof of \eqref{eq:median} with \(s=d\) in
\eqref{eq:batch-change}. Since \(m\tau_p(d)\le
Ce^{-cm^\alpha}\), the probability that a quarter of the batch
values move by more than a fixed positive distance is at most
\(Ce^{-cm^\alpha}\). Hence \(\P(\mathcal B)\le C(e^{-cK}+e^{-cm^\alpha})\).
By \eqref{eq:positive} and the bound on the change of \(D_n\), both
block norms are bounded below off a set of probability
\(C(e^{-cL}+e^{-cm^\alpha})\). Thus the cap exceeds \(A_+\), and
\eqref{eq:two} applies.

On the stated ranges all these probabilities together
are \(o(n^{-1/2}\barPhi(x))\) for sufficiently small \(c_\star\).
The threshold displacement \(C(1+x)e^{-c m^\alpha}\) is absorbed by
\eqref{eq:tail-shift}. Use the window estimate on a slightly larger
interval to allow for the displaced levels. At a displaced threshold
below zero use the complementary tail. This proves both estimates
for strict and nonstrict inequalities.
\end{proof}

\begin{proof}[Proof of Proposition~\ref{prop:logrange}]
By \eqref{eq:logconditions} and \eqref{eq:parts}, the normalized
sum and the block norm change by \(O(n^{-3/4})\) in \(L^p\),
and the lag correction by \(O(n^{-1})\) in \(L^{p/2}\).
Use \(n^{-1/2}\) as the tolerance for all three changes.
Markov's inequality gives the same exceptional probability
\(O(n^{-p/4})\) in each case.

For the median use the comparison \eqref{eq:two}.
In \eqref{eq:batch-change} we have \(m\tau_p(d)=O(n^{-1/2})\),
since \(m=O(n^{1/4})\). Starting with \eqref{eq:batch} and applying
Markov's inequality to the fraction of batches changing by more than
a fixed small constant gives
\(\P(\mathcal B)\le Ce^{-cK}+Cn^{-p/4}\).
As above, \eqref{eq:positive} and the block norm comparison ensure
that the cap is inactive and both denominators are bounded below
outside a set of probability \(O(n^{-p/4})\).

Thus the window tails at \(x\pm C(1+x)/\sqrt n\) bound the desired
probability up to this additive error. The shift costs
\(O((1+x)^2/\sqrt n)\) in relative error. For
\(x^2\le(p/2-1)\log n\), Mills' inequalities give
\begin{align*}
 \frac{n^{-p/4}}{\barPhi(x)}
 \le C(1+x)n^{-p/4} e^{x^2/2}
 \le C(1+x)/\sqrt n .
\end{align*}
Proposition~\ref{prop:window} at the two displaced levels now gives
the assertion, using the complementary tail if necessary.
\end{proof}

\begin{proof}[Proof of Corollary~\ref{cor:inference}]
Use the two relative tail estimates up to \(\sqrt{2\log(n+1)}\).
This level is in the stated ranges for large \(n\), since
\(\kappa_n=o(m)\). The function \((1+x^3)\barPhi(x)\) is bounded
and the tail at the endpoint is \(o(n^{-1/2})\).
Monotonicity gives the uniform bound. The closed interval misses
\(\mu\) precisely when \(|T_n(X)|>x\). Adding the two strict tails
proves the coverage estimate.
\end{proof}

\subsection{Proof of the Wasserstein bound}\label{sec:transport}

On the real line, coupling by common quantiles realizes the Wasserstein
distance. For a distribution function \(F\), write
\begin{align*}
 F^{-1}(u)&=\inf\{t\in\R:F(t)\ge u\},\qquad 0<u<1 .
\end{align*}
Let \(G\) be standard normal, with density \(\phi=\Phi'\).
If \(Y\in L^q\) has distribution function \(F\), then
\(F^{-1}(\Phi(G))\) has the law of \(Y\) and
\begin{align*}
 \W_q^q\bigl(\mathcal L(Y),N(0,1)\bigr)
 &=\int_{\R}|F^{-1}(\Phi(z))-z|^q\phi(z)\,dz .
\end{align*}
A relative tail estimate controls the integrand on the range where it
holds. We use the following inversion for the classical and for the
block-studentized sums.

\begin{lemma}[Quantile inversion]\label{lem:quantile}
Let \(Y\) be a random variable with distribution function \(F\).
Suppose that for some \(r\ge1\), \(\nu\ge1\) and \(\epsilon>0\),
\begin{align*}
 \biggl|\frac{\P\{\eta Y>x\}}{\barPhi(x)}-1\biggr|
 &\le\epsilon(1+x)^\nu,\qquad 0\le x\le r+1,\quad \eta=\pm1 .
\end{align*}
There are constants \(c_\nu,C_\nu>0\), depending only on \(\nu\), such
that \(\epsilon(2+r)^\nu\le c_\nu\) implies
\begin{align}
 |F^{-1}(\Phi(z))-z|&\le C_\nu\epsilon(1+|z|)^{\nu-1},
 \qquad |z|\le r . \label{eq:quantile}
\end{align}
\end{lemma}

\begin{proof}
One power of \(1+|z|\) is gained because the logarithm of the normal
tail decreases at the rate \(\phi/\barPhi\), which is increasing and
at least \(c_0(1+t)\) at \(t\ge0\) by Mills' inequalities.
Let \(1\le z\le r\) and \(\Delta=C_\nu\epsilon(1+z)^{\nu-1}\), and take
\(c_\nu\le1/(2C_\nu)\), so that \((1+z)\Delta\le1/2\). Moving from
\(z\) to \(z\pm\Delta\) then changes the logarithm of the normal tail
by at least \(\tfrac12c_0C_\nu\epsilon(1+z)^\nu\) in each direction.
By assumption, at \(z\pm\Delta\) the logarithm of the tail of \(Y\)
differs from that of the normal tail by at most
\(2^{\nu+1}\epsilon(1+z)^\nu\). For \(C_\nu\) sufficiently large we
therefore obtain
\begin{align*}
 F(z-\Delta)&<\Phi(z)<F(z+\Delta).
\end{align*}
These inequalities bracket the quantile, even at a jump of \(F\).
For \(-r\le z\le-1\) the same argument applies to the lower tails
\(\P\{Y<-x\}\). These are left limits of \(F\), and
\(F(t)\le F(s-)\le F(s)\) for \(t<s\), so the bracketing follows
again. Finally, on \([-2,2]\) the assumption gives
\(|F-\Phi|\le3^\nu\epsilon\), while \(\phi\ge\phi(2)\). For \(|z|<1\)
the bracketing therefore holds with
\(\Delta=2\cdot3^\nu\epsilon/\phi(2)\), which is at most one for
\(c_\nu\) small.
\end{proof}

\begin{proof}[Proof of Corollary~\ref{cor:classical-iid}]
Let \(F_n\) be the distribution function of \(S_n/\sqrt{Q_n}\).
The deterministic bound \(|S_n|/\sqrt{Q_n}\le\sqrt n\) suggests where
to stop using the tail estimate. A set of probability \(O(n^{-q})\)
contributes at most \(O(n^{-1/2})\) to the \(L^q\) norm of the ratio.
Take
\begin{align*}
 r_n=\sqrt{2q\log(n+1)},\qquad u=\P(|G|>r_n)\le2(n+1)^{-q}.
\end{align*}
Since \(r_n+1=o(n^{1/6})\), \eqref{eq:independent} applies to both
signs up to \(r_n+1\). The convention on \(Q_n=0\) changes the tail
ratios there by at most \(\P(X_1=0)^n/\barPhi(r_n+1)=o(n^{-1/2})\).
Right limits give the strict tails. By Lemma~\ref{lem:quantile} with \(\nu=3\),
the coupling error on \(|G|\le r_n\) has \(L^q\) norm at most
\(C\|1+G^2\|_q/\sqrt n\). On the remaining set,
\begin{align*}
 \|\bigl(F_n^{-1}(\Phi(G))-G\bigr)\ind_{\{|G|>r_n\}}\|_q
 &\le \sqrt n\,u^{1/q}+\|G\|_{2q}u^{1/(2q)}
 \le C_q n^{-1/2}.
\end{align*}
Enlarging \(C_q\) covers the finitely many smaller \(n\).
\end{proof}

\begin{proof}[Proof of Corollary~\ref{cor:classical-one}]
The variance factor in Theorem~3.1 of \cite{GaoShaoShi} is \(a_n^2\),
which stays bounded above and away from zero. For each sign \(\eta=\pm1\)
their estimate gives
\begin{align*}
 \frac{\P\{\eta S_n>a_n x\sqrt{Q_n}\}}{\barPhi(x)}
 &=1+O\bigl((1+x)^2 n^{-1/4}\bigr),
 \qquad 0<x\le c n^{1/8}.
\end{align*}
For \(x>0\) the strict inequality excludes \(Q_n=0\), as does our
convention for the ratio. Taking \(x\downarrow0\) gives the bound
at zero. For the distribution
function \(F_n\) of \(S_n/(a_n\sqrt{Q_n})\), Lemma~\ref{lem:quantile}
with \(\nu=2\) gives
\begin{align*}
 |F_n^{-1}(\Phi(z))-z|&\le C_q(1+|z|)n^{-1/4},
 \qquad |z|\le\sqrt{2q\log(n+1)} .
\end{align*}
Beyond these levels the deterministic
bound \(\sqrt n/a_n\) gives a contribution \(O_q(n^{-1/2})\) to the
\(L^q\) coupling error, as above. Multiplication by \(a_n\) proves
the first claim. For the limiting variance, let
\(a_\infty=\lim_n a_n>0\) and couple \(a_nG\) and \(a_\infty G\) using
the same standard normal \(G\). Then
\(\|a_nG-a_\infty G\|_q=|a_n-a_\infty|\,\|G\|_q=O_q(n^{-1})\).
\end{proof}

\subsubsection{Sums over separated intervals}

We now turn to the centered block sums. The deterministic bound
\(\sqrt n\) for the classical ratio is lost. For example, on a
constant sample \(D_n\) vanishes, whatever the size of the sample
mean. A direct application of H\"older's inequality to the numerator
on an event of probability \(u\) gives a factor \(u^{1/q-1/p}\)
in \(L^q\). At \(q=p\) the probability disappears.

Suppose, however, that the sample mean is large and \(D_n\) is
small. Then the sums over the first and last thirds of the blocks
must \emph{both} be large. For the window observations these two
sums are independent. This restores a positive power of \(u\).
Using more intervals gives moments of any fixed order.

More precisely, all the levels considered here satisfy
\(D_n(V)\le C\widehat s_n(V)\) on every sample, since the absolute
correction is bounded by \(o(1)D_n(V)^2+o(h_n)\).
If \(J\) is a union of whole blocks with \(|J|\ge cn\), then
\(|S_J(V)-|J|\bar V_n|\le \sqrt{nL}\,D_n(V)\) by Cauchy--Schwarz, so
that \(|\bar V_n|\le(|S_J(V)|+\sqrt{nL}\,D_n(V))/(cn)\). Applying this to
each of \(k\) such intervals \(J_1,\ldots,J_k\) and dividing by
\(\widehat s_n(V)\ge\max\{\sqrt{h_n},D_n(V)/C\}\) gives
\begin{align}
 |T_{n,h}(V)|\le C\sqrt L+
 \frac{C}{\sqrt{nh_n}}\min_{1\le i\le k}|S_{J_i}(V)|.
 \label{eq:two-sums}
\end{align}
The constant can depend on \(c\). If the sums are independent with
\(L^s\) norms at most \(C\sqrt n\), their minimum in absolute value
has \(L^{ks}\) norm at most \(C\sqrt n\). Its \(ks\)th power is
bounded by the product of their \(s\)th absolute powers.
Consequently, for any event \(E\) of probability \(u\),
\begin{align}
 \|T_{n,h}(V)\ind_E\|_q
 \le C\bigl(\sqrt L\,u^{1/q}+h_n^{-1/2}u^{1/q-1/(ks)}\bigr),
 \qquad 1\le q<ks .
 \label{eq:separated}
\end{align}
Independence is used before restricting to \(E\). In particular
\(E\) may depend on all the sums.

\begin{proof}[Proof of Corollary~\ref{cor:finite}]
Fix \(k\) with \(4k>q\). Choose \(k\) disjoint intervals of
\(\lfloor L/(2k)\rfloor\) blocks each, leaving at least one full
block between successive intervals. The sums of \(X_{\cdot,d}\)
over them are independent and have \(L^4\) norms at most \(C\sqrt n\)
by \eqref{eq:proj}. Take \(r_n=K_q\sqrt{\log(n+1)}\) and use the
common-quantile coupling with \(G\). On \(\{|G|\le r_n\}\),
Proposition~\ref{prop:window} and Lemma~\ref{lem:quantile} bound the
error by \(C_q(1+G^2)/\sqrt n\). For the complementary event take
\(s=4\) in \eqref{eq:separated}. Since
\(u\le 2(n+1)^{-K_q^2/2}\), choosing \(K_q\) large enough makes
both terms \(o(n^{-1/2})\), as well as
\(\|G\|_{2q}u^{1/(2q)}\). For a fixed window the original observations
coincide with their conditional means for all sufficiently large \(n\).

If \(X\) is one-dependent, the sums of \(X_i\) on these intervals are
independent. Each has \(L^4\) norm \(O(\sqrt n)\), by summing the even
and odd observations separately. Thus \eqref{eq:separated} applies to
both samples. Under \eqref{eq:model} with \(p=4\) we also have
\begin{align*}
 \|T_{n,h}(X)-T_{n,h}(X_{\cdot,d})\|_{4/3}\le Ce^{-c m^\alpha}.
\end{align*}
Indeed, \eqref{eq:win} gives exponentially small errors in \(L^4\)
for each observation and hence in \(L^2\) for each quadratic form.
The median changes by at most the largest change among its entries.
The function \(v\mapsto\max\{v,h_n\}^{-1/2}\) has Lipschitz constant
\(\tfrac12 h_n^{-3/2}\). Apply H\"older's inequality to the product
with the numerator, decreasing \(c\) to absorb polynomial factors.
By Markov's inequality the probability that the absolute difference
exceeds \(n^{-1/2}\) decays faster than any power of \(n\).
Applying \eqref{eq:separated} to both statistics on this event proves
the last assertion by the triangle inequality.
\end{proof}

\subsubsection{Comparing the two denominators}

By \eqref{eq:win} the \(L^p\) error of the normalized numerator is
\(O(m^{-a})\). This is just the error allowed in \eqref{eq:rate}.
For the standard deviation the same estimate would leave a difficulty.
On subtracting the ratios we have to multiply the change in the
standard deviation by the window statistic, which can be of order
\(\sqrt{\log n}\) even on the central quantiles. We separate a
deterministic bound of order \(m^{-a}\) from a random remainder.
Only the latter will be multiplied by \(\sqrt{\log n}\).

\begin{lemma}[Stability of the scale]\label{lem:stable}
Suppose that the assumptions of Theorem~\ref{thm:transport} hold. Let
the level be \(A_n(V)=\max\{A,\kappa_n D_n(V)^2\}\) with
\(A=O(\log n)\) and \(\kappa_n=O(m/\log n)\), or let the correction be
projected onto either fixed interval in \eqref{eq:two}.
Then, for every \(c>0\), on the event
\(\{D_n(X)\wedge D_n(X_{\cdot,d})\ge c\}\) we have
\begin{align}
 |\widehat s_n(X)-\widehat s_n(X_{\cdot,d})|
 \le C m^{-a}+U,\qquad
 \|U\|_p\le C m^{-a}/\sqrt{\log n}
 \label{eq:sd}
\end{align}
for some nonnegative random variable \(U\).
\end{lemma}

\begin{proof}
Use \(|v|_n=(n^{-1}\sum_{i=1}^n v_i^2)^{1/2}\) for the normalized
Euclidean norm. Let \(P\) subtract the sample mean and put
\begin{align*}
 H_{ij}=\frac{|i-j|}m\ind_{\{|i-j|\le m\}},
 \qquad \Delta_i=X_i-X_{i,d}.
\end{align*}
The lag correction before truncation is
\(R_n(V)=(PV)^\top H(PV)/n\). The matrix \(H\) has operator norm
at most \(Cm\), by its row sums. Expanding the quadratic form gives
\begin{align}
 |R_n(X)-R_n(X_{\cdot,d})|
 &\le C m|\Delta|_n^2+
       2|\Delta|_n\,|HPX_{\cdot,d}|_n .
 \label{eq:expand-lag}
\end{align}
Also \(|D_n(X)-D_n(X_{\cdot,d})|\le D_n(\Delta)\le\sqrt{2m}|\Delta|_n\),
by Cauchy--Schwarz on each block and \(|P\Delta|_n\le|\Delta|_n\).

We shall prove two estimates,
\begin{align}
 \sqrt m\,|\Delta|_n
 &\le C m^{-a}+U_1,\qquad
 \|U_1\|_p\le C m^{-a}(m/n)^{1/4},\notag\\
 m^{-1/2}|HPX_{\cdot,d}|_n
 &\le C\bigl(1+D_n(X_{\cdot,d})\bigr)+U_2,\qquad
 \|U_2\|_p\le C m^{-1/2}(m/n)^{1/4}.
 \label{eq:two-norms}
\end{align}
The gain \(m^{-1/2}\) in the second remainder is important when
\(\kappa_n\) is large. It comes from retaining the whole block sums
in the bound. Only fluctuations within a block require a new estimate.

For both bounds we use the following observation. If \(Y_i\) is
centered and depends only on innovations within distance \(Cr\) of
\(i\), then for \(s\ge2\),
\begin{align}
 \biggl\|\frac1n\sum_{i=1}^n Y_i\biggr\|_s
 \le C_s\sqrt{r/n}\,\max_i\|Y_i\|_s .
 \label{eq:average}
\end{align}
Indeed, divide the indices into residue classes modulo
\(1+\lceil 2Cr\rceil\). In each class the summands are independent.
Bound the norm of the sum by \(C_s\) times the square root of the
sum of the squared norms, and add over classes by Cauchy--Schwarz.

\smallskip\noindent\emph{The approximation error.}
Telescope the conditional means over \(r=d,2d,4d,\ldots\).
By \eqref{eq:win} the increments
\(\Delta_{i,r}=X_{i,2r}-X_{i,r}\) have \(L^p\) norms bounded
by \(Cr^{-a-1/2}\). For each \(r\),
\begin{align*}
 |\Delta_{\cdot,r}|_n
 \le C r^{-a-1/2}+
 \biggl|\frac1n\sum_i
   \bigl(\Delta_{i,r}^2-\E\Delta_{i,r}^2\bigr)\biggr|^{1/2}.
\end{align*}
By \eqref{eq:average} with \(s=p/2\), the last term has \(L^p\)
norm at most \(Cr^{-a-1/2}(r/n)^{1/4}\).
Summing over \(r\) and multiplying by \(\sqrt m\) gives the first
bound in \eqref{eq:two-norms}.

\smallskip\noindent\emph{The weighted sums in the lag correction.}
For a sample \(V\), split the block \(I_\ell\) immediately after site
\(j\in I_\ell\). Denote the sums on the two pieces by
\(B_j^-(V)\) and \(B_j^+(V)\), taking the empty sum to be zero.
Write \(M_j(V)=\min\{|B_j^-(V)|,|B_j^+(V)|\}\). Then
\(|B_j^-(V)|\le |B_\ell(V)|+M_j(V)\): if the whole block sum is small
and the first partial sum is large, the complementary sum must also
be large.

To apply this observation to a row of \(H\), sum by parts on each
block. For \(I_\ell=\{u,\ldots,v\}\),
\begin{align*}
 \sum_{j=u}^v H_{ij}V_j
 = H_{iv} B_\ell(V)+
        \sum_{j=u}^{v-1}(H_{ij}-H_{i,j+1})B_j^-(V).
\end{align*}
The matrix of absolute differences
\((|H_{ij}-H_{i,j+1}|)_{i,j}\), restricted to cuts inside blocks,
has bounded row and column sums. Indeed the entries of each row
change by at most \(1/m\) over at most \(2m\) steps, apart from
two jumps of size one, and the same count holds in each column.
Hence its Euclidean operator norm is bounded. Each row meets at
most three blocks, and any block meets the supports of at most
\(4m\) rows. The terms involving whole blocks are therefore bounded
in row \(i\) by \(C\sum_{\ell:I_\ell\cap[i-m,i+m]\ne\varnothing}|B_\ell(V)|\).
Squaring and summing over \(i\) gives
\begin{align*}
 |HV|_n
 &\le C\biggl(\frac mn\sum_\ell B_\ell(V)^2\biggr)^{1/2}
        +C|M(V)|_n,\\
 |HPV|_n
 &\le C\sqrt m\, D_n(V)+Cm|\bar V_n|+C|M(V)|_n .
\end{align*}
For the second inequality use \(\sum_\ell d_\ell^2\le2mn\) and
the operator norm of \(H\).

It remains to estimate \(M_j(X_{\cdot,d})\). Condition each of the
two partial sums on the innovations in its own interval, and call
the results \(\widetilde B_j^-,\widetilde B_j^+\). They are independent and have
\(L^p\) norms at most \(C\sqrt m\) by \eqref{eq:proj}. Thus
\(M_j^\circ=\min\{|\widetilde B_j^-|,|\widetilde B_j^+|\}\) satisfies
\(\|M_j^\circ\|_{2p}\le C\sqrt m\).
The error
\begin{align*}
 E_j=|B_j^-(X_{\cdot,d})-\widetilde B_j^-|
     +|B_j^+(X_{\cdot,d})-\widetilde B_j^+|
\end{align*}
has \(L^p\) norm at most a constant. Indeed at a site \(i\) at
distance \(s\) from the nearer endpoint of the piece, conditioning
on that piece retains the entire window of radius \(s\). The error
is zero for \(s\ge d\). Otherwise, compare with \(X_{i,s}\) and
use contraction and \eqref{eq:win} to bound the norm of the error
by \(C(1+s)^{-a-1/2}\), using the moment bound at \(s=0\).
The sum from both ends is bounded independently of the cut.

Both \(M_j^\circ\) and \(E_j\) use only innovations within distance
\(3m\) of \(j\). Applying \eqref{eq:average} to their centered
squares at orders \(p\) and \(p/2\), respectively, yields
\begin{align*}
 \bigl\||M^\circ|_n^2-\E|M^\circ|_n^2\bigr\|_p
 &\le C m\sqrt{m/n},\\
 \bigl\||E|_n^2-\E|E|_n^2\bigr\|_{p/2}
 &\le C\sqrt{m/n}.
\end{align*}
For the first bound we can divide by a quantity of order \(\sqrt m\),
since the estimate is already in \(L^p\). For the second we must
take a square root to pass from \(L^{p/2}\) to \(L^p\). Indeed, for
\(Y\ge0\) and \(b^2\ge\E Y\), \(b>0\),
\begin{align*}
 (\sqrt Y-b)_+\le \min\bigl\{ |Y-\E Y|/b,\ \sqrt{|Y-\E Y|}\bigr\}.
\end{align*}
With \(b=C\sqrt m\) and \(b=C\), respectively, this gives
\begin{align*}
 \bigl\|(|M^\circ|_n-C\sqrt m)_+\bigr\|_p&\le C m/\sqrt n,\\
 \bigl\|(|E|_n-C)_+\bigr\|_p&\le C(m/n)^{1/4}.
\end{align*}
Now \(M_j(X_{\cdot,d})\le M_j^\circ+E_j\) and
\((m/n)\|S_n(X_{\cdot,d})\|_p\le C m/\sqrt n\).
Since \(n\ge c m^4\), \(m/\sqrt n\le C(m/n)^{1/4}\).
Dividing the bound for \(|HPX_{\cdot,d}|_n\) by \(\sqrt m\) now
gives the second assertion of \eqref{eq:two-norms}.

\smallskip\noindent\emph{Taking the square root.}
Hold the block norm fixed at \(t=D_n(X_{\cdot,d})\ge c\) and change
the lag correction from \(R_n(X_{\cdot,d})\) to \(R_n(X)\).
The projection interval has length at most \(Ct^2/\log n\) for all
the rules of the lemma. Each standard deviation is at least \(t/2\)
for large \(n\). Thus the change is at most
\begin{align*}
 C\min\biggl\{\frac{|R_n(X)-R_n(X_{\cdot,d})|}{t},
                      \frac{t}{\log n}\biggr\}.
\end{align*}
By subadditivity of \(u\mapsto\min\{u,t/\log n\}\) on \(u\ge0\),
we can apply this bound separately to each term obtained by using
\eqref{eq:expand-lag} and \eqref{eq:two-norms}. For the term
\(m|\Delta|_n^2\) take the geometric mean of the two bounds.
For the product term, expand
\((Cm^{-a}+U_1)(C(1+t)+U_2)\). Use \(t\ge c\) and division by
\(t\) for all terms except \(U_1U_2\), for which we again take
the geometric mean. Finally change the block norm to \(D_n(X)\).
With the lag sum fixed, the standard deviation is uniformly
Lipschitz in the block norm on \([c,\infty)\). Indeed the derivative
of the squared scale at \(t\), where it exists, has absolute value
at most \(2t(1+\kappa_n/m)\), and the scale is at least \(t/2\).
Consequently the total change is bounded by
\begin{align*}
 C\biggl(m^{-a}+U_1+m^{-a}U_2+
                       \sqrt{\frac{U_1U_2}{\log n}}\biggr).
\end{align*}
Since \(n\asymp m^{2a}\),
\begin{align*}
 \|U_1U_2\|_{p/2}
 \le C m^{-a-1/2}(m/n)^{1/2}
 \le C' m^{-2a}.
\end{align*}
The other two random terms have \(L^p\) norms of order
\(o(m^{-a}/\sqrt{\log n})\), proving \eqref{eq:sd}.
\end{proof}

\subsubsection{The quantile coupling}\label{sec:quantile}

\begin{proof}[Proof of Theorem~\ref{thm:transport}]
We first prove \eqref{eq:rate} at \(q=p\) for \eqref{eq:levels} with
\(\kappa_n=O(m/\log n)\) and for the two fixed intervals
\eqref{eq:two}. Let \(F\) be the distribution function of
\(T_{n,h}(X_{\cdot,d})\). Given its observed value \(t\), put
\begin{align*}
 \Phi(G)=F(t-)+U_0\bigl(F(t)-F(t-)\bigr),
\end{align*}
where \(U_0\) is uniform on \((0,1)\) and independent of the innovations.
This spreads the mass of each atom uniformly over the corresponding
jump of \(F\). Thus \(G\) is standard normal,
\(F^{-1}(\Phi(G))=T_{n,h}(X_{\cdot,d})\) almost surely, and the
joint law of \(X\) and its conditional means is preserved.

Take \(r_n=K_p\sqrt{\log(n+1)}\) with \(K_p^2>2p\).
Apply Proposition~\ref{prop:window} up to \(r_n+1\). Its proof
applies to the two asymmetric intervals by the comparison in
Section~\ref{sec:transfer}. Hence Lemma~\ref{lem:quantile} gives
\begin{align}
 |T_{n,h}(X_{\cdot,d})-G|\le C_p(1+G^2)/\sqrt n
 \qquad\text{on }\{|G|\le r_n\}.
 \label{eq:quant}
\end{align}

\smallskip\noindent\emph{Small denominators and extreme quantiles.}
For these two estimates alone, we can afford a wider window. We
want \(r^{-a}\) smaller than \(m^{-2a}\) by a power of \(m\),
while \(n/r\) still grows as a power of \(m\). Since \(n\asymp m^{2a}\)
and \(a\ge2\), take \(r=m^3\). For some \(c_1>0\) we claim
\begin{align}
 \P\{D_n(X)\wedge D_n(X_{\cdot,d})<c_1\}\le C m^{-3ap}.
 \label{eq:small}
\end{align}
For \(X_{\cdot,r}\) omit the last block and separate the full blocks
by residue classes modulo \(1+\lceil 2r/m\rceil\).
In each class the block sums are independent. Pair them successively.
For every real \(z\) and every pair of sums \(u,v\) we have
\((u-mz)^2+(v-mz)^2\ge (u-v)^2/2\).
This removes the sample mean from the lower bound. By \eqref{eq:win},
\eqref{eq:proj} and \(\Var S_m(X)/m\to\sigma^2>0\), the differences
have second moments at least \(cm\) and fourth moments at most \(Cm^2\).
Each class has order \(n/r\) pairs. The exponential Markov inequality
applied to the negative sum of their squared differences, using
\(e^{-t}\le1-t+t^2/2\) for \(t\ge0\), bounds the probability of
falling below half the expected sum by \(Ce^{-cn/r}\).
Summing the lower bounds over the classes gives
\(D_n(X_{\cdot,r})\ge 2c_1\) outside a set of probability
\(Cm^2e^{-cn/r}\), for sufficiently small \(c_1\).
The same argument works for \(X_{\cdot,d}\).
Finally \(\|D_n(X-X_{\cdot,r})\|_p\le C r^{-a}\) by \eqref{eq:win}
applied to each block and the full sum. Markov's inequality proves
\eqref{eq:small}.

Let \(E\) be the union of the event in \eqref{eq:small} and
\(\{|G|>r_n\}\), so \(u=\P(E)=O(m^{-(2a+\epsilon)p})\) for some
\(\epsilon>0\). Apply \eqref{eq:two-sums} to \(X\) with \(J_1,J_2\)
the first and last \(\lfloor L/3\rfloor\) blocks respectively.
Replace \(X\) by \(X_{\cdot,r}\) in the minimum only. By \eqref{eq:win}
the cost in \(L^p\) for each sum is \(O(\sqrt n\,m^{-3a})\).
The two new sums are independent, since \(r=o(n)\).
As in \eqref{eq:separated},
\begin{align*}
 \|T_{n,h}(X)\ind_E\|_p
 \le C_p\bigl(\sqrt L\,u^{1/p}
          +h_n^{-1/2}(u^{1/(2p)}+m^{-3a})\bigr)=o(m^{-a}).
\end{align*}
Here \(\sqrt L\asymp m^{a-1/2}\). The normal term is bounded by
\(\|G\|_{2p}u^{1/(2p)}=o(m^{-a})\).

\smallskip\noindent\emph{Central quantiles.}
On \(E^c\) both denominators are bounded below. Subtracting the
ratios gives
\begin{align*}
 |T_{n,h}(X)-T_{n,h}(X_{\cdot,d})|
 &\le C n^{-1/2}|S_n(X)-S_n(X_{\cdot,d})|\\
 &\quad + C |T_{n,h}(X_{\cdot,d})|\,
             |\widehat s_n(X)-\widehat s_n(X_{\cdot,d})| .
\end{align*}
The first term has \(L^p\) norm \(O(m^{-a})\) by \eqref{eq:win}.
For the second, \eqref{eq:quant} bounds the window statistic on this
event in \(L^p\) by a constant and pointwise by \(2r_n\). Apply the
first bound to the deterministic term of \eqref{eq:sd} and the second
to its random remainder. The result is \(O(m^{-a})=O(n^{-1/2})\).
Combining the two events and using \eqref{eq:quant} once more proves
\eqref{eq:rate} for these levels.

\smallskip\noindent\emph{The median.}
Project \(\widetilde A_n(X)\) onto \([A_-,A_+]\) and omit the cap.
Denote the resulting statistic with floor by \(T^*\). At each sample
it lies between the two statistics with intervals \eqref{eq:two}.
For positive numerators the order of the bounds is fixed, and for
negative numerators it reverses. All three statistics have the sign
of the same numerator. Their quantiles therefore have the corresponding
order on either side of the common mass at zero. At each probability,
the \(p\)th power of the quantile error for \(T^*\) is bounded by
the sum of the \(p\)th powers of the two bounding errors. Integration
gives \(\W_p(\mathcal L(T^*),N(0,1))=O(m^{-a})\).

On \(\mathcal B^c\) the actual statistic equals \(T^*\). Indeed
when the cap binds there, \(D_n^2\le A_+/\sqrt m\), so both
variances are below \(h_n\) for large \(n\). On every sample the
capped variance with floor is at least
\(\max\{h_n,(1-1/\sqrt m)D_n^2\}\), while that for \(T^*\) is at
most \(\max\{h_n,D_n^2+A_+/m\}\).
Hence \(|T_{n,h}(X)|\le C|T^*|\). Coupling \(T^*\) to a standard
normal \(G^*\) by its randomized quantile as above yields
\begin{align*}
 \|T_{n,h}(X)-T^*\|_p
 &\le C\|T^*-G^*\|_p+C\|G^*\|_{3p}\P(\mathcal B)^{2/(3p)}
 =O(m^{-a}).
\end{align*}
For the last step use \eqref{eq:median}. The number \(K\) of batches
grows at least as a positive power of \(m\), and
\((mB^{-a})^{1/3}\le C m^{-a}\) whenever \(B\ge c m^{3+1/a}\).
With \(B=2m\lfloor m^{5/2}\rfloor\) both conditions hold even at
\(a=2\), where \(K\asymp\sqrt m\). The longer batches of size
\(2m^4\) also work for \(a>2\), but at \(a=2\) their number would
stay bounded. The triangle inequality and monotonicity in \(q\)
complete the proof.
\end{proof}

\subsection{The moment restriction and the unknown mean}\label{sec:unknown-mean}

\begin{proof}[Proof of Proposition~\ref{prop:sharp}]
A common shift need only persist with positive probability, however
small, to make the \(q\)th moment infinite. To choose its size,
take symmetric i.i.d.\ marks \((\xi_i)_{i\in\mathds Z}\) with
\begin{align*}
 \P\{\xi_i=2^k\}=\P\{\xi_i=-2^k\}
 =c_p\,\frac{2^{-kp}}{k^2},\qquad k\ge1 ,
\end{align*}
where \(c_p\) normalizes the probabilities. Their \(p\)th absolute
moment is \(2c_p\sum_{k\ge1}k^{-2}\). The corresponding series
diverges for every \(q>p\).

Take i.i.d.\ Bernoulli variables \(r_i\) with \(\P\{r_i=1\}=1-\rho\).
Draw a new mark whenever \(r_i=1\), and add i.i.d.\ standard normal
noise \(Z_i\) so that the sample varies even while the mark is fixed.
All three sequences are independent. Put
\begin{align*}
 J_i=\max\{j\le i:r_j=1\},\qquad X_i=\xi_{J_i}+Z_i .
\end{align*}
The last draw exists almost surely. This gives a centered, strictly
stationary causal process with \(X_0\in L^p\).

Replacing the innovation at time \(i-j\) can affect \(X_i\) only
if there is no new draw in the following \(j\) steps. Conditional
on the Bernoulli variables in both copies, each selected mark still
has the law of \(\xi_0\). Thus
\(\theta_{j,p}\le2\|\xi_0\|_p\,\rho^{j/p}\) for \(j\ge1\).
Two observations at lag \(h\) use the same mark index with probability
\(\rho^{|h|}\), so
\begin{align*}
 \gamma_X(h)=\Var(\xi_0)\rho^{|h|}+\ind_{\{h=0\}},\qquad
 \sigma^2=1+\Var(\xi_0)\frac{1+\rho}{1-\rho}.
\end{align*}

With probability \(\rho^{n-1}\) no new draw occurs at times
\(2,\ldots,n\). This event is independent of \(\xi_{J_1}\) and
\(Z=(Z_1,\ldots,Z_n)\). On it \(Y_i=\mu+\xi_{J_1}+Z_i\) for every
\(1\le i\le n\). For estimators with the stated translation
properties,
\begin{align*}
 U_n(\mu)=\frac{\sqrt n\,\bigl(\xi_{J_1}+\widehat\mu_n(Z)\bigr)}
                 {\widehat\sigma_n(Z)} .
\end{align*}
Conditional on \(Z\), the scale is finite and positive, while the
shifted mark still has infinite \(q\)th moment. This proves the
first assertion.

For arbitrary estimators, choose \(b>0\) such that
\(\{|\widehat\mu_n(Z)|\le b,\ \widehat\sigma_n(Z)\le b\}\) has
probability \(\delta>0\). Take the true mean to be \(2^k\). If the
mark at time \(1\) is \(-2^k\) and persists through time \(n\), the
observed sample is exactly \(Z\). The estimators therefore see the
same data for every \(k\). For \(2^k\ge2b\), the location error on
the indicated event is at least \(2^{k-1}\). Independence gives
\begin{align*}
 \E_{2^k}|U_n(2^k)|^q
 \ge \delta\rho^{n-1} c_p\biggl(\frac{\sqrt n}{2b}\biggr)^q
       \frac{2^{k(q-p)}}{k^2}\longrightarrow\infty
       \qquad(k\to\infty).
\end{align*}
In every coupling with \(G\sim N(0,1)\), the \(L^q\) distance is
at least \(\bigl(\E_\mu|U_n(\mu)|^q\bigr)^{1/q}-\|G\|_q\).
This gives the claimed Wasserstein lower bound.
\end{proof}

If a scale can vanish, the argument applies on
\(\{\widehat\sigma_n(Z)>0\}\). Since \(Z\) has an everywhere
positive density, it suffices that the scale be positive on a set
of positive Lebesgue measure. For the convention in
\eqref{eq:statistic}, suppose there are at least two blocks and
the lower bound for \(\widehat v_n\) in \eqref{eq:floor} has
positive coefficient on \(D_n^2\). Take a sample with block sums
\(t,-t,0,\ldots,0\). For large \(t\) the lower bound is positive
throughout a neighborhood of that sample. The conclusion therefore
applies also to \(T_n(X)\) without a variance floor.

\begin{proof}[Proof of Proposition~\ref{prop:classical-dependent}]
Choose \(p<\nu<q+2\). A mark with tail exponent \(\nu\) has a finite
\(p\)th moment. Among \(n\) marks the chance that one exceeds
\(\sqrt n\) is of order \(n^{1-\nu/2}\), larger than \(n^{-q/2}\).
We give a mark of this size a duration of order \(\log n\), so that
it also produces a large self-normalized sum.

At each integer \(i\) take two independent symmetric signs
\(e_i,\xi_i\) and an independent mark \(M_i\) with
\(\P\{M_i>t\}=t^{-\nu}\) for \(t\ge1\). Take the triples i.i.d.
A mark lasts for \(L_i=1+\lfloor H\log M_i\rfloor\) observations.
Set
\begin{align*}
 X_k=e_k+\lambda\sum_{j\ge0}\xi_{k-j}M_{k-j}
                  \ind_{\{L_{k-j}>j\}} .
\end{align*}
We shall choose \(H\) large. For each \(H\), choose \(0<\lambda\le1\)
so that \(\lambda^2\E(M_0^2 L_0^2)\le1\). For \(j\ge1\),
\begin{align*}
 \theta_{j,p}
 \le2\lambda\|M_0\ind_{\{L_0>j\}}\|_p
 \le C\lambda e^{-(\nu-p)j/(Hp)} .
\end{align*}
The same summable bound gives convergence of the defining series in
\(L^p\). The process is centered, stationary and causal. Summing
over the possible starting sites of a common mark gives
\begin{align*}
 \gamma_X(h)=\ind_{\{h=0\}}+\lambda^2\E[M_0^2(L_0-h)_+],
 \qquad h\ge0 .
\end{align*}
Consequently all covariances are nonnegative and
\begin{align*}
 \gamma_X(0)=1+\lambda^2\E(M_0^2 L_0),\qquad
 \sigma^2=1+\lambda^2\E(M_0^2 L_0^2)\le2 .
\end{align*}

Consider a site \(n/4\le i\le n/2\) with
\(\xi_i=1\) and \(\sqrt n\le\lambda M_i\le2\sqrt n\).
At any such site this event has probability of order \(n^{-\nu/2}\).
For large \(n\) the mark lasts at least \((H/2)\log n\) steps and
lies entirely inside the sample. Delete just this mark, and denote
the sum and sum of squares of the remaining observations by
\(S_n^{(i)}\) and \(Q_n^{(i)}\). They are independent of
\((\xi_i,M_i)\). Before conditioning on this pair the deleted
contribution is centered, so
\begin{align*}
 \E[(S_n^{(i)})^2]\le\Var S_n\le2n,\qquad
 \E Q_n^{(i)}\le\E Q_n\le2n .
\end{align*}
Thus conditionally on the pair, with probability tending to one
uniformly over the indicated sites and sizes,
\begin{align*}
 |S_n^{(i)}|\le\tfrac12\lambda M_i L_i,\qquad
 \sqrt{Q_n^{(i)}}\le\lambda M_i\sqrt{L_i}.
\end{align*}
Indeed the two failure probabilities are \(O(L_i^{-2})\) and
\(O(L_i^{-1})\). Adding the mark back and using the triangle
inequality for \(\sqrt{Q_n}\) gives
\(S_n/\sqrt{Q_n}\ge\sqrt{L_i}/4\).

There are of order \(n\) possible starting sites. Summing over
them and subtracting the pairwise intersections gives
\begin{align*}
 \P\{S_n/\sqrt{Q_n}\ge t_n\}\ge c n^{1-\nu/2},
 \qquad t_n=\tfrac14\sqrt{(H/2)\log n}.
\end{align*}
Indeed, two successes require large marks at two distinct sites.
The sum of their joint probabilities is therefore
\(O(n^{2-\nu})=o(n^{1-\nu/2})\) by independence of the marks.

The Gaussian law in the proposition has variance
\(\sigma^2/\gamma_X(0)\le2\), uniformly in \(H\). Its probability
above \(t_n/2\) is at most
\(\barPhi(t_n/(2\sqrt2))=o(n^{1-\nu/2})\) for \(H\) sufficiently
large. In every coupling the two variables differ by at least
\(t_n/2\) when the ratio is at least \(t_n\) and the Gaussian
variable is at most \(t_n/2\). Hence
\begin{align*}
 \W_q\bigl(\mathcal L(S_n/\sqrt{Q_n}),N(0,\sigma^2/\gamma_X(0))\bigr)
 \ge c_q\sqrt{\log n}\,n^{-(\nu-2)/(2q)} .
\end{align*}
Since \(\nu-2<q\), multiplication by \(\sqrt n\) gives the claim.
\end{proof}

For \(q>p\), choose \(p<\nu<q\) in the preceding construction.
Fix \(n\) and remove the mark starting at time \(1\), leaving a
sample \(V\) independent of that mark. On
\(\{\xi_1=1,L_1\ge n\}\) the observations are \(V+\lambda M_1\).
By \eqref{eq:common-shift},
\begin{align*}
 T_{n,h}(X)=T_{n,h}(V)+\frac{\sqrt n\,\lambda M_1}{\widehat s_n(V)} .
\end{align*}
The condition \(L_1\ge n\) puts only a lower bound on \(M_1\).
Since \(\E[M_1^q\ind_{\{L_1\ge n\}}]=\infty\), conditioning
on \(V\) shows that the block-studentized statistic has an infinite
\(q\)th moment at this fixed \(n\). Proposition~\ref{prop:sharp}
gives one law that works simultaneously for every \(q>p\).

\subsubsection{Studentization on a bounded interval of means}\label{sec:bounded-means}

Suppose \(X\) satisfies the assumptions on the observations in
Theorem~\ref{thm:main}. Use \(h_n=1/\log(n+1)\) and any of the
block lengths and levels giving the relative tail estimate for
\(T_{n,h}(X)\) up to \(K\sqrt{\log(n+1)}+1\) for each fixed \(K\).
For \(Y_i=\mu+X_i\), allow the scale to depend also on \(|\bar Y_n|\).
Consider
\begin{align*}
 T_n^*(\mu)=\frac{\sqrt n\,(\bar Y_n-\mu)}
  {\max\bigl\{\widehat s_n(Y),\,|\bar Y_n|/\sqrt n\bigr\}} .
\end{align*}
For every \(M\ge0\), every fixed \(1\le q<\infty\) and all sufficiently
large \(n\),
\begin{align*}
 \sup_{|\mu|\le M}\W_q\bigl(\mathcal L_\mu(T_n^*(\mu)),N(0,1)\bigr)
 \le C_{M,q,X}\,n^{-1/2}.
\end{align*}

Indeed, if the extra term changes the denominator, then
\(|\bar Y_n|>\sqrt{nh_n}\ge2M\) for large \(n\). On this event
\(T_{n,h}(X)\) and \(T_n^*(\mu)\) have the same sign, and
\begin{align*}
 |T_{n,h}(X)|\ge |T_n^*(\mu)|
   =n\,\frac{|\bar Y_n-\mu|}{|\bar Y_n|}\ge n/2 .
\end{align*}
Thus both signed tail events agree at every level \(0\le x<n/2\).
On every sample we also have
\(|T_n^*(\mu)|\le n+M\sqrt{n/h_n}=O_M(n)\).

Take \(r_n=\sqrt{4q\log(n+1)}\). In the common-quantile coupling
with a standard normal \(G\), Lemma~\ref{lem:quantile} bounds the error
by \(C(1+G^2)/\sqrt n\) on \(\{|G|\le r_n\}\), uniformly in
\(|\mu|\le M\). The remaining event has probability
\(u=\P\{|G|>r_n\}\le2(n+1)^{-2q}\). By the deterministic bound
and H\"older's inequality, its contribution to the \(L^q\) error
is at most \(C_M n\,u^{1/q}+\|G\|_{2q}u^{1/(2q)}=O_{M,q}(n^{-1})\).
This proves the assertion.

\subsection{Examples and sharpness}\label{sec:examples}

\subsubsection{Nearly constant samples}\label{sec:small-estimate}
Let \(s_{\rm sam}^2\) be the sample variance with divisor \(n-1\).
For \(n\ge2\) and \(s_{\rm sam}>0\), Student's usual statistic satisfies
\begin{align*}
 \frac{\sqrt n\,\bar X_n}{s_{\rm sam}}
 =\sqrt{1-\frac1n}\,
   \frac{S_n/\sqrt{Q_n}}{\sqrt{1-S_n^2/(nQ_n)}} .
\end{align*}
One large positive observation makes both statistics tend to one,
as in the introduction. On a nearly constant sample, however,
\(S_n^2/(nQ_n)\) can be arbitrarily close to one.

Take i.i.d.\ observations, each equal to \(1\) with probability
\(1/2\) and uniform on \([-3,1]\) with probability \(1/2\). The mean
is zero and all moments exist. Consider the samples
\(X_2=\cdots=X_n=1\), \(X_1=1-t\), \(0<t<1\). Then
\begin{align*}
 S_n=n-t,\qquad s_{\rm sam}^2=\frac{t^2}{n},\qquad
 \frac{\sqrt n\,\bar X_n}{s_{\rm sam}}=\frac{n-t}{t}.
\end{align*}
After centering, the first block sum is \(-t(1-d_1/n)\) and the
others are \(td_\ell/n\). At each lag \(1\le h\le w<n\) just one
pair contains the first observation. Hence
\begin{align*}
 D_n^2=\frac{t^2}{n}
   \biggl(1-\frac{2d_1}{n}+\frac{\sum_{\ell=1}^L d_\ell^2}{n^2}\biggr),
 \qquad\widehat\gamma_X(h)=-\frac{ht^2}{n^3}.
\end{align*}
The factor in parentheses is \(1+O(m/n)\), whereas the lag correction
is \(O(m^2 t^2/n^3)\) even before truncation. Thus the estimate is
positive and \(T_n\ge cn/t\) for large \(n\), uniformly in \(t\).
Since \(1-X_1\) has density \(1/8\) on \((0,1)\), for every \(q\ge1\)
\begin{align*}
 \E|T_n|^q\ge\frac{(cn)^q}{8\cdot2^{n-1}}\int_0^1t^{-q}\,dt=\infty .
\end{align*}
The same integral gives an infinite \(q\)th moment for Student's
usual statistic for every \(n\ge2\), already on samples of positive
variance. With the variance floor \(h_n\), Corollary~\ref{cor:finite}
gives the Wasserstein rate for this law at every fixed finite order.

\subsubsection{Sharpness of the rate}\label{sec:origin}
Take independent symmetric signs. For even \(n\), symmetry gives
\begin{align*}
 \frac{\P\{T_n\ge0\}}{\barPhi(0)}-1
 =\P\{T_n=0\}\ge\P\{S_n=0\}
 =2^{-n}\binom{n}{n/2}\sim\sqrt{\frac{2}{\pi n}} .
\end{align*}
The atom at zero accounts for the order \(n^{-1/2}\) in \eqref{eq:main}.
For the ordinary sum of these signs even the exact \(\W_1\) constant
is known. The third moment vanishes and the lattice span is two.
Substitution in Zolotarev's expression for Esseen's constant
\cite[p.~97]{RioConstants} gives
\begin{align*}
 \lim_{n\to\infty}\sqrt n\,\W_1\bigl(\mathcal L(S_n/\sqrt n),N(0,1)\bigr)
 =2\int_{-1/2}^{1/2}|u|\,du=\tfrac12 .
\end{align*}

For our statistic a lower bound follows from the change in the mean.
Take bounded, centered i.i.d.\ observations of variance one with
\(\mu_3=\E X_0^3\ne0\), for instance \(-1/\sqrt2\) and \(\sqrt2\)
with probabilities \(2/3\) and \(1/3\). For all block lengths and
levels of Theorem~\ref{thm:transport} we claim that
\begin{align}
 \E T_{n,h}=-\frac{\mu_3}{2\sqrt n}+o(n^{-1/2}).
 \label{eq:transport-lower}
\end{align}
The distance to a centered law in \(\W_1\) is at least the absolute
value of the mean. Consequently the rate in \eqref{eq:rate} is sharp,
since for every \(q\ge1\)
\begin{align*}
 \liminf_{n\to\infty}\sqrt n\,\W_q\bigl(\mathcal L(T_{n,h}),N(0,1)\bigr)
 \ge |\mu_3|/2 .
\end{align*}

We give the estimates for the denominator in a form that also applies
to the Gaussian process in Theorem~\ref{thm:lower}. In both cases
the covariance matrix of the sample has bounded operator norm, by
absolute summability of the covariances. Write \(Q=D_n^2+R_n\)
for the estimate with the full lag correction. Before sample centering,
the matrices of the two terms in \(Q\) have entries \(O(1/n)\) and
\(O(m)\) nonzero entries per row. Centering projects off the constant
vector. Thus the matrices \(H\) of either term or their sum satisfy
\begin{align}
 \|H\|_{\rm op}\le C m/n,\qquad \|H\|_{\rm F}^2\le C m/n ,
 \label{eq:example-matrix}
\end{align}
where \(\|\cdot\|_{\rm F}\) denotes the Frobenius norm. Since centering
changes each matrix by one of rank at most two and operator norm
\(O(m/n)\), the change in expectation is \(O(m/n)\) as well.

Writing \(X\) for the sample vector, for every fixed \(s\ge2\) we have
\begin{align}
 \|X^\top H X-\E(X^\top H X)\|_s\le C_s\|H\|_{\rm F}.
 \label{eq:example-moment}
\end{align}
Indeed, for independent entries of mean zero and variance one with
bounded \(2s\)th moments, split the centered form into the martingale
differences
\begin{align*}
 H_{ii}(X_i^2-1)+2X_i\sum_{j<i}H_{ij}X_j .
\end{align*}
Their \(L^s\) norms are bounded by \(C_s(\sum_jH_{ij}^2)^{1/2}\)
by the moment inequality for independent sums. The martingale moment
inequality now gives \eqref{eq:example-moment}. For a Gaussian sample
of covariance \(\Sigma\) apply this argument to independent standard
normals with matrix \(\Sigma^{1/2}H\Sigma^{1/2}\), whose norms in
\eqref{eq:example-matrix} increase by at most a bounded factor.

In both examples \(\sum_{h\ge1}h|\gamma_X(h)|<\infty\), so
\(\E D_n^2\to\sigma^2\) and \(m\E R_n\to H_X\) by counting pairs
and using the centering bound. By \eqref{eq:example-moment},
\(\|m(R_n-\E R_n)\|_s\le C_s(m^3/n)^{1/2}\).
On a batch \(I\) of length \(B\), for \(j=m,2m\),
\begin{align*}
 \E D_{I,j}^2
 &=\frac{\Var S_j(X)}j-\frac{j\Var S_B(X)}{B^2}
   =\sigma^2-\frac{H_X}j+o(m^{-1}),\\
 \|m(D_{I,j}^2-\E D_{I,j}^2)\|_s&\le C_s(m^3/B)^{1/2}.
\end{align*}
Both \(m^3/n\) and \(m^3/B\) tend to zero as powers of \(n\).
Taking \(s\) sufficiently large in Markov's inequality and summing
over the batches, we can therefore restrict \(D_n^2\), \(mR_n\)
and all \(M_I\) to arbitrarily small fixed neighborhoods of
\(\sigma^2\), \(H_X\) and \(\sigma^2+|H_X|\), respectively, at a
cost \(O_K(n^{-K})\) in probability for any fixed \(K>0\).
For \eqref{eq:levels}, even if \(\kappa_n\) grows, the margin is
uniform. Indeed, on \(D_n^2\ge(1-\delta)\sigma^2\) we have
\(A_n\ge(1-\delta)\max\{A,\kappa_n\sigma^2\}\). For small fixed
\(\delta>0\) this exceeds \(|H_X|\) by a fixed amount for all large
\(n\). The same holds for the median by its convergence above.
Thus, for fixed \(\epsilon>0\),
\begin{align}
 \widehat s_n^2=Q,\qquad |Q-\E Q|\le \epsilon\,\E Q
 \label{eq:example-full}
\end{align}
outside a set of this probability.

Return to the bounded i.i.d.\ observations. For the matrix \(H\) of
\(Q\), independence gives
\begin{align*}
 \E Q=\operatorname{tr}H=1+O(m/n),\qquad
 \E[S_n(Q-1)]=\mu_3\operatorname{tr}H .
\end{align*}
Only the diagonal squares contribute. On \eqref{eq:example-full}
with \(\epsilon=1/4\), expansion of \(Q^{-1/2}\) at one has remainder
bounded by \(C(Q-1)^2\). After multiplication by \(S_n/\sqrt n\)
its expected absolute value is \(O(m/n)\) by Cauchy--Schwarz and
\eqref{eq:example-moment} with \(s=4\). On the exceptional set use
\(|T_{n,h}|\le h_n^{-1/2}|S_n|/\sqrt n\) and take \(K\) large.
Consequently
\begin{align*}
 \E T_{n,h}
 =\E\biggl[\frac{S_n}{\sqrt n}\bigl(1-\tfrac12(Q-1)\bigr)\biggr]
   +O(m/n),
\end{align*}
which proves \eqref{eq:transport-lower} since \(m/n=o(n^{-1/2})\).

\subsubsection{Cancellation in a linear process}
Let \((a_i)\) be absolutely summable and the innovations centered,
i.i.d.\ and in \(L^p\) for some \(3<p\le4\). For the two-sided linear
process
\(X_k=\sum_{i\in\mathds Z}a_i\varepsilon_{k-i}\),
only two terms can change when we replace the innovations at
distance \(j\ge1\). Indeed,
\begin{align*}
 X_k-X_k^{(j,')}
 =a_j(\varepsilon_{k-j}-\varepsilon'_{k-j})
   +a_{-j}(\varepsilon_{k+j}-\varepsilon'_{k+j}).
\end{align*}
It follows that \(\theta_{j,p}\le
(|a_j|+|a_{-j}|)\|\varepsilon_0-\varepsilon'_0\|_p\).
Thus \(|a_i|\le Ce^{-c|i|^\alpha}\) suffices for Theorem~\ref{thm:main}
when \(\sigma^2=\Var(\varepsilon_0)(\sum_i a_i)^2>0\).

For \(a_j=\rho^j\) when \(j\ge0\) and \(a_j=0\) otherwise, with
\(|\rho|<1\), we have \(X_k=\rho X_{k-1}+\varepsilon_k\). Summing
the geometric series and its derivative gives
\begin{align*}
 \gamma_X(h)=\frac{\Var(\varepsilon_0)\rho^h}{1-\rho^2}
 \quad(h\ge0),\qquad
 H_X=\frac{2\Var(\varepsilon_0)\rho}{(1-\rho^2)(1-\rho)^2}.
\end{align*}
At \(\rho=-1/2\) and unit innovation variance, the autocovariances
alternate in sign. The fixed level need only satisfy \(A>16/27\).
Taking absolute values before summing would give \(A>16/3\).
A centered Lipschitz function of this process also satisfies the
geometric decay assumption, by applying the Lipschitz bound to the
coupled pair.

\subsubsection{Uncorrelated observations with dependent squares}
Let the innovations be i.i.d.\ and symmetric, with variance one
and a finite fourth moment. Form the products
\(X_k=\varepsilon_{k-1}\varepsilon_k\).
At lags \(h\ge2\) the two products are independent. At lag one each
end innovation occurs only once, so \(\E X_0X_1=0\). The dependence
is visible in the squares: \(\E X_0^2X_1^2=\E\varepsilon_0^4\),
whereas \(\E X_0^2\,\E X_1^2=1\), and these differ whenever
\(\varepsilon_0^2\) is nonconstant. Here
\(\sigma^2=1\), \(H_X=0\) and any fixed \(A>0\) suffices.

To obtain precisely four moments, take a symmetric random variable
\(\xi\) with \(\P\{|\xi|=2^j\}=c\,2^{-4j}j^{-2}\) for \(j\ge1\),
where \(c\) normalizes the probabilities. Then
\(\E|\xi|^4=c\sum_{j\ge1}j^{-2}<\infty\), but
\(\E|\xi|^{4+\epsilon}=\infty\) for every \(\epsilon>0\).
Use independent copies of \(\xi/\|\xi\|_2\) as the innovations.
Their products have the same moment property by independence.
Since \(\theta_{j,4}=0\) for \(j\ge2\),
Theorem~\ref{thm:main} applies up to \(c_\star n^{1/6}\) at
\(m\asymp n^{1/3}\). Theorem~\ref{thm:transport} gives the rate
at \(q=4\), and the fixed window gives it for every fixed finite
\(q\ge1\) by Corollary~\ref{cor:finite}.

\subsubsection{Relative tails under polynomial dependence}\label{sec:polytails}
At logarithmic levels the distinction between the observations and
their finite-window approximations matters. We give a bounded process
for which \eqref{eq:rate} holds although the relative normal
approximation fails at a constant multiple of \(\sqrt{\log n}\).

At each integer \(i\), mark the sites \(i,\ldots,i+N_i-1\) with
\(\xi_i\), with no sites marked if \(N_i=0\). Take the lengths i.i.d.\
with \(\P\{N_i\ge r\}=cr^{-\beta}\) for integers \(r\ge1\), where
\(0<c<1\) and \(\beta>1\). Independently of the lengths, take i.i.d.\
symmetric signs as marks. At time \(k\) let \(X_k\) be the mark of
the oldest interval covering \(k\), or zero if there is none.
There are finitely many covering intervals almost surely since
\(\E N_i<\infty\). The process is stationary and causal. Replacing
the innovation at \(k-j\) matters only if the old or the new interval
reaches \(k\). Hence
\(\theta_{j,p}\le C_p\P\{N_0>j\}^{1/p}=O(j^{-\beta/p})\).
Conditional on the lengths, the covariance at two sites is the
indicator that the same interval supplies both marks. Thus all
covariances are nonnegative and \(\sigma^2>0\). Given \(p\ge4\),
take \(\beta\ge4p\). Then \eqref{eq:power} holds for every
\(2\le a\le3\) with its corresponding block length. By taking
\(\beta\) sufficiently large we can also meet the approximation
conditions of Proposition~\ref{prop:logrange}.

With probability \(\prod_{j\ge1}(1-\P\{N_0>j\})>0\), no interval
from before time one covers time one. Independently, the interval
starting at time one covers the whole sample with probability
\(cn^{-\beta}\). On the intersection \(X_1=\cdots=X_n=\xi_1\) and
\(|T_{n,h}|=\sqrt{n/h_n}\). Thus
\begin{align*}
 \P\{T_{n,h}\ge x\}\ge c'n^{-\beta},
 \qquad 0<x\le\sqrt{n/h_n}.
\end{align*}
For \(x=\sqrt{2\beta\log n}\) the normal tail is asymptotic to
\(n^{-\beta}/\sqrt{4\pi\beta\log n}\). The ratio therefore tends
to infinity, as it does at \(x=n^\delta\) for each \(0<\delta<1/2\).
Yet the contribution of the covering event to \(\E|T_{n,h}|^p\)
is only \(O(n^{-\beta}(n/h_n)^{p/2})=o(n^{-p/2})\).
This explains why the proof of Theorem~\ref{thm:transport} uses the
relative estimate for the window sums at these levels.

The same failure occurs with a positive variance estimate.
Add i.i.d.\ symmetric signs \(U_k\) of magnitude \(1/4\), independent
of the lengths and the marks. All positive-lag covariances and
dependence coefficients are unchanged. On the covering event the
sum has absolute value at least \(3n/4\), while sample centering
leaves exactly \(\widehat v_n(U)\) as the variance estimate.
By \eqref{eq:example-moment} applied to \(4U\), \(D_n(U)^2\to1/16\)
and \(R_n(U)\to0\) in probability. Hence \(\widehat v_n(U)\) lies
between \(1/32\) and \(1/8\) with probability tending to one,
independently of the covering event. By symmetry the same lower
bound, with a possibly smaller \(c'\), holds at the two levels
above for both \(T_n(X+U)\) and \(T_{n,h}(X+U)\).

\subsubsection{The covariance beyond the block length}\label{sec:gaussian}
We finally quantify the effect of the omitted covariance on the
Wasserstein distance. For a Gaussian moving average it accounts for
the entire leading term, although the size of the fluctuations of the
variance estimate alone would suggest a larger error.

\begin{theorem}[Leading term for a Gaussian moving average]\label{thm:lower}
Fix \(2\le a\le3\), \(m\asymp n^{1/(2a)}\), \(w=m\) and
\(\delta\ge0\).
Let the innovations be independent standard normals and set
\begin{align*}
 X_i=\sum_{j\ge0}b_j\varepsilon_{i-j},\qquad
 b_0=1,\qquad b_j=(1+j)^{-1-a}\bigl(\log(j+2)\bigr)^\delta
 \quad(j\ge1).
\end{align*}
Then \(\sigma=\sum_{j\ge0}b_j\) is the positive square root of the
long-run variance. Let \(G\) be standard normal. For every choice of
level in Theorem~\ref{thm:transport} and each fixed \(1\le q<\infty\),
\begin{align}
 \W_q\bigl(\mathcal L(T_{n,h}),N(0,1)\bigr)
 &\sim \frac{\|G\|_q}{a\sigma}\,m^{-a}(\log m)^\delta ,
 \label{eq:gaussian-distance}\\
 \E|T_{n,h}|-\E|G|
 &\sim \frac{\sqrt{2/\pi}}{a\sigma}\,m^{-a}(\log m)^\delta .
 \label{eq:absolute-moment}
\end{align}
\end{theorem}

Replacing one innovation gives
\(\theta_{j,p}=\sqrt2\,\|G\|_p b_j\) for \(j\ge1\).
At \(\delta=0\) the process satisfies \eqref{eq:power} and attains
the rate \(n^{-1/2}\). For every \(\delta>0\) the additional
logarithmic factor in the coefficients reappears in
\eqref{eq:gaussian-distance} at the prescribed block length.
In particular, at \(a=3\) this gives a single example satisfying
\(\Theta_{s,p}<\infty\) for every \(0\le s<3\) and
every finite \(p\ge1\), for which \(\sqrt n\,\W_1\) is unbounded
at \(m\asymp n^{1/6}\). By \eqref{eq:absolute-moment} the test
function \(z\mapsto |z|\) detects the full leading term in \(\W_1\).

\begin{proof}
For each fixed \(j\), \(b_{h+j}/b_h\to1\) as \(h\to\infty\).
The coefficients are eventually decreasing and summable, so
dominated convergence and integral comparison give
\begin{align*}
 \gamma_X(h)=\sum_{j\ge0}b_jb_{h+j}\sim\sigma b_h,\qquad
 \sum_{h>m}\gamma_X(h)\sim
 \frac{\sigma}{a}\,m^{-a}(\log m)^\delta .
\end{align*}
Summing the covariances over all integer lags gives \(\sigma^2\).

\smallskip\noindent\emph{The bias.}
With \(Q=D_n^2+R_n\) as in Section~\ref{sec:origin}, put
\begin{align*}
 Y=S_n/\sqrt n,\qquad v=\Var Y,\qquad \mu=\E Q.
\end{align*}
For known mean zero the pair count in \eqref{eq:bias} gives an
error of \(O(n^{-1})\) at lags up to \(m\).
For \(h>m\) only the last block can contain a pair at lag \(h\),
and there are fewer than \(h\) such pairs. Since
\(\sum_{h\ge1}h\gamma_X(h)<\infty\), their total contribution is
\(O(n^{-1})\). The same bound covers replacing \((1-h/n)_+\)
by \(1\) in the covariance sum beyond \(m\). Centering costs
\(O(m/n)\) by \eqref{eq:example-matrix}. Hence
\begin{align}
 v-\mu=2\sum_{h>m}\gamma_X(h)+O(m/n)
 \sim \frac{2\sigma}{a}\,m^{-a}(\log m)^\delta ,
 \label{eq:missing}
\end{align}
since \(m/n=o(m^{-a})\). In particular \(v,\mu\to\sigma^2\).

\smallskip\noindent\emph{Removing the dependence on the numerator.}
The standard deviation of \(Q\) can be of order \(\sqrt{m/n}\),
larger than the bias in \eqref{eq:missing}. To see why this
fluctuation contributes so little to the distance, first take
\(G=Y/\sqrt v\). Write \(Q=g^\top\Lambda g\) in independent
standard normal coordinates and rotate them so that \(g_1=G\).
By \eqref{eq:example-matrix} and the bounded covariance operator,
\(\|\Lambda\|_{\rm op}\le Cm/n\) and
\(\|\Lambda\|_{\rm F}^2\le Cm/n\).

Delete the first row and column of \(\Lambda\) from the form for
\(Q\). The resulting form \(Q_0\) is independent of \(G\), and
\begin{align*}
 Q-Q_0=\Lambda_{11}G^2+2G\sum_{j\ge2}\Lambda_{1j}g_j,\qquad
 \|Q-Q_0\|_{2q}\le C_q m/n .
\end{align*}
Indeed the Euclidean norm of the deleted row is at most
\(\|\Lambda\|_{\rm op}\). Choose \(0<\epsilon<1/(2q-1)\) and
project \(Q_0\) onto \([(1-\epsilon)\mu,(1+\epsilon)\mu]\),
obtaining \(Q_*\). On the event in \eqref{eq:example-full},
\(Q\) belongs to this interval, so \(|Q-Q_*|\le|Q-Q_0|\).
By H\"older's inequality and the bound
\(|T_{n,h}|\le h_n^{-1/2}|Y|\) on the exceptional set,
\begin{align}
 \bigl\|T_{n,h}-G\sqrt{v/Q_*}\bigr\|_q\le C_q m/n .
 \label{eq:independent-scale}
\end{align}
Also \(\E Q_0=\mu-\Lambda_{11}\) and
\(\E(Q_0-\mu)^2=O(m/n)\) by the Frobenius norm bound.
Since \(|Q_0-Q_*|\le (Q_0-\mu)^2/(\epsilon\mu)\), it follows that
\begin{align*}
 |\E(Q_*-\mu)|+\E(Q_*-\mu)^2=O_q(m/n).
\end{align*}

\smallskip\noindent\emph{A normal variable with an independent random scale.}
Compare the distribution functions
\begin{align*}
 F_1(x)=\E\Phi\bigl(x\sqrt{Q_*/v}\bigr),\qquad
 F_0(x)=\Phi\bigl(x\sqrt{\mu/v}\bigr).
\end{align*}
Expanding \(z\mapsto\Phi(x\sqrt{z/v})\) at \(\mu\) brings in the
mean of \(Q_*-\mu\) in the linear term. Bounding the second derivative
on the projection interval gives
\begin{align*}
 |F_1(x)-F_0(x)|
 \le C_q\frac mn (|x|+|x|^3)
 \exp\!\biggl(-\frac{(1-\epsilon)\mu x^2}{2v}\biggr).
\end{align*}
To compare quantiles interpolate the distribution functions by
\(F_t=(1-t)F_0+tF_1\), \(0\le t\le1\). Their densities satisfy
\(f_t(x)\ge c_q\exp(-(1+\epsilon)\mu x^2/(2v))\).
Differentiate \(F_t(F_t^{-1}(u))=u\) in \(t\), and then substitute
\(u=F_t(x)\). This yields
\begin{align*}
 \int_0^1\bigl|\partial_t F_t^{-1}(u)\bigr|^q\,du
 =\int_{\R}\frac{|F_1(x)-F_0(x)|^q}{f_t(x)^{q-1}}\,dx
 \le C_q(m/n)^q ,
\end{align*}
since \(q(1-\epsilon)-(q-1)(1+\epsilon)>0\).
Integrating in \(t\) bounds the \(L^q(0,1)\) distance of the two
quantiles by \(C_q m/n\). By \eqref{eq:independent-scale},
\begin{align*}
 \W_q\bigl(\mathcal L(T_{n,h}),N(0,v/\mu)\bigr)\le C_q m/n .
\end{align*}
The quantiles of two centered normal laws differ only by a scale
factor, and \(v>\mu\) for large \(n\). The triangle inequality gives
\begin{align*}
 \W_q\bigl(\mathcal L(T_{n,h}),N(0,1)\bigr)
 =\bigl(\sqrt{v/\mu}-1\bigr)\|G\|_q+O_q(m/n).
\end{align*}
The same comparison with \(N(0,v/\mu)\) gives
\(\E|T_{n,h}|=\sqrt{v/\mu}\,\E|G|+O(m/n)\), since the absolute value
is \(1\)-Lipschitz. Substitution of \eqref{eq:missing} proves both
equivalences.
\end{proof}

\appendix

\section{The Cram\'er estimate for the linearized sums}\label{sec:moments}

The summands of \(F_x\) and \(F_x^*\) contain products as well as
individual observations. We first group them so that the groups are
one-dependent. We then check the conditional moments needed for the
bound on the characteristic function in the proof of
\cite[Lemma~5.9]{thm:cramer:m:dep:truncated}. For this step it will
suffice to compare a group with the sum of its observations.
In the last part we verify the hypotheses of the Cram\'er-type
theorem \cite[Theorem~5.10]{thm:cramer:m:dep:truncated} for the
truncated sums.

\subsection{Conditional moments}\label{sec:conditional}
Take \(M=3m\) and divide the sample into \(N=\lfloor n/(4M)\rfloor\)
consecutive intervals \(J_j\) of length \(4M\), appending the
remainder to the last. Each \(J_j\) contains a bounded number
of whole blocks \(I_\ell\). We treat the two sums together. Fix
\(\vartheta\in\{0,1\}\) and put
\begin{align*}
 F_{x,j}=\sum_{I_\ell\subseteq J_j}
   \bigl(B_\ell(Z)-\lambda_x W_\ell+\vartheta r_\ell\bigr),
 \qquad F_x^\vartheta=\sum_{j=1}^N F_{x,j},
\end{align*}
so that \(F_x^0=F_x\) and \(F_x^1=F_x^*\). The \(F_{x,j}\) are
one-dependent. Indeed their
innovations extend at most \(m+d\) sites to the left of \(J_j\)
and \(d\) to the right. By \eqref{eq:block-moments},
\eqref{eq:added} and Lemma~\ref{lem:block-moments} for the square
of an interval sum,
\begin{align}
 \|F_{x,j}-S_{J_j}(Z)\|_2
 &\le C|\lambda_x|\bigl(m+\sqrt m\,b^{2-p/2}\bigr)\le C,\notag\\
 \|F_{x,j}\|_4+\|S_{J_j}(Z)\|_4
 &\le C\bigl(\sqrt m+m^{1/4}b^{1-p/4}\bigr).
 \label{eq:group-compare}
\end{align}
Here we used \(|\lambda_x|m\le C\) by \eqref{eq:barrier}, and
\(|\lambda_x|b\le C\) and \(|\lambda_x|b^{4-p}\le C\) by
\eqref{eq:tilt-cut}. The last two bounds give
\(\lambda_x^2mb^{4-p}\le C\).

We shall condition on all innovations except those in one interior
interval of each \(J_j\). We need to know how much of the variance
remains after conditioning. For a finite nonempty interval \(I\) put
\begin{align*}
 U_I=\E\bigl(S_I(Z)\mid\mathcal F_{\min I}^{\max I}\bigr).
\end{align*}
At a site at distance \(u\) from the nearer endpoint, this conditioning
keeps at least the window of radius \(u\).
By \eqref{eq:win} the cost of conditioning on this smaller window
is \(O((1+u)^{-a-1/2})\) in \(L^3\). Conditioning on the full
interval costs at most twice as much by Jensen's inequality.
Summing from the two ends of \(I\) and using \eqref{eq:proj} gives
\begin{align*}
 \|S_I(Z)-U_I\|_3\le C,\qquad
 \|U_I\|_3\le C\sqrt{|I|}.
\end{align*}
Orthogonality gives \(\Var U_I=\Var S_I(Z)+O(1)\). Hence
\(\Var U_I/|I|\to\sigma^2>0\) uniformly as \(n,|I|\to\infty\).

In each \(J_j\) leave a consecutive interval of innovations
unconditioned, starting \(M\) sites from its left endpoint. Choose
the same length, between \(1\) and \(M\), in every group, and let
\(\mathcal H\) be generated by all other innovations. For a fixed
\(j\) denote the unconditioned interval in \(J_j\) by \(I\).
Since \(m+d<M\), this is the only unconditioned interval on which
\(F_{x,j}\) depends.

Split \(J_j\) at the ends of \(I\). Replacing the sum of \(Z_i\)
on each of the three pieces by its conditional mean given the
innovations in that piece costs \(O(1)\) in \(L^3\).
The outer two means are \(\mathcal H\)-measurable, while \(U_I\)
is centered and independent of \(\mathcal H\). Thus
\begin{align}
 \bigl\|S_{J_j}(Z)-\E\bigl(S_{J_j}(Z)\mid\mathcal H\bigr)-U_I\bigr\|_3
 \le C .
 \label{eq:group-conditional}
\end{align}

\subsection{Truncating the grouped sums}\label{sec:truncate-blocks}
To control the exponential moment of \(F_{x,j}\), take \(R\) to be
a fixed multiple of \(b\), with \(R/b\) larger than the number of
blocks in any group. As in \cite[(5.34)]{thm:cramer:m:dep:truncated}, use
the function
\begin{align*}
 t_R(y)=\sgn(y)\min\{|y|,(2R-|y|)_+\}.
\end{align*}
It equals \(y\) on \([-R,R]\) and vanishes outside \([-2R,2R]\).
Center the truncated groups and write
\begin{align*}
 \xi_j&=t_R(F_{x,j})-\E t_R(F_{x,j}),\qquad
 \widetilde F_x=\sum_{j=1}^N\xi_j,\\
 \mu_x&=\sum_{j=1}^N\E t_R(F_{x,j}),\qquad
 \nu_x^2=\Var\widetilde F_x .
\end{align*}
On \(\mathcal E\) each original block contributes at most \(b\) from
\(B_\ell(Z)\) and \(O(|\lambda_x|(b^2+m))=o(b)\) from the other two
terms, by \eqref{eq:added} and \eqref{eq:tilt-cut}. Thus
\(|F_{x,j}|\le R\) for large \(n\) and
\(F_x^\vartheta=\widetilde F_x+\mu_x\) on \(\mathcal E\).

For the calculation of means and variances we must also control
what is removed outside \(\mathcal E\). By \eqref{eq:block-moments}
and \eqref{eq:added}, for every \(t>0\),
\begin{align}
 \P\{|F_{x,j}|>t\}
 \le C m b^{8-p}\bigl(t^{-8}+|\lambda_x|^4t^{-4}\bigr).
 \label{eq:taper}
\end{align}
In particular \(N\max_j\P\{|F_{x,j}|>R\}\le Cnb^{-p}\).
Since \(|\lambda_x|b=o(1)\), integration above \(R\) gives
\begin{align*}
 \E\bigl[|F_{x,j}|^k\ind_{\{|F_{x,j}|>R\}}\bigr]
 \le C m b^{k-p},\qquad k=1,2,3 .
\end{align*}
The same bound holds for the maximum over any fixed number of
groups.

Consequently, before centering, truncation changes the cumulant of
order \(k\le3\) of \(F_x^\vartheta\) by at most \(C n b^{k-p}\).
Indeed, by
one-dependence a joint cumulant vanishes whenever the ordered
indices have a gap larger than one. There are only \(O_k(N)\)
remaining tuples. In each product of moments in the cumulant formula
use independent copies for different factors of the product. The
change is bounded by the expectation of twice the \(k\)th power
of the largest absolute argument restricted to that maximum
exceeding \(R\).

By \eqref{eq:anchored} we have \(|\cum_3(S_n(Z))|\le Cn\).
Replacing an interval sum by \(F_{x,j}\) in a connected triple
changes the cumulant by at most \(C|\lambda_x|(m^2+mb^{4-p})\), by
\eqref{eq:group-compare} in \(L^2\) for the difference and in
\(L^4\) for the other two arguments. Summing costs
\(O(n|\lambda_x|(m+b^{4-p}))=O(n)\). Recall that
\eqref{eq:linear-var} holds for both sums, and that
\(nb^{1-p}\le C(1+x)^2\) and \(b^{2-p}\le C(1+x)/\sqrt n\) by the
definition of \(b\). With \eqref{eq:added} the truncation estimates
therefore give
\begin{align}
 |\mu_x|&\le C(1+x)^2,\qquad |\cum_3(\widetilde F_x)|\le Cn,
 \notag\\
 \frac{\nu_x^2}{ns^2}
 &=1+O\!\biggl(\frac{1+x}{\sqrt n}+\frac{x^2m}{n}\biggr).
 \label{eq:norm}
\end{align}
In particular \(\nu_x^2\asymp n\).

\subsection{Application of the Cram\'er theorem}\label{sec:cramer}
\begin{proof}[Proof of Proposition~\ref{prop:cramer}]
The conjugate method in the form of
\cite[Theorem~5.10]{thm:cramer:m:dep:truncated} derives a
Cram\'er-type estimate for a sum of one-dependent blocks from bounds
on the third derivative of the logarithm of its moment-generating
function and on its characteristic function. That theorem is stated
for block sums of the observations, truncated only slightly above
their standard deviation. Our groups also contain the quadratic terms,
and \(R\) is much larger than \(\sqrt M\). We therefore
verify the two bounds directly for \(\widetilde F_x\), for either
value of \(\vartheta\). Fix \(0\le x\le x_n\) and write
\begin{align*}
 K(z)=\log\E e^{z\widetilde F_x},\qquad
 \varrho_x=\biggl(\frac{\log(en)+(x+1)^2}{n}\biggr)^{1/2},
\end{align*}
using the analytic logarithm with \(K(0)=0\). We shall apply the
theorem at the levels \(0\le y\le x+1\), for which
\(\log(en)+y^2\le n\varrho_x^2\). We have \(R\le Cb\), \(M=3m\) and
\(\varrho_x\le2(1+x)\sqrt{\log(en)/n}\). By \eqref{eq:tilt-cut} and
\eqref{eq:barrier}, for large \(n\),
\begin{align}
 R\varrho_x\le Cn^{-(p-3)/12}\sqrt{\log n},\qquad
 b^{4-p}\varrho_x\le Cn^{-(p-3)/3}\sqrt{\log n},\qquad
 M\varrho_x\le7c_\star .
 \label{eq:radius}
\end{align}

\smallskip\noindent\emph{Derivatives of high order.}
We first show that, for some \(c>0\) and every fixed integer
\(k\ge3\), the function \(K\) is analytic on \(|z|\le c/R\) and
\begin{align}
 \sup_{|z|\le c/R}|K^{(k)}(z)|
 \le C_k\,\frac nM\,R^{k-1}\log(e+M).
 \label{eq:high-derivatives}
\end{align}
This is the analogue of \cite[(5.41)]{thm:cramer:m:dep:truncated},
and we follow its proof. The variables
\(U_j^X=\E(S_{J_j}(X)\mid\mathcal F_{\min J_j}^{\max J_j})\),
\(1\le j\le N\), are independent. By
\cite[(5.11) and Lemma~B.2]{thm:cramer:m:dep:truncated},
\begin{align*}
 \|S_{J_j}(X)-U_j^X\|_1\le C,\qquad
 \W_1\bigl(\mathcal L(U_j^X),N(0,\sigma^2|J_j|)\bigr)
 \le C\log(e+M).
\end{align*}
Using an independent uniform random variable for each \(j\), we
obtain independent \(G_j\sim N(0,\sigma^2|J_j|)\) such that
\(\|U_j^X-G_j\|_1\le C\log(e+M)\) and the pairs \((F_{x,j},G_j)\)
are one-dependent. Clipping and centering change each window
observation by at most \(2b^{1-p}\E|X_{i,d}|^p\) in \(L^1\), and
\(Mb^{1-p}\le C\). Hence, by \eqref{eq:group-compare} and
\eqref{eq:win},
\begin{align*}
 \|F_{x,j}-G_j\|_1
 &\le \|F_{x,j}-S_{J_j}(Z)\|_2+CMb^{1-p}
      +\|S_{J_j}(X_{\cdot,d})-S_{J_j}(X)\|_2\\
 &\quad +\|S_{J_j}(X)-U_j^X\|_1+\|U_j^X-G_j\|_1
  \le C\log(e+M).
\end{align*}
The variables \(\xi_j\) and \(t_R(G_j)\) are centered, the latter by
symmetry, and bounded by \(2R\). Since \(t_R\) is \(1\)-Lipschitz,
\(\|\xi_j-t_R(G_j)\|_1\le2\|F_{x,j}-G_j\|_1\). The \(t_R(G_j)\) are
independent. The comparison of moment-generating functions of bounded
one-dependent arrays in \cite[Lemma~5.4]{thm:cramer:m:dep:truncated}
therefore gives, for \(c>0\) sufficiently small,
\begin{align*}
 \sup_{|z|\le2c/R}\biggl|K(z)-\sum_{j=1}^N\log\E e^{zt_R(G_j)}\biggr|
 \le \frac CR\sum_{j=1}^N\|\xi_j-t_R(G_j)\|_1
 \le C\,\frac{n}{MR}\log(e+M),
\end{align*}
where all logarithms are analytic on this disk. It remains to remove
the truncation of the Gaussian variables. Since \(|J_j|<8M\) and
\(R^2/M\) grows as a power of \(n\), we have for \(|z|\le2c/R\)
\begin{align*}
 \bigl|\E e^{zt_R(G_j)}-\E e^{zG_j}\bigr|
 \le 2\bigl(\E e^{2|zG_j|}\bigr)^{1/2}\P\{|G_j|>R\}^{1/2}
 \le Ce^{-cR^2/M},
\end{align*}
and \(\E e^{zG_j}=\exp(z^2\sigma^2|J_j|/2)=1+o(1)\). The lengths
\(|J_j|\) add up to \(n\). Consequently
\begin{align*}
 \sup_{|z|\le2c/R}\bigl|K(z)-n\sigma^2z^2/2\bigr|
 \le C\,\frac{n}{MR}\log(e+M),
\end{align*}
and Cauchy's estimate on circles of radius \(c/R\) gives
\eqref{eq:high-derivatives}.

\smallskip\noindent\emph{The third derivative.}
At \(z\) of order \(\varrho_x\), the third cumulant together with
\eqref{eq:high-derivatives} for \(k=4\) does not suffice at our
truncation level. We use the cumulants up to a fixed higher order.
For each fixed \(k\ge4\), the bound \(|\xi_j|\le2R\) and the \(L^4\)
bound in \eqref{eq:group-compare} give
\(|\cum_k(\widetilde F_x)|\le C_k n(M+b^{4-p})R^{k-4}\).
Indeed, use fourth moments on four arguments in each connected
tuple, the uniform bound on the others, and \(N\asymp n/M\).
By \eqref{eq:radius}, and since \(R^2/M\) grows at most
polynomially, we can fix an integer \(J\ge5\) so large that, for
every fixed \(A>0\),
\begin{align*}
 \frac{R^2}{M}\log(e+M)\,(AR\varrho_x)^{J-3}=o(1).
\end{align*}
Let \(|z|\le A\varrho_x\). For large \(n\) this disk is contained in
\(|z|\le c/R\). The derivatives of \(K\) at zero are the cumulants
of \(\widetilde F_x\). Expanding \(K'''\) at zero with a remainder
of order \(J\), we obtain from \eqref{eq:high-derivatives}
\begin{align*}
 |K'''(z)|
 &\le |\cum_3(\widetilde F_x)|
   +\sum_{k=4}^{J-1}C_k\,n\,\bigl((M+b^{4-p})|z|\bigr)(R|z|)^{k-4}
   +C_J\,n\,\frac{R^2}{M}\log(e+M)\,(R|z|)^{J-3}.
\end{align*}
Let \(C_3\) be the constant in the bound for the third cumulant in
\eqref{eq:norm}. By \eqref{eq:radius} the term with \(k=4\) is at
most \((7C_4Ac_\star+o(1))n\), and all later terms are \(o(n)\). The
constants \(C_3\) and \(C_4\) do not depend on \(c_\star\). Hence,
for every fixed \(A>0\) and all large \(n\),
\begin{align}
 \sup_{|z|\le A\varrho_x}|K'''(z)|\le(C_3+1)n
 \qquad\text{provided}\quad 7C_4Ac_\star\le\tfrac12 .
 \label{eq:third-derivative}
\end{align}
In case (P) the proviso is void, since every \(c_\star>0\) is
admitted in \eqref{eq:barrier}. In case (E) we first fix \(A\) as
required below and then choose \(c_\star\) accordingly.

\smallskip\noindent\emph{The characteristic function.}
For a given frequency \(t\), use the conditioning intervals of
Appendix~\ref{sec:conditional}. Put
\begin{align*}
 \chi_j(t)=\E\bigl|\E(e^{\mathrm{i}t\xi_j}\mid\mathcal H)\bigr|^2 .
\end{align*}
Let \(F'_{x,j}\) have the same conditional law as \(F_{x,j}\)
and be independent of it given \(\mathcal H\). Apply the same
truncation and centering to obtain \(\xi'_j\). Multiplying by
the complex conjugate gives
\(\chi_j(t)=\E\cos\bigl(t(\xi_j-\xi'_j)\bigr)\).

To estimate \(1-\chi_j(t)\) for \(0<|t|\le t_0\), choose the
length \(|I|=\min\{M,\lfloor c/t^2\rfloor\}\) of the unconditioned
interval as in the proof of
\cite[Lemma~5.9]{thm:cramer:m:dep:truncated}. Let \(U_I'\) be the
variable corresponding to \(U_I\) for \(F'_{x,j}\). It is an
independent copy of \(U_I\). Put
\begin{align*}
 \zeta_j=\xi_j-\xi_j'-(U_I-U_I').
\end{align*}
Then \(\|\zeta_j\|_2\le C\). Indeed, the centering cancels in
\(\xi_j-\xi_j'\). Truncation at \(R\) changes \(F_{x,j}\) by at most
\(C(mb^{2-p})^{1/2}\le C\) in \(L^2\), by the bound on the removed
second moments and \eqref{eq:barrier}. The rest is bounded by \eqref{eq:group-compare} and
\eqref{eq:group-conditional}. Only second moments of the quadratic
terms are used here, which matters when \(p<4\).

For real \(\phi,\psi\) we have
\(|e^{\mathrm{i}\phi}-1|\le|e^{\mathrm{i}(\phi+\psi)}-1|
+|e^{\mathrm{i}\psi}-1|\), and squaring gives
\(1-\cos(\phi+\psi)\ge\tfrac12(1-\cos\phi)-(1-\cos\psi)\).
Since \(v^2/2-|v|^3/6\le1-\cos v\le v^2/2\) and
\(\E(U_I-U_I')^2=2\Var U_I\), we obtain
\begin{align}
 1-\chi_j(t)
 &\ge\tfrac12\E\bigl[1-\cos\bigl(t(U_I-U_I')\bigr)\bigr]
     -\tfrac12t^2\E\zeta_j^2\notag\\
 &\ge\tfrac12t^2\Var U_I-C|t|^3|I|^{3/2}-Ct^2 .
 \label{eq:resampled}
\end{align}
Recall that \(\Var U_I/|I|\to\sigma^2\). Choose \(c\) small enough
that \(C|t|\sqrt{|I|}\le C\sqrt c\le\sigma^2/16\), and then
\(t_0>0\) small enough that \(|I|\) is large for all large \(n\).
The right-hand side of \eqref{eq:resampled} is then at least
\(\sigma^2t^2|I|/4\), and \(t^2|I|\asymp\min\{Mt^2,1\}\).

The groups are conditionally independent given \(\mathcal H\),
and the conditional characteristic functions of groups of the same
parity depend on disjoint innovations. Cauchy--Schwarz on the two
parities thus gives, for \(|t|\le t_0\),
\begin{align}
 \bigl|\E e^{\mathrm{i}t\widetilde F_x}\bigr|
 \le\prod_{j=1}^N\chi_j(t)^{1/2}
 \le\exp\!\bigl\{-c N\min\{Mt^2,1\}\bigr\}.
 \label{eq:cf}
\end{align}
This is the estimate \cite[(5.46)]{thm:cramer:m:dep:truncated} for
\(\widetilde F_x\), with \(M\) in place of the memory, \(N\) in
place of the number of blocks, and \(\pi_m=0\). Note that
\(N\min\{Mt^2,1\}\asymp n(t^2\wedge M^{-1})\).

\smallskip\noindent\emph{The tail probability.}
The proof of \cite[Theorem~5.10]{thm:cramer:m:dep:truncated} uses the
structure of the blocks only through the estimate (5.46) of that
paper. Indeed, the three-lines argument in Step~4 of the proof of
\cite[Lemma~5.9]{thm:cramer:m:dep:truncated} derives the bound (5.47)
under the tilted measure from (5.46) and a bound of order \(nh^2\)
for the logarithm of the moment-generating function at \(2h\). All
other steps rest on the conditions (5.52) there. We verify these
conditions for \(\widetilde F_x\) at each level \(0\le y\le x+1\),
with normalization \(\nu_x\), so that \(K''(0)=\nu_x^2\) holds
without an error term. By \eqref{eq:norm}, \(\nu_x^2\asymp n\).
The constant \(A\) in (5.52) depends only on the constants in the
bounds required there. We take \((C_3+1)n\) as the bound for
\(K'''\). This determines \(A\), and \eqref{eq:third-derivative}
then holds on the disk \(|z|\le A\varrho_x\), which contains the
disks in (5.52) at all these levels. Moreover,
\(n/M\ge A(\log(en)+y^2)\) for large \(n\) by \eqref{eq:barrier},
and the condition on \(\pi_m\) is void. Hence
\cite[(5.55) and (5.56)]{thm:cramer:m:dep:truncated} give
\begin{align}
 \frac{\P\{\widetilde F_x\ge y\nu_x\}}{\barPhi(y)}
 &=\exp\bigl\{O(y^3/\sqrt n)\bigr\}
   \biggl\{1+O\!\biggl(\frac{1+y}{\sqrt n}\biggr)\biggr\}\notag\\
 &=1+O\!\biggl(\frac{1+y^3}{\sqrt n}\biggr),
 \qquad 0\le y\le x+1 ,
 \label{eq:truncated-tail}
\end{align}
and likewise for strict tails. Here we used that
\((x_n+1)^3/\sqrt n\) is bounded. For \(y\le1\), including negative
thresholds, the relative error is \(O(n^{-1/2})\) directly by the
Berry--Esseen bound \cite[(5.54)]{thm:cramer:m:dep:truncated} at
\(h=0\).

On \(\mathcal E\) the threshold \(u s\sqrt n\) for \(F_x^\vartheta\)
becomes
\begin{align*}
 u_*=\frac{u s\sqrt n-\mu_x}{\nu_x},\qquad
 |u_*-x|\le C\frac{(1+x)^2}{\sqrt n}
\end{align*}
in the units of \eqref{eq:truncated-tail}. Indeed, by
\eqref{eq:norm} the change due to the mean is
\(O((1+x)^2/\sqrt n)\) and that due to the variance is
\(O((1+x)((1+x)/\sqrt n+x^2m/n))\), which is
\(O((1+x)^2/\sqrt n)\) by \eqref{eq:barrier}. In particular
\(u_*\le x+1\) for large \(n\).
Hence \(\barPhi(u_*)/\barPhi(x)=1+O((1+x^3)/\sqrt n)\)
by Mills' inequalities.

It remains to restrict the tail to \(\mathcal E\). For bounded
\(x\), \eqref{eq:exception} suffices. For larger \(x\) consider the
group containing \(I_\ell\). Remove its summand and those of its
two neighbors, when present. The remaining sum is independent of
\(\mathcal E_\ell^c\) and differs from \(\widetilde F_x\) by at
most \(6R\). Subtracting \(6R\) to remove the summands, and again
to restore them in the unconditional probability, gives
\begin{align*}
 \P\{\widetilde F_x\ge u_*\nu_x,\,\mathcal E_\ell^c\}
 \le \P(\mathcal E_\ell^c)\,
      \P\{\widetilde F_x\ge u_*\nu_x-12R\}.
\end{align*}
Since \((1+x)R/\nu_x=o(1)\), the square of \(u_*-12R/\nu_x\)
differs from \(x^2\) by \(o(1)\). By \eqref{eq:truncated-tail}
and Mills' inequalities the last probability is at most
\(C\barPhi(x)\). Summing over \(\ell\) and applying
\eqref{eq:exception} proves \eqref{eq:cramer-relative}.
\end{proof}

\bigskip
\phantomsection
\pdfbookmark[1]{AI statement}{ai-statement}
\begin{center}
\textsc{AI statement}
\end{center}
Nearly all concepts, proofs and ideas were developed by the author.
AI assistance contributed to the counterexamples, the comparison of
median truncation levels, the refinements of the block lengths and
multiplier bounds, and the Wasserstein estimates. It was also used
to combine the drafts, edit the exposition and check the proofs.


\begin{thebibliography}{99}
\bibitem{Bennett}
G.~Bennett. Probability inequalities for the sum of independent random
variables. \emph{J. Amer. Statist. Assoc.} \textbf{57} (1962), 33--45.
\href{https://doi.org/10.1080/01621459.1962.10482149}{doi:10.1080/01621459.1962.10482149}.

\bibitem{ChenShaoWuXu}
X.~Chen, Q.-M.~Shao, W.~B.~Wu, and L.~Xu.
Self-normalized Cram\'er-type moderate deviations under dependence.
\emph{Ann. Statist.} \textbf{44} (2016), 1593--1617.
\href{https://doi.org/10.1214/15-AOS1429}{doi:10.1214/15-AOS1429}.

\bibitem{DedeckerRio}
J.~Dedecker and E.~Rio. On mean central limit theorems for stationary
sequences. \emph{Ann. Inst. H. Poincar\'e Probab. Statist.}
\textbf{44} (2008), 693--726.
\href{https://doi.org/10.1214/07-AIHP117}{doi:10.1214/07-AIHP117}.

\bibitem{deLaPenaLaiShao}
V.~H.~de la Pe\~na, T.~L.~Lai, and Q.-M.~Shao.
\emph{Self-Normalized Processes: Limit Theory and Statistical Applications}.
Probability and Its Applications, Springer, Berlin, 2009.
\href{https://doi.org/10.1007/978-3-540-85636-8}{doi:10.1007/978-3-540-85636-8}.

\bibitem{Esseen}
C.-G.~Esseen. On mean central limit theorems.
\emph{Kungl. Tekn. H\"ogsk. Handl. Stockholm} \textbf{121} (1958).

\bibitem{FanPsi}
X.~Fan.
Cram\'er type moderate deviations for self-normalized \(\psi\)-mixing sequences.
\emph{J. Math. Anal. Appl.} \textbf{486} (2020), 123902.
\href{https://doi.org/10.1016/j.jmaa.2020.123902}{doi:10.1016/j.jmaa.2020.123902}.

\bibitem{FanGramaLiuShaoMart}
X.~Fan, I.~Grama, Q.~Liu, and Q.-M.~Shao.
Self-normalized Cram\'er type moderate deviations for martingales.
\emph{Bernoulli} \textbf{25} (2019), 2793--2823.
\href{https://doi.org/10.3150/18-BEJ1071}{doi:10.3150/18-BEJ1071}.

\bibitem{FanGramaLiuShao}
X.~Fan, I.~Grama, Q.~Liu, and Q.-M.~Shao.
Self-normalized Cram\'er type moderate deviations for stationary
sequences and applications.
\emph{Stochastic Process. Appl.} \textbf{130} (2020), 5124--5148.
\href{https://doi.org/10.1016/j.spa.2020.03.001}{doi:10.1016/j.spa.2020.03.001}.

\bibitem{GaoShaoShi}
L.~Gao, Q.-M.~Shao, and J.~Shi.
Refined Cram\'er-type moderate deviation theorems for general
self-normalized sums with applications to dependent random variables
and winsorized mean.
\emph{Ann. Statist.} \textbf{50} (2022), 673--697.
\href{https://doi.org/10.1214/21-AOS2122}{doi:10.1214/21-AOS2122}.

\bibitem{GineGotzeMason}
E.~Gin\'e, F.~G\"otze, and D.~M.~Mason.
When is the Student \(t\)-statistic asymptotically standard normal?
\emph{Ann. Probab.} \textbf{25} (1997), 1514--1531.
\href{https://doi.org/10.1214/aop/1024404523}{doi:10.1214/aop/1024404523}.

\bibitem{HolroydLiggett}
A.~E.~Holroyd and T.~M.~Liggett.
Finitely dependent coloring. \emph{Forum Math. Pi} \textbf{4} (2016), e9.
\href{https://doi.org/10.1017/fmp.2016.7}{doi:10.1017/fmp.2016.7}.

\bibitem{HormannSwan}
S.~H\"ormann and Y.~Swan.
A note on the normal approximation error for randomly weighted self-normalized sums.
\emph{Period. Math. Hungar.} \textbf{67} (2013), 143--154.
\href{https://doi.org/10.1007/s10998-013-4789-8}{doi:10.1007/s10998-013-4789-8}.

\bibitem{JingShaoWang}
B.-Y.~Jing, Q.-M.~Shao, and Q.~Wang.
Self-normalized Cram\'er-type large deviations for independent random
variables. \emph{Ann. Probab.} \textbf{31} (2003), 2167--2215.
\href{https://doi.org/10.1214/aop/1068646382}{doi:10.1214/aop/1068646382}.

\bibitem{JirakBE}
M.~Jirak. A Berry--Esseen bound with (almost) sharp dependence
conditions. \emph{Bernoulli} \textbf{29} (2023), 1219--1245.
\href{https://doi.org/10.3150/22-BEJ1496}{doi:10.3150/22-BEJ1496}.

\bibitem{JirakJEMS}
M.~Jirak. Weak dependence and optimal quantitative self-normalized
central limit theorems. \emph{J. Eur. Math. Soc.} (2025), online first.
\href{https://doi.org/10.4171/JEMS/1573}{doi:10.4171/JEMS/1573}.

\bibitem{thm:cramer:m:dep:truncated}
M.~Jirak. Optimal Cram\'er-type moderate deviation principles, optimal
transport and weak dependence.
\href{https://arxiv.org/abs/2612.02925}{arXiv:2612.02925} (2026).

\bibitem{PolitisWhite}
D.~N.~Politis and H.~White. Automatic block-length selection for the dependent
bootstrap. \emph{Econometric Rev.} \textbf{23} (2004), 53--70.
\href{https://doi.org/10.1081/ETC-120028836}{doi:10.1081/ETC-120028836}.

\bibitem{RioBounds}
E.~Rio. Upper bounds for minimal distances in the central limit theorem.
\emph{Ann. Inst. H. Poincar\'e Probab. Statist.} \textbf{45} (2009), 802--817.
\href{https://doi.org/10.1214/08-AIHP187}{doi:10.1214/08-AIHP187}.

\bibitem{RioConstants}
E.~Rio. Asymptotic constants for minimal distance in the central limit
theorem. \emph{Electron. Commun. Probab.} \textbf{16} (2011), 96--103.
\href{https://doi.org/10.1214/ECP.v16-1609}{doi:10.1214/ECP.v16-1609}.

\bibitem{ShaoLarge}
Q.-M.~Shao. Self-normalized large deviations.
\emph{Ann. Probab.} \textbf{25} (1997), 285--328.\newline
\href{https://doi.org/10.1214/aop/1024404289}{doi:10.1214/aop/1024404289}.

\bibitem{ShaoStudent}
Q.-M.~Shao. A Cram\'er type large deviation result for Student's \(t\)-statistic.
\emph{J. Theoret. Probab.} \textbf{12} (1999), 385--398.
\href{https://doi.org/10.1023/A:1021626127372}{doi:10.1023/A:1021626127372}.

\bibitem{ShaoWangSurvey}
Q.-M.~Shao and Q.~Wang. Self-normalized limit theorems: A survey.
\emph{Probab. Surv.} \textbf{10} (2013), 69--93.
\href{https://doi.org/10.1214/13-PS216}{doi:10.1214/13-PS216}.

\bibitem{ShaoZhouSurvey}
Q.-M.~Shao and W.-X.~Zhou.
Self-normalization: Taming a wild population in a heavy-tailed world.
\emph{Appl. Math. J. Chinese Univ.} \textbf{32} (2017), 253--269.
\href{https://doi.org/10.1007/s11766-017-3552-y}{doi:10.1007/s11766-017-3552-y}.

\bibitem{Wu}
W.~B.~Wu. Nonlinear system theory: Another look at dependence.
\emph{Proc. Natl. Acad. Sci. USA} \textbf{102} (2005), 14150--14154.
\href{https://doi.org/10.1073/pnas.0506715102}{doi:10.1073/pnas.0506715102}.
\end{thebibliography}
\end{document}